\documentclass[11pt,reqno]{amsart}
\usepackage[utf8]{inputenc}
\usepackage[T1]{fontenc}
\usepackage{amsmath,amssymb,amsthm,mathtools}
\usepackage{graphicx}
\usepackage{booktabs}
\usepackage{enumitem}
\usepackage[margin=0.8in]{geometry}
\usepackage[dvipsnames]{xcolor}
\usepackage[colorlinks=true,linkcolor=MidnightBlue,citecolor=MidnightBlue,urlcolor=MidnightBlue]{hyperref}

\newtheorem{theorem}{Theorem}[section]
\newtheorem{proposition}[theorem]{Proposition}
\newtheorem{lemma}[theorem]{Lemma}
\newtheorem{corollary}[theorem]{Corollary}

\theoremstyle{definition}
\newtheorem{definition}[theorem]{Definition}
\newtheorem{assumption}[theorem]{Assumption}
\theoremstyle{remark}
\newtheorem{remark}[theorem]{Remark}
\numberwithin{equation}{section}
\newcommand{\R}{\mathbb{R}}
\newcommand{\N}{\mathbb{N}}
\newcommand{\T}{\mathbb{T}}
\newcommand{\E}{\mathbb{E}}
\renewcommand{\P}{\mathbb{P}}
\newcommand{\SO}{\mathrm{SO}(3)}
\newcommand{\cH}{\mathcal{H}}
\newcommand{\cE}{\mathcal{E}}
\newcommand{\cR}{\mathcal{R}}
\newcommand{\cN}{\mathcal{N}}
\newcommand{\cS}{\mathcal{S}}
\newcommand{\MRs}{\mathrm{MR}}
\newcommand{\dd}{\mathrm{d}}
\newcommand{\norm}[1]{\lVert #1\rVert}
\newcommand{\abs}[1]{\lvert #1\rvert}
\newcommand{\ip}[2]{\langle #1,#2\rangle}
\newcommand{\rhoR}{\varrho}

\begin{document}

\title[Pathwise analysis of stochastic LLBar with non-commuting noise]{Pathwise analysis of the stochastic Landau--Lifshitz--Baryakhtar equation with non-commuting noise: Wong--Zakai rates and area corrections}

\author{Akash Ashirbad Panda}
\thanks{Indian Institute of Technology Indore, Simrol, Indore 453552, Madhya Pradesh, India. \emph{Email:} \href{mailto:akashpanda@iiti.ac.in}{\texttt{akashpanda@iiti.ac.in}}}

\begin{abstract}
We study the stochastic Landau--Lifshitz--Baryakhtar equation on $\T^d$, $d\le 3$, with Stratonovich precession noise $\sum_{k}(u\times h_k)\circ \dd W^k$, where the fields $h_k$ need not commute. A pointwise rotation flow on $\SO$ transforms the equation into a fourth-order parabolic equation with random coefficients and no stochastic integral. We prove that this equation is well posed in $C([0,T];H^2)\cap L^2(0,T;H^4)$ for every continuous rotation field, with bounds polynomial in its $C^4$ norm and locally Lipschitz dependence on it. Consequently: (i) the stochastic equation has a unique strong solution, with a deterministic $L^2$ bound and moments of all orders in this strong topology; (ii) piecewise-linear Wong--Zakai approximations converge in this topology almost surely with rate $n^{-1/2+\varepsilon}$, and in $L^p(\Omega)$ for every $p<\infty$ with rate $(\log n)^{-\beta}$ for every $\beta>0$; (iii) approximations with prescribed signed areas $c_{ij}$ converge to the equation with the additional drift $\sum_{i<j}c_{ij}\,u\times(h_i\times h_j)$. For commuting fields the solution is a locally Lipschitz function of the driving path, and the support of its law is the closure of the solutions driven by piecewise smooth paths.
\end{abstract}

\maketitle



\section{Introduction}

\subsection*{The model}
The Landau--Lifshitz--Gilbert (LLG) equation \cite{LL35,Gilbert04} describes the magnetisation $u\in\R^3$ of a ferromagnet at low temperature and preserves $\abs{u}$. Near the Curie temperature $\abs{u}$ may change; this regime is described by the Landau--Lifshitz--Bloch (LLB) equation \cite{Garanin97}. Baryakhtar \cite{Bar84} proposed a model with both local (relativistic) and non-local (exchange) damping, used in micromagnetics \cite{DVV13} and magnonics \cite{Wang15}. Following \cite{ST23}, the Landau--Lifshitz--Baryakhtar (LLBar) equation reads
\[
\partial_t u=\lambda_r H(u)-\lambda_e\Delta H(u)-\gamma\,u\times H(u),\qquad H(u)=\Delta u+\kappa_1u-\kappa_2\abs{u}^2u ,
\]
with damping constants $\lambda_r,\lambda_e>0$, gyromagnetic constant $\gamma\in\R$, and $\kappa_1,\kappa_2$ from the free energy. The term $-\lambda_e\Delta H(u)$ makes it a fourth-order parabolic equation; this is the property we use.

Thermal fluctuations are modelled by a random field added to $H(u)$ in the precession term \cite{Brown63}, in the Stratonovich sense \cite{GPL98}. We study
\begin{equation}\label{eq:sllbar}
\dd u=\bigl[\lambda_r H(u)-\lambda_e\Delta H(u)-\gamma\,u\times H(u)\bigr]\dd t+\sum_{k=1}^N (u\times h_k)\circ \dd W^k,\qquad u(0)=u_0,
\end{equation}
on $\T^d$, $d\in\{1,2,3\}$, with independent Brownian motions $W^k$ and smooth fields $h_k$. The $k$-th noise term rotates $u(x)$ about $h_k(x)$, so $\abs{u}$ is not changed by the noise. The matrices $A_k(x)$, $A_k(x)v=v\times h_k(x)$, need not commute; isotropic noise $h_k=\sigma e_k$, $k=1,2,3$, is an example.

\subsection*{Known results}
For the stochastic LLG equation see \cite{BGJ13,BGJ17,BBNP14}, and for the stochastic LLB equation \cite{BGL20}. The deterministic LLBar equation is globally well posed for $d\le3$ \cite{ST23}. For the stochastic LLBar equation on bounded domains, $d\le3$, \cite{GST26} proved existence of global martingale solutions that are strong in the PDE sense, pathwise uniqueness, existence of invariant measures, and convergence to the stochastic LLB equation as $\lambda_e\to0$. Further results concern well-posedness and invariant measures \cite{XZL26}, the whole space $\R^d$ \cite{LX26}, L\'evy noise and large deviations \cite{XLZ26}, small-time asymptotics \cite{MS26}, and critical spaces \cite{BEMO26}.

\subsection*{Wong--Zakai approximations}
The Stratonovich form is justified by the Wong--Zakai principle: solutions driven by smooth approximations of $W$ converge to the Stratonovich solution. This was proved in \cite{WZ65} for one-dimensional SDEs; see \cite{McShane72}, \cite[Chapter~VI, Section~7]{IW89} and the survey \cite{Tw96}. For SPDEs see \cite{BF95,TZ06}, rates in \cite{GS06}, a singular case in \cite{HP15}, and abstract results for locally monotone equations in \cite{MaZhu19,KKM23}. For micromagnetic models, \cite{BMM19,MMP19} treat the one-dimensional stochastic LLG equation and \cite{GM22,G24} the stochastic LLB equation, by the Doss--Sussmann transformation \cite{Doss77,Sussmann78} with a single Brownian motion, for which the rotation is explicit, $\exp(W(t)A_1(x))$. Several Brownian motions were treated for the one-dimensional LLG equation by rough paths \cite{FHM21,GH23}. For the stochastic LLBar equation, \cite{MS26b} uses this approach with one Brownian motion in $d=1$.

\subsection*{Non-commuting noise}
If the $A_k(x)$ do not commute, $\exp\bigl(\sum_kW^k(t)A_k(x)\bigr)$ is not the flow of the noise; the flow also depends on the L\'evy areas. Consequently, Wong--Zakai limits depend on the approximation \cite{McShane72,IW89}, and for genuinely non-commuting noise, approximations using only Brownian increments face the classical strong order-$\tfrac12$ barrier caused by unresolved L\'evy areas \cite{CC80}. This is why rough paths are usually used. For the stochastic LLG equation, \cite{GGL20} instead obtained the rotation from a linear SDE and proved convergence of a finite element scheme to a weak martingale solution.

\subsection*{Approach and results}
Following \cite{GGL20}, let $R(t,x)\in\SO$ solve the linear Stratonovich equation
\[
\dd R=\sum_{k=1}^NA_k(x)R\circ\dd W^k,\qquad R(0,x)=I,
\]
with $x$ as a parameter (the \emph{rotation flow}), and write $u=Rm$. Then $m$ solves the deterministic LLBar equation with $\Delta$ replaced by the covariant Laplacian $L_R=R^{\top}\Delta R$: a fourth-order parabolic equation with random smooth coefficients and no stochastic integral, which we treat path by path. Since $L_R=\Delta+B_R$ with $B_R$ of first order, the leading operator $\lambda_e\Delta^2$ does not depend on $R$, and our estimates never differentiate $R$ in time, which is only continuous. We prove:
\begin{enumerate}[leftmargin=2em,label=(\arabic*)]
\item $u=Rm$ solves \eqref{eq:sllbar} if and only if $m$ solves the transformed equation (Proposition~\ref{prop:equiv});
\item for every deterministic rotation field $R\in C([0,T];C^4)$ the transformed equation is well posed in $C([0,T];H^2)\cap L^2(0,T;H^4)$, with bounds polynomial in $\norm{R}_{C([0,T];C^4)}$ and locally Lipschitz dependence on $R$ (Theorem~\ref{thm:A});
\item \eqref{eq:sllbar} has a unique strong solution, with a deterministic $L^2$ bound and moments of all orders in $C([0,T];H^2)\cap L^2(0,T;H^4)$ (Theorem~\ref{thm:B});
\item the piecewise-linear Wong--Zakai approximations converge in $C([0,T];H^2)\cap L^2(0,T;H^4)$ almost surely with rate $n^{-1/2+\varepsilon}$ (Theorem~\ref{thm:C});
\item they converge in $L^p(\Omega;C([0,T];H^2)\cap L^2(0,T;H^4))$ for every $p<\infty$, with rate $(\log n)^{-\beta}$ for every $\beta>0$, and with rate $(\log(1+n)/n)^{1/2}$ on events of probability close to one (Corollary~\ref{cor:Lp});
\item for commuting fields the solution is a locally Lipschitz function of the driving path, so all uniformly convergent piecewise smooth approximations have the same limit, and the support of its law in the strong topology is the closure of the solutions driven by smooth paths (Corollaries~\ref{cor:commuting} and~\ref{cor:support});
\item for non-commuting fields this fails: adding loops with signed area rates $c_{ij}$ to the interpolation gives the limit equation with the additional drift $\sum_{i<j}c_{ij}\,u\times(h_i\times h_j)$ (Theorem~\ref{thm:D}).
\end{enumerate}

\subsection*{Novelty}
\emph{Strong solutions.} Existence and pathwise uniqueness are known in related settings \cite{GST26,XZL26,BEMO26,LX26}, including moment bounds in the strong variational setting \cite{BEMO26}. New is a pathwise construction without compactness, with an estimate that is polynomial in the $C^4$ norm of an arbitrary continuous rotation field and locally Lipschitz in it. It gives moments of all orders and also controls the non-adapted Wong--Zakai approximations.

\emph{Wong--Zakai approximation.} The abstract theorems \cite{MaZhu19,KKM23} concern adapted, delayed interpolations and a weaker topology, and do not apply as stated for $d=3$ in the natural Gelfand triple (Remark~\ref{rem:monotone}). Theorem~\ref{thm:C} and Corollary~\ref{cor:Lp} cover $d\le3$ and several non-commuting noises, in the strong topology, almost surely with a rate and in $L^p(\Omega)$.

\emph{Limits with area.} The area-induced drift is classical for SDEs \cite{McShane72,Sussmann78,IW89} and rough differential equations \cite{FO09}. Theorem~\ref{thm:D} identifies the area-corrected limit for the stochastic LLBar equation with general multidimensional precession noise, in the strong topology and with a rate.

\emph{Comparison with \cite{MS26b}.} In \cite{MS26b} (one Brownian motion, spin-transfer torque, an interval) the rotation is explicit and the solution depends continuously on the driving path; this gives a Wong--Zakai approximation and a support theorem in $C([0,T];H^1)\cap L^2(0,T;H^3)$. One Brownian motion is a special case of commuting fields, for which Corollaries~\ref{cor:commuting} and~\ref{cor:support} give the analogous results for $d\le3$ in the stronger topology $X_T$. For non-commuting fields the rotation flow is not explicit and carries the L\'evy-area information, the solution is not continuous in the driving path (Remark~\ref{rem:area}), and the limit depends on the approximation (Theorem~\ref{thm:D}); we also prove rates. On the other hand, we work on the torus and without spin torque.

\subsection*{A numerical scheme}
The transformation suggests a rotation-splitting scheme, with an exact rotation at every vertex for the noise and a linearly implicit drift step; it will be studied in a companion paper. Proposition~\ref{prop:scheme} covers its noise part. For finite elements for LLBar and related models see \cite{S25,GSTfem,S26mid,S26sllb,GLT16,GJL25,BBNP14}.

\subsection*{Organisation}
Section~\ref{sec:setting} states the main results. Section~\ref{sec:transform} constructs the rotation flow and proves the equivalence of the stochastic and transformed equations. Section~\ref{sec:pathwise} treats the transformed equation for a fixed rotation field, including the polynomial a priori bounds; Section~\ref{sec:spde} treats the stochastic equation; and Section~\ref{sec:wz} treats the Wong--Zakai approximations, the commuting case and the limits with area. Section~\ref{sec:open} lists open problems.

\section{Setting and main results}\label{sec:setting}

Throughout, $T>0$ is fixed. The proofs are in Sections~\ref{sec:transform}--\ref{sec:wz}.

\subsection{Notation and conventions}\label{sec:notation}

\subsubsection*{Vectors and matrices}
For $a,b\in\R^3$ we write $a\cdot b$ for the Euclidean inner product, $\abs{a}$ for the Euclidean norm and $a\times b$ for the vector product. The space $\R^{3\times3}$ of real $3\times3$ matrices carries the operator norm $\abs{M}=\sup_{\abs{v}=1}\abs{Mv}$; $M^{\top}$ is the transpose, $I$ the identity and $[M,M']=MM'-M'M$ the commutator. The rotation group is
\[
\SO=\{Q\in\R^{3\times3}:\ Q^{\top}Q=I,\ \det Q=1\}.
\]
For $b=(b_1,b_2,b_3)\in\R^3$ we denote by $A(b)$ the matrix of the linear map $v\mapsto v\times b$, that is,
\begin{equation}\label{eq:Ab}
A(b)=\begin{pmatrix}0&b_3&-b_2\\-b_3&0&b_1\\b_2&-b_1&0\end{pmatrix},\qquad A(b)v=v\times b\quad\text{for all }v\in\R^3 .
\end{equation}
The map $b\mapsto A(b)$ is linear, $A(b)^{\top}=-A(b)$ and $\abs{A(b)}=\abs{b}$.

\subsubsection*{Function spaces on the torus}
Let $\T^d=(\R/2\pi\mathbb Z)^d$, with Lebesgue measure $\dd x$ and volume $\abs{\T^d}=(2\pi)^d$. For $1\le p\le\infty$, $L^p=L^p(\T^d;\R^3)$ with norm $\norm{\cdot}_{L^p}$. The inner product and norm of $L^2$ are written
\[
\ip{v}{w}=\int_{\T^d}v(x)\cdot w(x)\,\dd x,\qquad\norm{v}=\ip{v}{v}^{1/2}.
\]
For $s\ge0$, $H^s=H^s(\T^d;\R^3)$ is the Sobolev space with norm
\[
\norm{v}_{H^s}^2=(2\pi)^d\sum_{\xi\in\mathbb Z^d}(1+\abs{\xi}^2)^s\abs{\hat v(\xi)}^2,\qquad\hat v(\xi)=(2\pi)^{-d}\int_{\T^d}v(x)e^{-i\xi\cdot x}\,\dd x ,
\]
so that $H^0=L^2$ with equal norms. We write $\partial_i=\partial/\partial x_i$, $\nabla=(\partial_1,\dots,\partial_d)$ and $\Delta=\sum_{i=1}^d\partial_i^2$, applied componentwise to vector fields. For $v\in H^1$ we put $\abs{\nabla v}^2=\sum_{i=1}^d\abs{\partial_iv}^2$ and $\norm{\nabla v}^2=\int_{\T^d}\abs{\nabla v}^2\,\dd x$; similarly $\norm{\abs{v}\abs{\nabla v}}^2=\int_{\T^d}\abs{v}^2\abs{\nabla v}^2\,\dd x$.

\subsubsection*{Rotation fields}
For an integer $j\ge0$, $C^j=C^j(\T^d;\R^{3\times3})$ is the space of $j$ times continuously differentiable matrix fields, with norm
\[
\norm{Q}_{C^j}=\max_{\abs{\alpha}\le j}\ \sup_{x\in\T^d}\abs{\partial^\alpha Q(x)} ,
\]
and $C^j(\T^d;\SO)$ is the subset of fields with values in $\SO$. For $Q\in C^j$ and $v\in H^s$ with $s\le j$ an integer, $Qv$ denotes the pointwise product $x\mapsto Q(x)v(x)$, and $\norm{Qv}_{H^s}\le c\norm{Q}_{C^s}\norm{v}_{H^s}$. We write $C([0,T];C^j(\T^d;\SO))$ for the set of continuous maps $R\colon[0,T]\to C^j$ with $R(t,x)\in\SO$ for all $(t,x)$, and
\[
\norm{R}_{C([0,T];C^j)}=\sup_{t\in[0,T]}\norm{R(t)}_{C^j}.
\]
An element of $C([0,T];C^4(\T^d;\SO))$ is called a \emph{rotation field}; these form a closed subset of $C([0,T];C^4)$, whose norm we use for distances.

\subsubsection*{Spaces of time-dependent functions}
We use
\[
X_T=C([0,T];H^2)\cap L^2(0,T;H^4),\qquad \MRs_T=L^2(0,T;H^4)\cap H^1(0,T;L^2),
\]
with norms
\[
\norm{m}_{X_T}^2=\sup_{t\in[0,T]}\norm{m(t)}_{H^2}^2+\int_0^T\norm{m(t)}_{H^4}^2\,\dd t,\qquad
\norm{m}_{\MRs_T}^2=\int_0^T\bigl(\norm{m(t)}_{H^4}^2+\norm{\partial_tm(t)}^2\bigr)\dd t .
\]
Since $\MRs_T\hookrightarrow C([0,T];H^2)$ \cite{LM72}, $\MRs_T\subset X_T$. Paths starting at the origin form the space
\[
\mathcal W_T=\{w\in C([0,T];\R^N):\ w(0)=0\},\qquad\norm{w}_\infty=\sup_{t\in[0,T]}\abs{w(t)} .
\]
A path $w\in\mathcal W_T$ is \emph{piecewise $C^1$} if it is continuously differentiable on each interval of a finite partition of $[0,T]$.

\subsubsection*{Generic constants}
We write $x^+=\max\{x,0\}$ and $x\vee y=\max\{x,y\}$. The letter $c$ denotes a positive constant and $P(\cdot)$ a polynomial with non-negative coefficients, both depending only on $d$ and $\lambda_r,\lambda_e,\gamma,\kappa_1,\kappa_2$, and changing from line to line. Other dependences are indicated; in Section~\ref{sec:wz} constants may also depend on the noise fields. In Definition~\ref{def:loops}, Theorem~\ref{thm:D}, Remark~\ref{rem:area} and Section~\ref{sec:proofD}, $c=(c_{ij})$ denotes a fixed matrix of area rates, not a generic constant.

\subsection{The equation and the notion of solution}\label{sec:equation}

With $H(u)=\Delta u+\kappa_1u-\kappa_2\abs{u}^2u$, the drift is, for $u\in H^4$,
\begin{equation}\label{eq:F}
F(u)=\lambda_rH(u)-\lambda_e\Delta H(u)-\gamma\,u\times H(u).
\end{equation}
Since $u\times u=0$,
\begin{equation}\label{eq:Fexpanded}
F(u)=-\lambda_e\Delta^2u+(\lambda_r-\lambda_e\kappa_1)\Delta u+\lambda_r\kappa_1u-\lambda_r\kappa_2\abs{u}^2u+\lambda_e\kappa_2\Delta(\abs{u}^2u)-\gamma\,u\times\Delta u .
\end{equation}
For $d\le3$, $H^2$ is an algebra contained in $L^\infty$, so $F\colon H^4\to L^2$ and $F(u)\in L^2(0,T;L^2)$ for $u\in X_T$.

\begin{assumption}\label{ass}
\begin{enumerate}[leftmargin=2em,label=\textup{(\roman*)}]
\item \textup{(Dimension and parameters.)} $d\in\{1,2,3\}$; $\lambda_r>0$, $\lambda_e>0$, $\kappa_2>0$, and $\gamma,\kappa_1\in\R$.
\item \textup{(Noise.)} $N\ge1$ and $h_1,\dots,h_N\in C^\infty(\T^d;\R^3)$. $W=(W^1,\dots,W^N)$ is a standard $N$-dimensional $(\mathcal F_t)$-Brownian motion on a filtered probability space $(\Omega,\mathcal F,(\mathcal F_t)_{t\ge0},\P)$ satisfying the usual conditions; that is, $W$ is $(\mathcal F_t)$-adapted and $W(t+r)-W(t)$ is independent of $\mathcal F_t$ for all $t,r\ge0$.
\item \textup{(Initial datum.)} $u_0\in H^2$ is deterministic.
\end{enumerate}
\end{assumption}

For $x\in\T^d$ we write
\[
A_k(x)=A(h_k(x)),\qquad\text{so that}\qquad A_k(x)v=v\times h_k(x).
\]
The fields \emph{commute} if $h_k(x)\times h_l(x)=0$ for all $x,k,l$; by Lemma~\ref{lem:algebra}, this means that all $A_k(x)$ commute. Only finitely many derivatives of the $h_k$ are used, but we do not track their number. Since $u\mapsto A_ku$ is linear, the Stratonovich correction is $\tfrac12A_k^2u$:
\[
(u\times h_k)\circ\dd W^k=(u\times h_k)\,\dd W^k+\tfrac12(u\times h_k)\times h_k\,\dd t .
\]

\begin{definition}[Strong solution]\label{def:sol}
Let Assumption~\ref{ass} hold. A \emph{strong solution} of \eqref{eq:sllbar} on $[0,T]$ is an $(\mathcal F_t)$-adapted $H^2$-valued process $u=(u(t))_{t\in[0,T]}$ whose paths belong to $X_T$ almost surely and which satisfies, almost surely, for all $t\in[0,T]$,
\begin{equation}\label{eq:ito}
u(t)=u_0+\int_0^t\Bigl[F(u(s))+\tfrac12\sum_{k=1}^N(u(s)\times h_k)\times h_k\Bigr]\dd s+\sum_{k=1}^N\int_0^t(u(s)\times h_k)\,\dd W^k(s)
\end{equation}
as an identity in $L^2$; the integrands $u\times h_k$ are continuous and adapted in $L^2$, so the stochastic integrals are defined. We say that the strong solution is \emph{unique} if any two strong solutions $u,\bar u$ on $[0,T]$ satisfy $\P(u(t)=\bar u(t)\text{ for all }t\in[0,T])=1$.
\end{definition}

\subsection{The rotation flow}\label{sec:flowdef}

\begin{definition}[Rotation flow]\label{def:flow}
Let Assumption~\ref{ass} hold. The \emph{rotation flow} is the $(\mathcal F_t)$-adapted process $R=(R(t,x))_{t\in[0,T],\,x\in\T^d}$ with values in $\SO$ such that, almost surely, $R\in C([0,T];C^j(\T^d;\SO))$ for every $j\ge0$, and such that for every $x\in\T^d$, almost surely, for all $t\in[0,T]$,
\begin{equation}\label{eq:R}
R(t,x)=I+\sum_{k=1}^N\int_0^tA_k(x)R(s,x)\,\dd W^k(s)+\frac12\sum_{k=1}^N\int_0^tA_k(x)^2R(s,x)\,\dd s .
\end{equation}
\end{definition}
 By Lemma~\ref{lem:flow}, the rotation flow exists, is unique up to indistinguishability, and
\begin{equation}\label{eq:rho}
\rho=\norm{R}_{C([0,T];C^4)}
\end{equation}
has moments of all orders; almost every path of $R$ is a rotation field. If the fields commute, $R(t,x)=\exp\bigl(\sum_kW^k(t)A_k(x)\bigr)$ (Remark~\ref{rem:commflow}).

\subsection{Covariant operators and the transformed equation}\label{sec:TEdef}

Let $Q\in C^2(\T^d;\SO)$. For $i=1,\dots,d$ define the matrix field $\Gamma_i^Q$ and the \emph{covariant derivative} $D_i^Q$ by
\begin{equation}\label{eq:D}
\Gamma_i^Q=Q^{\top}\partial_iQ,\qquad D_i^Qv=\partial_iv+\Gamma_i^Qv=Q^{\top}\partial_i(Qv)\qquad(v\in H^1),
\end{equation}
and the \emph{covariant Laplacian} by
\begin{equation}\label{eq:LQ}
L_Qv=\sum_{i=1}^dD_i^QD_i^Qv=Q^{\top}\Delta(Qv)\qquad(v\in H^2).
\end{equation}
We write $\abs{D^Qv}^2=\sum_i\abs{D_i^Qv}^2$ and $\norm{D^Qv}^2=\int_{\T^d}\abs{D^Qv}^2\,\dd x$. For $Q\in C^4(\T^d;\SO)$ and $v\in H^4$, the \emph{transformed effective field} and the \emph{transformed drift} are
\begin{equation}\label{eq:FQ}
\cH_Q(v)=L_Qv+\kappa_1v-\kappa_2\abs{v}^2v,\qquad
F_Q(v)=\lambda_r\cH_Q(v)-\lambda_eL_Q\cH_Q(v)-\gamma\,v\times\cH_Q(v).
\end{equation}
These are $H$ and $F$ with $\partial_i$ replaced by $D_i^Q$, and by Lemma~\ref{lem:gauge}
\begin{equation}\label{eq:conj}
F_Q(v)=Q^{\top}F(Qv)\qquad\text{for all }v\in H^4 .
\end{equation}
In particular $F_Q\colon H^4\to L^2$.

\begin{definition}[Transformed equation]\label{def:TE}
Let $R\in C([0,T];C^4(\T^d;\SO))$ be a rotation field and $m_0\in H^2$. A \emph{solution of the transformed equation} with rotation field $R$ and initial datum $m_0$ is a function $m\in\MRs_T$ such that $m(0)=m_0$ and
\begin{equation}\label{eq:TE}
\partial_tm(t)=F_{R(t)}\bigl(m(t)\bigr)\qquad\text{in }L^2,\ \text{for almost every }t\in(0,T).
\end{equation}
\end{definition}

\subsection{Constants and energy}\label{sec:constants}
Put
\begin{equation}\label{eq:K0}
a_0=\lambda_r\kappa_1^{+}+\frac{\bigl((\lambda_e\kappa_1-\lambda_r)^{+}\bigr)^2}{2\lambda_e},\qquad
C_0=\frac{a_0^2\,\abs{\T^d}}{\lambda_r\kappa_2},
\end{equation}
and
\begin{equation}\label{eq:K0v}
K_0(v)=\max\Bigl\{\norm{v}^2,\ \frac{a_0\,\abs{\T^d}}{\lambda_r\kappa_2}\Bigr\}\quad(v\in L^2),\qquad
E_0(v)=1+\norm{v}_{H^1}^2+\norm{v}_{L^4}^4\quad(v\in H^1).
\end{equation}
The \emph{energy} of $v\in H^1$ is
\begin{equation}\label{eq:energy}
\cE(v)=\frac12\norm{\nabla v}^2+\frac{\kappa_2}{4}\norm{v}_{L^4}^4-\frac{\kappa_1}{2}\norm{v}^2 ;
\end{equation}
formally $H(u)=-\delta\cE/\delta u$.

\subsection{Main results I: the transformed equation and the stochastic equation}\label{sec:mainI}

The first result is deterministic.

\begin{theorem}[Pathwise theory]\label{thm:A}
Let Assumption~\ref{ass}\textup{(i)} hold, let $R$ be a rotation field and $m_0\in H^2$.
\begin{enumerate}[leftmargin=2em,label=\textup{(\roman*)}]
\item \textup{(Well-posedness.)} The transformed equation with rotation field $R$ and initial datum $m_0$ has a unique solution $m\in\MRs_T$ in the sense of Definition~\ref{def:TE}.
\item \textup{(Bounds.)} Let $\rhoR=\norm{R}_{C([0,T];C^4)}$ and write $D=D^{R(t)}$, $L=L_{R(t)}$, $\cH=\cH_{R(t)}(m(t))$. Then:
\begin{enumerate}[leftmargin=1.6em,label=\textup{(\alph*)}]
\item for all $t\in[0,T]$, with constants independent of $R$,
\begin{gather*}
\norm{m(t)}^2\le K_0(m_0),\\
\norm{m(t)}^2+\int_0^t\Bigl(\lambda_e\norm{Lm}^2+2\lambda_e\kappa_2\norm{\abs{m}\abs{Dm}}^2+\lambda_r\kappa_2\norm{m}_{L^4}^4\Bigr)\dd s\le\norm{m_0}^2+C_0t ;
\end{gather*}
\item $\displaystyle\sup_{t\in[0,T]}\norm{\nabla m(t)}^2+\int_0^T\bigl(\norm{\cH}^2+\norm{D\cH}^2\bigr)\dd t\le P(\rhoR)\,(1+T)\,E_0(m_0)$;
\item $\displaystyle\norm{m}_{X_T}^2+\norm{\partial_tm}_{L^2(0,T;L^2)}^2\le c\norm{m_0}_{H^2}^2+P(\rhoR)\,(1+T)^8\,E_0(m_0)^7$.
\end{enumerate}
\item \textup{(Lipschitz dependence.)} There is a function $\Psi\colon[0,\infty)^3\to[1,\infty)$, continuous and non-decreasing in each argument and depending only on $d$ and the parameters, with the following property. Let $\rhoR\ge1$ and $M_0\ge0$. If $R^1,R^2$ are rotation fields with $\norm{R^i}_{C([0,T];C^4)}\le\rhoR$, and $m^1,m^2$ are the corresponding solutions with initial data satisfying $\norm{m_0^i}_{H^2}\le M_0$, then
\[
\norm{m^1-m^2}_{X_T}+\norm{R^1m^1-R^2m^2}_{X_T}\le\Psi(\rhoR,T,M_0)\Bigl(\norm{m_0^1-m_0^2}_{H^2}+\norm{R^1-R^2}_{C([0,T];C^4)}\Bigr).
\]
Moreover, $\Psi(\rhoR,T,M_0)\le\exp\bigl(P_\Psi(\rhoR,T,M_0)\bigr)$ for a polynomial $P_\Psi$ with non-negative coefficients depending only on $d$ and the parameters.
\end{enumerate}
\end{theorem}

The bound (a) does not depend on $R$, and (b), (c) are polynomial in $\norm{R}_{C([0,T];C^4)}$. Since the rotation flow has moments of all orders, this gives a deterministic $L^2$ bound and moments of all orders in $X_T$ in Theorem~\ref{thm:B}.

\begin{theorem}[Stochastic equation]\label{thm:B}
Let Assumption~\ref{ass} hold and let $R$ be the rotation flow of Definition~\ref{def:flow}.
\begin{enumerate}[leftmargin=2em,label=\textup{(\roman*)}]
\item \textup{(Well-posedness.)} Equation \eqref{eq:sllbar} has a unique strong solution $u$ on $[0,T]$. Moreover $u=Rm$, where $m=R^{\top}u$ and, for almost every $\omega$, the path $m(\omega)$ is the solution of the transformed equation with rotation field $R(\omega)$ and initial datum $u_0$.
\item \textup{(Deterministic bounds.)} Almost surely, for all $t\in[0,T]$,
\begin{gather*}
\norm{u(t)}^2\le K_0(u_0),\\
\norm{u(t)}^2+\int_0^t\Bigl(\lambda_e\norm{\Delta u}^2+2\lambda_e\kappa_2\norm{\abs{u}\abs{\nabla u}}^2+\lambda_r\kappa_2\norm{u}_{L^4}^4\Bigr)\dd s\le\norm{u_0}^2+C_0t ,
\end{gather*}
where $K_0(u_0)$ and $C_0$ are the deterministic constants of \eqref{eq:K0}--\eqref{eq:K0v}.
\item \textup{(Moments.)} For every $p\in[1,\infty)$,
\[
\E\Bigl[\sup_{t\in[0,T]}\norm{u(t)}_{H^2}^{p}+\Bigl(\int_0^T\norm{u(t)}_{H^4}^2\,\dd t\Bigr)^{p/2}\Bigr]<\infty .
\]
\end{enumerate}
\end{theorem}

By Corollary~\ref{cor:global}, the solution extends to $[0,\infty)$.

\subsection{Main results II: Wong--Zakai approximations}\label{sec:mainII}

\subsubsection*{Equations driven by smooth paths}
Let $w\in\mathcal W_T$ be piecewise $C^1$. A \emph{solution of the equation driven by $w$} is a function $u\in\MRs_T$ with $u(0)=u_0$ such that
\begin{equation}\label{eq:driven}
\partial_tu(t)=F(u(t))+\sum_{k=1}^N\bigl(u(t)\times h_k\bigr)\,\dot w^k(t)\qquad\text{in }L^2,\ \text{for almost every }t\in(0,T).
\end{equation}
It exists and is unique by Lemma~\ref{lem:detequiv}.

\subsubsection*{Piecewise-linear approximation}
For $n\in\N$ let
\[
\tau=\frac Tn,\qquad t_j=j\tau\quad(j=0,\dots,n),\qquad\Delta_jW=W(t_{j+1})-W(t_j)\quad(j=0,\dots,n-1).
\]
The \emph{piecewise-linear interpolation} of $W$ on this grid is the random path $W_n\in\mathcal W_T$ defined by
\begin{equation}\label{eq:Wn}
W_n(t)=W(t_j)+\frac{t-t_j}{\tau}\,\Delta_jW\qquad\text{for }t\in[t_j,t_{j+1}],\quad j=0,\dots,n-1 .
\end{equation}
The \emph{Wong--Zakai approximation} $u_n$ is, for each $\omega$, the solution of the equation driven by $W_n(\omega)$:
\begin{equation}\label{eq:WZ}
\partial_tu_n=F(u_n)+\sum_{k=1}^N(u_n\times h_k)\,\dot W_n^k,\qquad u_n(0)=u_0 .
\end{equation}
On $(t_j,t_{j+1})$ this is the LLBar equation with an additional precession about the constant field $\tau^{-1}\sum_k\Delta_jW^kh_k$.

\begin{theorem}[Wong--Zakai approximation]\label{thm:C}
Let Assumption~\ref{ass} hold, let $u$ be the strong solution of \eqref{eq:sllbar} and $u_n$ the Wong--Zakai approximation \eqref{eq:WZ}. Then for every $\varepsilon\in(0,\tfrac12)$ there is an almost surely finite random variable $\Xi_\varepsilon$ such that
\[
\norm{u_n-u}_{X_T}\le\Xi_\varepsilon\,n^{-\frac12+\varepsilon}\qquad\text{almost surely, for all }n\in\N .
\]
In particular $u_n\to u$ in $C([0,T];H^2)\cap L^2(0,T;H^4)$ almost surely.
\end{theorem}

Moments of $\Xi_\varepsilon$ are not known (Remark~\ref{rem:Lprates}); the following corollary gives $L^p$ results. Let $R_n$ be the rotation field of $W_n$, that is, the solution of $\partial_tR_n=\sum_k\dot W_n^k\,A_k(x)R_n$, $R_n(0,x)=I$ (Section~\ref{sec:smoothpaths}).

\begin{corollary}[$L^p$ convergence]\label{cor:Lp}
Let Assumption~\ref{ass} hold, let $u$ and $u_n$ be as in Theorem~\ref{thm:C}, and let $p\in[1,\infty)$.
\begin{enumerate}[leftmargin=2em,label=\textup{(\roman*)}]
\item \textup{(Localised rate.)} For $r\ge1$ and $n\in\N$ let $\Omega_{n,r}=\bigl\{\norm{R}_{C([0,T];C^4)}\le r,\ \norm{R_n}_{C([0,T];C^4)}\le r\bigr\}$. There is $C=C(p,r,T,u_0)$, independent of $n$, such that
\[
\E\bigl[\mathbf 1_{\Omega_{n,r}}\norm{u_n-u}_{X_T}^p\bigr]\le C\Bigl(\frac{\log(1+n)}{n}\Bigr)^{p/2}\qquad\text{for all }n\in\N .
\]
For every $q\ge1$, $\P(\Omega\setminus\Omega_{n,r})\le C_q\,r^{-q}$ with $C_q$ independent of $n$ and $r$.
\item \textup{(Convergence in $L^p(\Omega;X_T)$.)} $\sup_n\E\norm{u_n}_{X_T}^p<\infty$ and $\E\norm{u_n-u}_{X_T}^p\to0$ as $n\to\infty$. Moreover, $\norm{u_n(t)}^2,\norm{u(t)}^2\le K_0(u_0)$ for all $t$ and $n$, almost surely.
\item \textup{(Inverse-logarithmic rate.)} For every $\beta>0$ there is $C=C(p,\beta,T,u_0)$ such that $\bigl(\E\norm{u_n-u}_{X_T}^p\bigr)^{1/p}\le C(\log n)^{-\beta}$ for all $n\ge2$.
\item \textup{(Rate in probability.)} For every $\varepsilon\in(0,\tfrac12)$, $\displaystyle\lim_{M\to\infty}\sup_{n\in\N}\P\Bigl(n^{\frac12-\varepsilon}\norm{u_n-u}_{X_T}>M\Bigr)=0$.
\end{enumerate}
\end{corollary}

If the fields commute, Theorem~\ref{thm:C} can be strengthened as follows.

\begin{corollary}[Commuting fields]\label{cor:commuting}
Let Assumption~\ref{ass} hold and assume that the fields $h_1,\dots,h_N$ commute. Then there is a map $\cS\colon\mathcal W_T\to X_T$, Lipschitz continuous on bounded subsets of $\mathcal W_T$, such that:
\begin{enumerate}[leftmargin=2em,label=\textup{(\roman*)}]
\item for every piecewise $C^1$ path $w\in\mathcal W_T$, $\cS(w)$ is the solution of the equation \eqref{eq:driven} driven by $w$;
\item $u=\cS(W)$ almost surely, where $u$ is the strong solution of \eqref{eq:sllbar}.
\end{enumerate}
Consequently, if $(W_n)_{n\in\N}$ is any sequence of random piecewise $C^1$ paths in $\mathcal W_T$ with $\norm{W_n-W}_\infty\to0$ almost surely, and $u_n$ is the solution of the equation driven by $W_n$, then there is an almost surely finite random variable $\Xi$ such that
\[
\norm{u_n-u}_{X_T}\le\Xi\,\norm{W_n-W}_{\infty}\qquad\text{almost surely, for all }n\in\N .
\]
For the piecewise-linear interpolation \eqref{eq:Wn}, $\norm{u_n-u}_{X_T}\le\Xi'\,(\log n/n)^{1/2}$ almost surely, for all $n\ge2$, with $\Xi'$ almost surely finite.
\end{corollary}

\begin{corollary}[Support theorem for commuting fields]\label{cor:support}
Let Assumption~\ref{ass} hold, assume that the fields $h_1,\dots,h_N$ commute, and let $u$ be the strong solution of \eqref{eq:sllbar}. Then $u$ is almost surely equal to an $X_T$-valued random variable, and the support of its law $\mu_u$ on $X_T$ is
\[
\operatorname{supp}\mu_u=\overline{\bigl\{u^w:\ w\in\mathcal W_T\text{ piecewise }C^1\bigr\}}^{\,X_T},
\]
where $u^w$ is the solution of the equation \eqref{eq:driven} driven by $w$. The same holds with ``piecewise $C^1$'' replaced by ``piecewise linear''. In particular, this applies for $N=1$.
\end{corollary}

\subsubsection*{Approximations with area}
Without commutation Corollary~\ref{cor:commuting} fails, as small loops show. Let $N\ge2$ and let $c=(c_{ij})_{i,j=1}^N$ be a non-zero antisymmetric matrix; $c_{ij}$, $i<j$, is the signed area per unit time to be added in the $(w_i,w_j)$-plane. Let $(i_1,j_1),\dots,(i_\nu,j_\nu)$ be the pairs $i<j$ with $c_{ij}\ne0$, in lexicographic order. For $l=1,\dots,\nu$ put $\eta_l=(\abs{c_{i_lj_l}}\tau)^{1/2}$ and $(k_l,k_l')=(i_l,j_l)$ if $c_{i_lj_l}>0$, $(k_l,k_l')=(j_l,i_l)$ if $c_{i_lj_l}<0$.

\begin{definition}[Interpolation with loops]\label{def:loops}
For $n\in\N$ let $t_{j,i}=t_j+i\tau/(4\nu+1)$, $i=0,\dots,4\nu+1$, and $\theta=(t-t_{j,i})(4\nu+1)/\tau\in[0,1]$ on $[t_{j,i},t_{j,i+1}]$. The path $\widetilde W_n\in\mathcal W_T$ is defined on each $[t_j,t_{j+1}]$ by $\widetilde W_n(t)=W(t_j)+\theta\,\Delta_jW$ on $[t_{j,0},t_{j,1}]$ and, for $l=1,\dots,\nu$, with $e_1,\dots,e_N$ the standard basis of $\R^N$,
\[
\widetilde W_n(t)=W(t_{j+1})+\eta_l\times
\begin{cases}
\theta e_{k_l}, & t\in[t_{j,4l-3},t_{j,4l-2}],\\
e_{k_l}+\theta e_{k_l'}, & t\in[t_{j,4l-2},t_{j,4l-1}],\\
(1-\theta)e_{k_l}+e_{k_l'}, & t\in[t_{j,4l-1},t_{j,4l}],\\
(1-\theta)e_{k_l'}, & t\in[t_{j,4l},t_{j,4l+1}].
\end{cases}
\]
\end{definition}

On each step, $\widetilde W_n$ moves linearly from $W(t_j)$ to $W(t_{j+1})$ and then runs around $\nu$ squares. The $l$-th square lies in the $(w_{i_l},w_{j_l})$-plane and encloses signed area $c_{i_lj_l}\tau$, so signed area accumulates at rate $c_{ij}$ in the $(w_i,w_j)$-plane. Moreover,
\begin{equation}\label{eq:loopdist}
\norm{\widetilde W_n-W}_\infty\le2\sup_{\abs{t-s}\le\tau}\abs{W(t)-W(s)}+\bigl(2\max_{i,j}\abs{c_{ij}}\,\tau\bigr)^{1/2}\ \longrightarrow\ 0\qquad\text{almost surely as }n\to\infty .
\end{equation}

\begin{theorem}[Approximations with area]\label{thm:D}
Let Assumption~\ref{ass} hold with $N\ge2$, let $c=(c_{ij})$ be a non-zero antisymmetric matrix, and let $\widetilde u_n$ be the solution of the equation \eqref{eq:driven} driven by the path $\widetilde W_n$ of Definition~\ref{def:loops}. Then the equation
\begin{equation}\label{eq:corrected}
\dd u^c=\Bigl[F(u^c)+\sum_{i<j}c_{ij}\,u^c\times(h_i\times h_j)\Bigr]\dd t+\sum_{k=1}^N(u^c\times h_k)\circ\dd W^k,\qquad u^c(0)=u_0 ,
\end{equation}
has a unique strong solution $u^c$ on $[0,T]$, and for every $\varepsilon\in(0,\tfrac12)$ there is an almost surely finite random variable $\widetilde\Xi_\varepsilon$ such that
\[
\norm{\widetilde u_n-u^c}_{X_T}\le\widetilde\Xi_\varepsilon\,n^{-\frac12+\varepsilon}\qquad\text{almost surely, for all }n\in\N .
\]
Moreover, the conclusions of Corollary~\ref{cor:Lp} hold with $u_n$, $u$, $R_n$, $R$ replaced by $\widetilde u_n$, $u^c$, $R_{\widetilde W_n}$, $R^c$ (see Section~\ref{sec:proofD}).
\end{theorem}

\begin{remark}\label{rem:area}
Let $h_0=\sum_{i<j}c_{ij}\,h_i\times h_j$.
\textup{(a)} Both $W_n$ and $\widetilde W_n$ converge to $W$ uniformly, but the solutions converge to $u$ and $u^c$. These differ if $u_0\times h_0\not\equiv0$: otherwise, subtracting the It\^o forms \eqref{eq:ito} and \eqref{eq:ito0} gives $\int_0^tu\times h_0\,\dd s=0$ for all $t$, hence $u_0\times h_0=0$ by continuity. So the solution map on piecewise $C^1$ paths has no extension to $\mathcal W_T$ that is continuous, in the uniform norm, at the Brownian path. It is also discontinuous at the zero path: the paths consisting of the loops alone converge uniformly to $0$, their rotation fields converge in $C([0,T];C^4)$ to $e^{tA(h_0)}$ (by Lemma~\ref{lem:loop} and telescoping), and by Theorem~\ref{thm:A}(iii) and the computation in Lemma~\ref{lem:detequiv}(iii) their solutions converge to the solution of $\partial_tu=F(u)+u\times h_0$, which differs from the solution driven by $w=0$ under the same condition.
\textup{(b)} By Lemma~\ref{lem:algebra}, the additional term equals $\sum_{i<j}c_{ij}[A_j,A_i]u^c$: area rates times commutators of the noise fields, as for SDEs \cite{McShane72,Sussmann78,IW89}.
\textup{(c)} \emph{Example.} Let $N=2$, $h_1=e_1$, $h_2=e_2$, $c_{12}>0$, and let $u_0$ be constant with $u_0\times e_3\ne0$. By uniqueness and translation invariance, $u$ and $u^c$ are constant in space, and they solve the SDEs $\dd u=\lambda_r(\kappa_1-\kappa_2\abs{u}^2)u\,\dd t+\sum_k u\times e_k\circ\dd W^k$ and the same equation with the extra drift $c_{12}\,u^c\times e_3$. Their lengths solve the same ODE; the loops produce a systematic precession about $e_3$, although they vanish in the uniform norm.
\end{remark}

\section{The rotation flow and the transformed equation}\label{sec:transform}

We construct the rotation flow, develop the covariant calculus, and prove that \eqref{eq:sllbar} and \eqref{eq:TE} are equivalent. In Sections~\ref{sec:flow} and~\ref{sec:equiv} we allow an additional deterministic precession field
\begin{equation}\label{eq:h0}
h_0\in C^\infty(\T^d;\R^3),\qquad A_0(x)=A(h_0(x)).
\end{equation}
The case $h_0=\sum_{i<j}c_{ij}\,h_i\times h_j$ is needed for Theorem~\ref{thm:D}.

\subsection{Algebra}\label{sec:algebra}

\begin{lemma}\label{lem:algebra}
For $a,b,v\in\R^3$ and $Q\in\SO$:
\begin{enumerate}[leftmargin=2em,label=\textup{(\roman*)}]
\item $A(b)^{\top}=-A(b)$, and $\exp(A(b))\in\SO$;
\item $[A(a),A(b)]=A(b\times a)$; in particular $A(a)$ and $A(b)$ commute if and only if $a\times b=0$;
\item $\abs{Qa}=\abs{a}$, $Qa\cdot Qb=a\cdot b$ and $Q(a\times b)=Qa\times Qb$;
\item $A(b)^2v=(v\times b)\times b=(b\cdot v)\,b-\abs{b}^2v$; in particular $A(b)^2$ is symmetric.
\end{enumerate}
\end{lemma}

\begin{proof}
(i) Skew-symmetry is read off from \eqref{eq:Ab}. Hence
\[
\exp(A(b))^{\top}\exp(A(b))=\exp(-A(b))\exp(A(b))=I,\qquad\det\exp(A(b))=\exp(\operatorname{tr}A(b))=1 .
\]

(ii) Since $A(a)A(b)v=(v\times b)\times a$, we have $[A(a),A(b)]v=(v\times b)\times a-(v\times a)\times b$. The Jacobi identity
$(v\times b)\times a+(b\times a)\times v+(a\times v)\times b=0$ gives $[A(a),A(b)]v=-(b\times a)\times v=v\times(b\times a)=A(b\times a)v$. The map $b\mapsto A(b)$ is linear and injective, so $[A(a),A(b)]=0$ if and only if $a\times b=0$.

(iii) The first two identities express $Q^{\top}Q=I$. For the third, let $c\in\R^3$. Since $(a\times b)\cdot c=\det[a,b,c]$ and $\det Q=1$,
\[
(Qa\times Qb)\cdot Qc=\det[Qa,Qb,Qc]=\det Q\,\det[a,b,c]=(a\times b)\cdot c=Q(a\times b)\cdot Qc .
\]
As $c$ is arbitrary and $Q$ is invertible, $Qa\times Qb=Q(a\times b)$.

(iv) $A(b)^2v=A(b)(v\times b)=(v\times b)\times b$, and the vector triple product formula gives $(v\times b)\times b=(b\cdot v)\,b-\abs{b}^2v$. This is a symmetric linear function of $v$.
\end{proof}

\subsection{Linear stochastic equations with bounded operators}\label{sec:linsde}

Let $\mathfrak H$ be a separable real Hilbert space. We use the following facts \cite[Chapter~4]{DPZ14}. If $\psi\colon\Omega\times[0,T]\to\mathfrak H$ is progressively measurable and $\int_0^T\norm{\psi}_{\mathfrak H}^2\,\dd s<\infty$ almost surely, then $\int_0^t\psi\,\dd W^k$ is a continuous $\mathfrak H$-valued local martingale, and:
\begin{enumerate}[leftmargin=2.6em,label=\textup{(S\arabic*)}]
\item \textup{(Burkholder--Davis--Gundy.)} For every $p\ge2$ there is a constant $c_p$ such that
\[
\E\sup_{t\le T}\Bigl\lVert\int_0^t\psi\,\dd W^k\Bigr\rVert_{\mathfrak H}^p\le c_p\,\E\Bigl(\int_0^T\norm{\psi}_{\mathfrak H}^2\,\dd s\Bigr)^{p/2}.
\]
\item \textup{(Bounded operators.)} If $\mathcal J\colon\mathfrak H\to\mathfrak H'$ is a bounded linear map into another separable Hilbert space, then $\mathcal J\int_0^t\psi\,\dd W^k=\int_0^t\mathcal J\psi\,\dd W^k$ and $\mathcal J\int_0^tg\,\dd s=\int_0^t\mathcal J g\,\dd s$ for Bochner integrable $g$.
\item \textup{(Product rule.)} Let $X(t)=X_0+\int_0^ta\,\dd s+\sum_{k=1}^N\int_0^tb_k\,\dd W^k$ and $Y(t)=Y_0+\int_0^ta'\,\dd s+\sum_{k=1}^N\int_0^tb'_k\,\dd W^k$, where $X_0,Y_0$ are $\mathcal F_0$-measurable, $a,a',b_k,b_k'$ are progressively measurable with values in $\mathfrak H$, and $\int_0^T(\norm{a}_{\mathfrak H}+\norm{a'}_{\mathfrak H}+\sum_k\norm{b_k}_{\mathfrak H}^2+\sum_k\norm{b_k'}_{\mathfrak H}^2)\,\dd s<\infty$ almost surely. Then, almost surely, for all $t\in[0,T]$,
\begin{align*}
\ip{X(t)}{Y(t)}_{\mathfrak H}&=\ip{X_0}{Y_0}_{\mathfrak H}+\int_0^t\Bigl(\ip{a}{Y}_{\mathfrak H}+\ip{X}{a'}_{\mathfrak H}+\sum_{k=1}^N\ip{b_k}{b_k'}_{\mathfrak H}\Bigr)\dd s\\
&\quad+\sum_{k=1}^N\int_0^t\bigl(\ip{b_k}{Y}_{\mathfrak H}+\ip{X}{b_k'}_{\mathfrak H}\bigr)\,\dd W^k .
\end{align*}
\end{enumerate}

\begin{lemma}\label{lem:linsde}
Let $\mathcal A_0,\mathcal A_1,\dots,\mathcal A_N$ be bounded linear operators on $\mathfrak H$ and let $z_0\in\mathfrak H$.
\begin{enumerate}[leftmargin=2em,label=\textup{(\roman*)}]
\item There is a continuous $(\mathcal F_t)$-adapted $\mathfrak H$-valued process $Z$ such that, almost surely, for all $t\in[0,T]$,
\begin{equation}\label{eq:linsde}
Z(t)=z_0+\int_0^t\Bigl(\mathcal A_0+\tfrac12\sum_{k=1}^N\mathcal A_k^2\Bigr)Z(s)\,\dd s+\sum_{k=1}^N\int_0^t\mathcal A_kZ(s)\,\dd W^k(s).
\end{equation}
It is unique: any two continuous adapted processes satisfying \eqref{eq:linsde} are indistinguishable.
\item For every $p\ge1$ there is a constant $C$, depending only on $p$, $T$, $N$ and $\max_{0\le k\le N}\norm{\mathcal A_k}$, such that $\E\sup_{t\le T}\norm{Z(t)}_{\mathfrak H}^p\le C\norm{z_0}_{\mathfrak H}^p$.
\item Let $\mathcal A_0',\dots,\mathcal A_N'$ be bounded linear operators on a separable Hilbert space $\mathfrak H'$, and let $\mathcal J\colon\mathfrak H\to\mathfrak H'$ be a bounded linear map with $\mathcal J\mathcal A_k=\mathcal A_k'\mathcal J$ for $k=0,\dots,N$. Then $\mathcal J Z$ is the solution of \eqref{eq:linsde} in $\mathfrak H'$ with operators $\mathcal A_k'$ and initial value $\mathcal J z_0$.
\end{enumerate}
\end{lemma}

Equation \eqref{eq:linsde} is the It\^o form of the Stratonovich equation $\dd Z=\mathcal A_0Z\,\dd t+\sum_k\mathcal A_kZ\circ\dd W^k$.

\begin{proof}
Put $\mathcal B=\mathcal A_0+\tfrac12\sum_k\mathcal A_k^2$ and $M=\max\{\norm{\mathcal B},\norm{\mathcal A_1},\dots,\norm{\mathcal A_N}\}$.

\emph{Existence and moments.} Fix $p\ge2$. For $0\le\alpha<\beta\le T$ let $\mathcal Z_p[\alpha,\beta]$ be the Banach space of continuous adapted $\mathfrak H$-valued processes on $[\alpha,\beta]$ with norm $\norm{Z}_{p,[\alpha,\beta]}=(\E\sup_{\alpha\le t\le\beta}\norm{Z(t)}_{\mathfrak H}^p)^{1/p}$. For an $\mathcal F_\alpha$-measurable $\zeta\in L^p(\Omega;\mathfrak H)$ define
\[
(\mathcal KZ)(t)=\zeta+\int_\alpha^t\mathcal BZ\,\dd s+\sum_{k=1}^N\int_\alpha^t\mathcal A_kZ\,\dd W^k,\qquad t\in[\alpha,\beta].
\]
By H\"older's inequality and \textup{(S1)}, for $Z,Z'\in\mathcal Z_p[\alpha,\beta]$,
\[
\norm{\mathcal KZ-\mathcal KZ'}_{p,[\alpha,\beta]}\le M\bigl((\beta-\alpha)+N\,c_p^{1/p}(\beta-\alpha)^{1/2}\bigr)\norm{Z-Z'}_{p,[\alpha,\beta]} ,
\]
and $\mathcal K0=\zeta$, so $\mathcal K$ maps $\mathcal Z_p[\alpha,\beta]$ into itself. Choose $\delta>0$, depending only on $p$, $N$ and $M$, such that $M(\delta+Nc_p^{1/p}\delta^{1/2})\le\tfrac12$. If $\beta-\alpha\le\delta$, then $\mathcal K$ is a contraction and has a unique fixed point $Z$, which satisfies $\norm{Z}_{p,[\alpha,\beta]}\le\norm{\zeta}_{L^p(\Omega;\mathfrak H)}+\tfrac12\norm{Z}_{p,[\alpha,\beta]}$, that is, $\norm{Z}_{p,[\alpha,\beta]}\le2\norm{\zeta}_{L^p(\Omega;\mathfrak H)}$. Solving successively on $[0,\delta],[\delta,2\delta],\dots$, with $\zeta$ the value at the end of the previous interval, we obtain a solution of \eqref{eq:linsde} on $[0,T]$ with $\norm{Z}_{p,[0,T]}\le C\norm{z_0}_{\mathfrak H}$, where $C$ depends only on $p,T,N,M$.

\emph{Uniqueness.} Let $Z,Z'$ be continuous adapted solutions and $D=Z-Z'$. For $r>0$ let $\sigma_r=\inf\{t:\norm{Z(t)}_{\mathfrak H}\vee\norm{Z'(t)}_{\mathfrak H}\ge r\}\wedge T$ and $g(t)=\E\sup_{s\le t}\norm{D(s\wedge\sigma_r)}_{\mathfrak H}^2\le4r^2$. Since $D(t\wedge\sigma_r)=\int_0^{t\wedge\sigma_r}\mathcal BD\,\dd s+\sum_k\int_0^{t\wedge\sigma_r}\mathcal A_kD\,\dd W^k$, the Cauchy--Schwarz inequality and \textup{(S1)} with $p=2$ give $g(t)\le C\int_0^tg(s)\,\dd s$, hence $g\equiv0$ by Gronwall's lemma. Since the paths are bounded, $\sigma_r=T$ for $r$ large, and $Z=Z'$ on $[0,T]$ almost surely. In particular the solutions constructed for different $p$ coincide, which gives (ii) for all $p\ge2$ and then for $p\ge1$ by H\"older's inequality.

\emph{Intertwining.} Apply $\mathcal J$ to \eqref{eq:linsde} and use \textup{(S2)}: since $\mathcal J\mathcal A_k=\mathcal A_k'\mathcal J$ and therefore $\mathcal J\mathcal A_k^2=(\mathcal A_k')^2\mathcal J$, the process $\mathcal J Z$ satisfies the equation in $\mathfrak H'$. It is continuous and adapted, and (iii) follows from uniqueness.
\end{proof}

\subsection{Construction of the rotation flow}\label{sec:flow}

For an integer $s\ge0$ let $\mathbf H^s=H^s(\T^d;\R^{3\times3})$, defined componentwise. We use two standard facts.
\begin{enumerate}[leftmargin=2.6em,label=\textup{(M\arabic*)}]
\item \textup{(Multipliers.)} If $a\in C^s(\T^d;\R^{3\times3})$ and $Z\in\mathbf H^s$, then $aZ,Za\in\mathbf H^s$ and $\norm{aZ}_{\mathbf H^s}+\norm{Za}_{\mathbf H^s}\le c_s\norm{a}_{C^s}\norm{Z}_{\mathbf H^s}$.
\item \textup{(Sobolev embedding.)} If $s>j+d/2$, then $\mathbf H^s\hookrightarrow C^j(\T^d;\R^{3\times3})$. In particular $\mathbf H^2\hookrightarrow C^0$, since $d\le3$.
\end{enumerate}

\begin{lemma}[Rotation flow]\label{lem:flow}
Let Assumption~\ref{ass}\textup{(ii)} hold and let $h_0$ be as in \eqref{eq:h0}.
\begin{enumerate}[leftmargin=2em,label=\textup{(\roman*)}]
\item \textup{(Existence.)} There is an $(\mathcal F_t)$-adapted process $R=(R(t,x))$ such that, almost surely, $R\in C([0,T];C^j(\T^d;\SO))$ for every $j\ge0$, and such that for every $x\in\T^d$, almost surely, for all $t\in[0,T]$,
\begin{equation}\label{eq:R0}
R(t,x)=I+\int_0^t\Bigl(A_0(x)+\tfrac12\sum_{k=1}^NA_k(x)^2\Bigr)R(s,x)\,\dd s+\sum_{k=1}^N\int_0^tA_k(x)R(s,x)\,\dd W^k(s).
\end{equation}
\item \textup{(Uniqueness.)} If $R'$ is an adapted process which is almost surely continuous in $(t,x)$ and satisfies \eqref{eq:R0} for every $x$, then $R$ and $R'$ are indistinguishable.
\item \textup{(Moments.)} For every $j\ge0$ and $p\ge1$, $\E\norm{R}_{C([0,T];C^j)}^p<\infty$.
\item \textup{(Equations in function spaces.)} For every integer $s\ge0$, $R$ and $R^{\top}$ are continuous, $(\mathcal F_t)$-adapted $\mathbf H^s$-valued processes, and \eqref{eq:R0} holds as an identity in $\mathbf H^s$: almost surely, for all $t\in[0,T]$, $R(t)=I+\int_0^t(A_0+\tfrac12\sum_kA_k^2)R\,\dd s+\sum_k\int_0^tA_kR\,\dd W^k$, where $A_k$ acts on $\mathbf H^s$ by left multiplication. For every $\varphi\in L^2$, the processes $R\varphi$ and $R^{\top}\varphi$ are continuous in $L^2$ and satisfy, almost surely, for all $t\in[0,T]$,
\begin{align}
R(t)\varphi&=\varphi+\int_0^t\Bigl(A_0+\tfrac12\sum_{k}A_k^2\Bigr)R\varphi\,\dd s+\sum_{k}\int_0^tA_kR\varphi\,\dd W^k,\label{eq:Rphi}\\
R(t)^{\top}\varphi&=\varphi+\int_0^tR^{\top}\Bigl(-A_0+\tfrac12\sum_{k}A_k^2\Bigr)\varphi\,\dd s-\sum_{k}\int_0^tR^{\top}A_k\varphi\,\dd W^k,\label{eq:RTphi}
\end{align}
as identities in $L^2$.
\end{enumerate}
\end{lemma}

We call $R$ the \emph{rotation flow with drift field $h_0$}; it solves $\dd R=A_0R\,\dd t+\sum_kA_kR\circ\dd W^k$. For $h_0=0$ it is the rotation flow of Definition~\ref{def:flow}.

\begin{proof}
\emph{Step 1: solution in $\mathbf H^s$.} Fix an integer $s\ge0$. By \textup{(M1)}, the multiplication operators $\mathcal A_k\colon Z\mapsto A_kZ$, $k=0,\dots,N$, are bounded on $\mathbf H^s$, because $A_k\in C^\infty(\T^d;\R^{3\times3})$. Let $Z^s$ be the solution of \eqref{eq:linsde} in $\mathfrak H=\mathbf H^s$ with these operators and with $z_0=I$, the constant identity field (Lemma~\ref{lem:linsde}). If $s'<s$, the embedding $\mathbf H^s\hookrightarrow\mathbf H^{s'}$ intertwines the multiplication operators, so $Z^s$ is the solution in $\mathbf H^{s'}$ by Lemma~\ref{lem:linsde}(iii), that is, $Z^s=Z^{s'}$ up to indistinguishability. Define $R=Z^2$. Then, on an event of probability one, $R=Z^s$ for all integers $s\ge2$, so $R\in C([0,T];\mathbf H^s)$ for all $s$, and by \textup{(M2)} $R\in C([0,T];C^j)$ for all $j$. By Lemma~\ref{lem:linsde}(ii) and \textup{(M2)} with $s=j+2$,
\[
\E\norm{R}_{C([0,T];C^j)}^p\le c\,\E\sup_{t\le T}\norm{Z^{j+2}(t)}_{\mathbf H^{j+2}}^p<\infty ,
\]
which is (iii). The process $R$ is adapted, as an $\mathbf H^s$-valued process for every $s$.

\emph{Step 2: the pointwise equation.} Fix $x\in\T^d$. By \textup{(M2)}, the evaluation $\mathrm{ev}_x\colon\mathbf H^2\to\R^{3\times3}$, $Z\mapsto Z(x)$, is bounded, and $\mathrm{ev}_x(A_kZ)=A_k(x)\mathrm{ev}_xZ$. By Lemma~\ref{lem:linsde}(iii), $R(\cdot,x)=\mathrm{ev}_xR$ solves \eqref{eq:linsde} in $\R^{3\times3}$ with the operators $Y\mapsto A_k(x)Y$ and initial value $I$, which is \eqref{eq:R0}.

\emph{Step 3: values in $\SO$.} Fix $x$ and write $Y(t)=R(t,x)$, $A_k=A_k(x)$. By It\^o's formula for the matrix product and \eqref{eq:R0},
\begin{align*}
\dd(Y^{\top}Y)&=\sum_kY^{\top}(A_k^{\top}+A_k)Y\,\dd W^k\\
&\quad+Y^{\top}\Bigl(A_0^{\top}+A_0+\tfrac12\sum_k\bigl((A_k^2)^{\top}+A_k^2\bigr)+\sum_kA_k^{\top}A_k\Bigr)Y\,\dd t .
\end{align*}
By Lemma~\ref{lem:algebra}, $A_k^{\top}=-A_k$, $(A_k^2)^{\top}=A_k^2$ and $A_k^{\top}A_k=-A_k^2$, so both brackets vanish and $Y(t)^{\top}Y(t)=I$ for all $t$, almost surely. Applying this to all $x$ in a countable dense subset of $\T^d$ and using the continuity of $R$ in $(t,x)$, we obtain an event of probability one on which $R(t,x)^{\top}R(t,x)=I$ for all $(t,x)$. Then $\det R(t,x)\in\{-1,1\}$ is continuous and equals $1$ at $t=0$, so $R(t,x)\in\SO$. This proves (i).

\emph{Step 4: uniqueness.} Let $R'$ be as in (ii). For each fixed $x$, both $R(\cdot,x)$ and $R'(\cdot,x)$ are continuous adapted solutions of the linear equation \eqref{eq:R0} in $\R^{3\times3}$, so they are indistinguishable by Lemma~\ref{lem:linsde}(i). Taking a countable dense set of points $x$ and using continuity in $(t,x)$ gives $R=R'$ on an event of probability one.

\emph{Step 5: equations in function spaces.} That $R$ is a continuous, adapted $\mathbf H^s$-valued process satisfying \eqref{eq:R0} in $\mathbf H^s$ was shown in Step~1, since $R=Z^s$ for every $s$; transposition is a linear isometry of $\mathbf H^s$. Let $\varphi\in L^2$. By \textup{(M2)}, $\mathcal J_\varphi\colon\mathbf H^2\to L^2$, $Z\mapsto Z\varphi$, is bounded, with $\norm{Z\varphi}\le c\norm{Z}_{\mathbf H^2}\norm{\varphi}$, and it intertwines multiplication by $A_k$ on $\mathbf H^2$ with multiplication by $A_k$ on $L^2$. Lemma~\ref{lem:linsde}(iii) gives \eqref{eq:Rphi}. For \eqref{eq:RTphi}, consider $\mathcal J^{\top}_\varphi\colon Z\mapsto Z^{\top}\varphi$. Since $(A_kZ)^{\top}\varphi=-Z^{\top}A_k\varphi$, applying $\mathcal J_\varphi^\top$ to the equation for $R$ in $\mathbf H^2$ and using \textup{(S2)} and $(A_k^2Z)^{\top}=Z^{\top}A_k^2$ gives
\[
R(t)^{\top}\varphi=\varphi+\int_0^t\Bigl(-R^{\top}A_0\varphi+\tfrac12\sum_kR^{\top}A_k^2\varphi\Bigr)\dd s-\sum_k\int_0^tR^{\top}A_k\varphi\,\dd W^k ,
\]
which is \eqref{eq:RTphi}.
\end{proof}

\begin{remark}\label{rem:commflow}
If $h_0=0$ and the fields commute, then $R(t,x)=\exp\bigl(\sum_kW^k(t)A_k(x)\bigr)$. Indeed, for commuting matrices the function $w\mapsto\exp(\sum_kw^kA_k(x))$ satisfies $\partial_{w^k}\exp(\cdot)=A_k(x)\exp(\cdot)$ and $\partial_{w^k}\partial_{w^l}\exp(\cdot)=A_k(x)A_l(x)\exp(\cdot)$, so It\^o's formula shows that the right-hand side solves \eqref{eq:R0}; it is continuous in $(t,x)$, and Lemma~\ref{lem:flow}(ii) applies.
\end{remark}

\subsection{Covariant calculus}\label{sec:gauge}

For fixed $Q\in C^2(\T^d;\SO)$ we drop the superscript $Q$ in \eqref{eq:D}--\eqref{eq:LQ}. Since $\Gamma_i\in C^1$, $D_i$ maps $H^1$ into $L^2$ and $H^2$ into $H^1$.

\begin{lemma}[Covariant calculus]\label{lem:gauge}
Let $Q\in C^2(\T^d;\SO)$.
\begin{enumerate}[leftmargin=2em,label=\textup{(\alph*)}]
\item \textup{(Conjugation.)} $\Gamma_i^{\top}=-\Gamma_i$. For $v\in H^1$, $D_iv=Q^{\top}\partial_i(Qv)$. For $v\in H^2$,
\[
L_Qv=Q^{\top}\Delta(Qv)=\Delta v+B_Qv,\qquad B_Qv=2\sum_{i=1}^d\Gamma_i\partial_iv+(Q^{\top}\Delta Q)\,v,
\]
where $Q^{\top}\Delta Q=\sum_{i=1}^d(\partial_i\Gamma_i+\Gamma_i^2)$.
\item \textup{(Integration by parts.)} For $v,w\in H^1$, $\partial_i(v\cdot w)=D_iv\cdot w+v\cdot D_iw$ almost everywhere, and $\ip{D_iv}{w}=-\ip{v}{D_iw}$. For $v\in H^2$ and $w\in H^1$, $\ip{L_Qv}{w}=-\sum_i\ip{D_iv}{D_iw}$. In particular $\ip{L_Qv}{w}=\ip{v}{L_Qw}$ for $v,w\in H^2$, and $\ip{L_Qv}{v}=-\norm{Dv}^2$.
\item \textup{(Product rules.)} For $v\in H^1$, $v\cdot D_iv=\tfrac12\partial_i\abs{v}^2$. For $v\in H^2$, $D_i(\abs{v}^2v)=2(v\cdot D_iv)\,v+\abs{v}^2D_iv$.
\item \textup{(Isometry and conjugation of the drift.)} Pointwise, $\abs{Qv}=\abs{v}$, $\abs{\nabla(Qv)}=\abs{Dv}$ for $v\in H^1$ and $\abs{\Delta(Qv)}=\abs{L_Qv}$ for $v\in H^2$; hence $\norm{Qv}_{L^p}=\norm{v}_{L^p}$, $\norm{\nabla(Qv)}=\norm{Dv}$ and $\norm{\Delta(Qv)}=\norm{L_Qv}$. If moreover $Q\in C^4(\T^d;\SO)$ and $v\in H^4$, then $Qv\in H^4$, $\cH_Q(v)\in H^2$, and
\[
H(Qv)=Q\,\cH_Q(v),\qquad F(Qv)=Q\,F_Q(v).
\]
\end{enumerate}
\end{lemma}

\begin{proof}
(a) Differentiating $Q^{\top}Q=I$ gives $(\partial_iQ)^{\top}Q+Q^{\top}\partial_iQ=0$, that is, $\Gamma_i^{\top}+\Gamma_i=0$. By the product rule and $Q^{\top}Q=I$,
\[
Q^{\top}\partial_i(Qv)=Q^{\top}(\partial_iQ)v+\partial_iv=D_iv .
\]
Applying this identity to $D_iv\in H^1$ in place of $v$ and using $QQ^{\top}=I$,
$D_iD_iv=Q^{\top}\partial_i(QD_iv)=Q^{\top}\partial_i\partial_i(Qv)$; summation over $i$ gives $L_Qv=Q^{\top}\Delta(Qv)$. Expanding, $D_iD_iv=\partial_i^2v+2\Gamma_i\partial_iv+(\partial_i\Gamma_i+\Gamma_i^2)v$, and taking $v$ constant in $L_Qv=Q^{\top}\Delta(Qv)$ shows that $\sum_i(\partial_i\Gamma_i+\Gamma_i^2)=Q^{\top}\Delta Q$.

(b) Since $\Gamma_i$ is skew-symmetric, $\Gamma_iv\cdot w+v\cdot\Gamma_iw=0$, which gives the pointwise identity. Integrating it over $\T^d$ gives $\ip{D_iv}{w}+\ip{v}{D_iw}=0$. For $v\in H^2$ apply this with $D_iv\in H^1$ in place of $v$: $\ip{D_iD_iv}{w}=-\ip{D_iv}{D_iw}$, and sum over $i$. The remaining statements follow by taking $w\in H^2$ and $w=v$.

(c) By (b) with $w=v$, $\partial_i\abs{v}^2=2v\cdot D_iv$. Since $d\le3$, $v\in H^2$ is bounded and $\partial_iv\in L^6$, so the scalar function $\phi=\abs{v}^2$ belongs to $W^{1,6}\cap L^\infty$ and the Leibniz rule applies to $\phi v$: because $\Gamma_i$ acts linearly, $D_i(\phi v)=(\partial_i\phi)v+\phi\,\partial_iv+\phi\,\Gamma_iv=(\partial_i\phi)v+\phi D_iv$. Inserting $\partial_i\phi=2v\cdot D_iv$ gives the claim.

(d) $\abs{Qv}=\abs{v}$ by Lemma~\ref{lem:algebra}(iii). By (a), $\partial_i(Qv)=QD_iv$ and $\Delta(Qv)=QL_Qv$, which gives the pointwise identities and, after integration, the identities for the norms. Let now $Q\in C^4$ and $v\in H^4$. Then $Qv\in H^4$. The coefficients $\Gamma_i$ and $Q^{\top}\Delta Q$ of $B_Q$ belong to $C^2$, so $L_Qv=\Delta v+B_Qv\in H^2$; since $H^2$ is an algebra for $d\le3$, also $\abs{v}^2v\in H^2$, and therefore $\cH_Q(v)\in H^2$. Using $\Delta(Qv)=QL_Qv$ and $\abs{Qv}=\abs{v}$,
\[
H(Qv)=\Delta(Qv)+\kappa_1Qv-\kappa_2\abs{Qv}^2Qv=Q\bigl(L_Qv+\kappa_1v-\kappa_2\abs{v}^2v\bigr)=Q\,\cH_Q(v).
\]
Applying (a) to $\cH_Q(v)\in H^2$ gives $\Delta H(Qv)=\Delta(Q\cH_Q(v))=QL_Q\cH_Q(v)$, and Lemma~\ref{lem:algebra}(iii) gives $Qv\times H(Qv)=Qv\times Q\cH_Q(v)=Q(v\times\cH_Q(v))$. Hence
\[
F(Qv)=\lambda_rQ\cH_Q(v)-\lambda_eQL_Q\cH_Q(v)-\gamma\,Q\bigl(v\times\cH_Q(v)\bigr)=Q\,F_Q(v).\qedhere
\]
\end{proof}

Thus $F_Q$ is the LLBar drift in the moving frame $Q(x)$, and by (b), (d) the covariant operators have the symmetry and $L^2$ norms of the flat ones; this is why the $L^2$ balance does not see the rotation field (Proposition~\ref{prop:apriori}(a)).

\subsection{Equivalence of the stochastic and the transformed equation}\label{sec:equiv}

Let $h_0$ be as in \eqref{eq:h0} and consider
\begin{equation}\label{eq:sllbar0}
\dd u=\bigl[F(u)+u\times h_0\bigr]\dd t+\sum_{k=1}^N(u\times h_k)\circ\dd W^k,\qquad u(0)=u_0 .
\end{equation}
For $h_0=\sum_{i<j}c_{ij}\,h_i\times h_j$ this is \eqref{eq:corrected}. Strong solutions are defined as in Definition~\ref{def:sol}, with \eqref{eq:ito} replaced by
\begin{equation}\label{eq:ito0}
u(t)=u_0+\int_0^t\Bigl[F(u)+u\times h_0+\tfrac12\sum_{k=1}^N(u\times h_k)\times h_k\Bigr]\dd s+\sum_{k=1}^N\int_0^t(u\times h_k)\,\dd W^k .
\end{equation}
Here $u\times h_0=A_0u$, $(u\times h_k)\times h_k=A_k^2u$ and $u\times h_k=A_ku$.

\begin{proposition}[Equivalence]\label{prop:equiv}
Let Assumption~\ref{ass} hold, let $h_0$ be as in \eqref{eq:h0}, and let $R$ be the rotation flow with drift field $h_0$ given by Lemma~\ref{lem:flow}.
\begin{enumerate}[leftmargin=2em,label=\textup{(\roman*)}]
\item Let $m$ be an $(\mathcal F_t)$-adapted $H^2$-valued process such that, for almost every $\omega$, the path $m(\omega)$ belongs to $\MRs_T$ and is a solution of the transformed equation with rotation field $R(\omega)$ and initial datum $u_0$, in the sense of Definition~\ref{def:TE}. Then $u=Rm$, that is $u(t,x)=R(t,x)m(t,x)$, is a strong solution of \eqref{eq:sllbar0}.
\item Let $u$ be a strong solution of \eqref{eq:sllbar0}. Then $m=R^{\top}u$ is an $(\mathcal F_t)$-adapted $H^2$-valued process, and for almost every $\omega$ the path $m(\omega)$ belongs to $\MRs_T$ and is a solution of the transformed equation with rotation field $R(\omega)$ and initial datum $u_0$.
\end{enumerate}
The drift field $h_0$ enters only through $R$.
\end{proposition}

\begin{proof}
We use repeatedly that $A_k(x)$ is skew-symmetric and $A_k(x)^2$ is symmetric (Lemma~\ref{lem:algebra}), so that for $v,w\in L^2$ and $k=0,\dots,N$,
\begin{equation}\label{eq:skew}
\ip{A_kv}{w}=-\ip{v}{A_kw},\qquad\ip{A_k^2v}{w}=\ip{v}{A_k^2w},\qquad\ip{A_kv}{A_kw}=-\ip{A_k^2v}{w},
\end{equation}
and that, by Lemma~\ref{lem:flow}(i), almost every path of $R$ belongs to $C([0,T];C^4(\T^d;\SO))$. For such a path, $\norm{R(t)v}_{H^s}+\norm{R(t)^{\top}v}_{H^s}\le c\norm{R(t)}_{C^4}\norm{v}_{H^s}$ for $s\le4$, so multiplication by $R$ or by $R^{\top}$ maps $X_T$ into itself. Moreover, if $v$ is an $\mathcal F_t$-measurable $H^2$-valued random variable, then $R(t)v$ and $R(t)^{\top}v$ are $\mathcal F_t$-measurable: by Lemma~\ref{lem:flow}(iv), $R(t)$ is an $\mathcal F_t$-measurable random variable with values in the separable space $\mathbf H^6$, and the maps $(Z,w)\mapsto Zw$ and $(Z,w)\mapsto Z^{\top}w$ are continuous from $\mathbf H^6\times H^2$ to $H^2$ by \textup{(M2)} and the Leibniz rule. 

\smallskip
\emph{Proof of} (i). The process $u=Rm$ is adapted and has paths in $X_T$. It remains to verify \eqref{eq:ito0}. Since $m(\omega)\in H^1(0,T;L^2)$, we have $m(t)=u_0+\int_0^tg\,\dd s$ in $L^2$ with $g=\partial_tm$, and $g$ can be chosen progressively measurable: put $g(t)=\lim_{n\to\infty}n\,\bigl(m(t)-m((t-1/n)^+)\bigr)$ where this limit exists in $L^2$, and $g(t)=0$ otherwise. The approximating processes are continuous and adapted, and by the Lebesgue differentiation theorem $g(t)=\partial_tm(t)$ for almost every $t$. 

Fix $\varphi\in L^2$. Then $\ip{u(t)}{\varphi}=\ip{m(t)}{R(t)^{\top}\varphi}$, and $R^{\top}\varphi$ is the $L^2$-valued It\^o process \eqref{eq:RTphi}. The product rule \textup{(S3)}, in which no covariation term appears, gives, almost surely, for all $t$,
\begin{align*}
\ip{u(t)}{\varphi}&=\ip{u_0}{\varphi}+\int_0^t\Bigl(\ip{g}{R^{\top}\varphi}+\ip{m}{R^{\top}\bigl(-A_0+\tfrac12\textstyle\sum_kA_k^2\bigr)\varphi}\Bigr)\dd s\\
&\quad-\sum_k\int_0^t\ip{m}{R^{\top}A_k\varphi}\,\dd W^k\\
&=\ip{u_0}{\varphi}+\int_0^t\ip{Rg+A_0u+\tfrac12\textstyle\sum_kA_k^2u}{\varphi}\,\dd s+\sum_k\int_0^t\ip{A_ku}{\varphi}\,\dd W^k ,
\end{align*}
where we used $\ip{m}{R^{\top}w}=\ip{u}{w}$ and \eqref{eq:skew}. By \eqref{eq:TE} and Lemma~\ref{lem:gauge}(d), $Rg=R\,F_R(m)=F(Rm)=F(u)$ for almost every $t$. Hence $\ip{u(t)}{\varphi}$ equals the inner product of the right-hand side of \eqref{eq:ito0} with $\varphi$. Both sides of \eqref{eq:ito0} are continuous in $L^2$; applying the identity to all $\varphi$ in a countable dense subset of $L^2$ shows that \eqref{eq:ito0} holds in $L^2$ for all $t$, almost surely.

\smallskip
\emph{Proof of} (ii). The process $m=R^{\top}u$ is adapted, has paths in $X_T$, and $m(0)=u_0$. Fix $\varphi\in L^2$. Then $\ip{m(t)}{\varphi}=\ip{u(t)}{R(t)\varphi}$, where $u$ is the $L^2$-valued It\^o process \eqref{eq:ito0} and $R\varphi$ is the $L^2$-valued It\^o process \eqref{eq:Rphi}. By the product rule \textup{(S3)},
\begin{align*}
\ip{m(t)}{\varphi}=\ip{u_0}{\varphi}
&+\int_0^t\ip{F(u)}{R\varphi}\,\dd s
+\int_0^t\bigl(\ip{A_0u}{R\varphi}+\ip{u}{A_0R\varphi}\bigr)\dd s\\
&+\sum_k\int_0^t\Bigl(\tfrac12\ip{A_k^2u}{R\varphi}+\tfrac12\ip{u}{A_k^2R\varphi}+\ip{A_ku}{A_kR\varphi}\Bigr)\dd s\\
&+\sum_k\int_0^t\bigl(\ip{A_ku}{R\varphi}+\ip{u}{A_kR\varphi}\bigr)\,\dd W^k .
\end{align*}
By \eqref{eq:skew}, the second, third and fourth integrals vanish. Therefore, almost surely, for all $t$,
\[
\ip{m(t)}{\varphi}=\ip{u_0}{\varphi}+\int_0^t\ip{R^{\top}F(Rm)}{\varphi}\,\dd s .
\]
Since $u\in X_T$, the function $R^{\top}F(Rm)=R^{\top}F(u)$ belongs to $L^2(0,T;L^2)$. Applying the identity to a countable dense set of $\varphi$ gives $m(t)=u_0+\int_0^tR^{\top}F(Rm)\,\dd s$ in $L^2$ for all $t$, almost surely. Hence $m\in H^1(0,T;L^2)$, so $m\in\MRs_T$, and $\partial_tm=R^{\top}F(Rm)=F_R(m)$ for almost every $t$ by Lemma~\ref{lem:gauge}(d). This is \eqref{eq:TE}.
\end{proof}

\section{Pathwise analysis of the transformed equation}\label{sec:pathwise}

This section proves Theorem~\ref{thm:A}; it is deterministic.

\subsubsection*{Standing assumptions}
Throughout this section, Assumption~\ref{ass}\textup{(i)} holds, $T>0$, and $R$ is a fixed deterministic rotation field, with
\[
\rhoR=\norm{R}_{C([0,T];C^4)} .
\]
Since $\abs{R(t,x)}=1$, we have $\rhoR\ge1$. For $t\in[0,T]$ we abbreviate
\[
D_i=D_i^{R(t)},\qquad L=L_{R(t)},\qquad B=B_{R(t)},\qquad \cH=\cH_{R(t)}(m(t)),
\]
the last one when $m$ is given. The constants $c$ and $P(\cdot)$ do not depend on $R$, $T$ or the initial datum. In Lemmas~\ref{lem:coeff}, \ref{lem:N} and Propositions~\ref{prop:lip}, \ref{prop:local}, $\rhoR$ bounds the $C^4$ norms of all rotation fields involved.

\subsubsection*{Subintervals}
Since $R(t_0+\cdot)$ is again a rotation field with norm at most $\rhoR$, all statements below apply on subintervals $[t_0,t_1]$ after a time translation; $\MRs(t_0,t_1)$ and $X(t_0,t_1)$ denote the corresponding spaces.

\subsection{Inequalities and the linear problem}\label{sec:ineq}

\begin{lemma}\label{lem:ineq}
Let $d\le3$. There is a constant $c$, depending only on $d$, such that the following holds for all $v,w$ in the indicated spaces.
\begin{enumerate}[leftmargin=2.4em,label=\textup{(I\arabic*)}]
\item \textup{(Norms and interpolation.)} $\norm{v}_{H^1}^2=\norm{v}^2+\norm{\nabla v}^2$;
$\ \norm{\Delta v}^2+\norm{v}^2\le\norm{v}_{H^2}^2\le2(\norm{\Delta v}^2+\norm{v}^2)$;
$\ \norm{v}_{H^4}^2\le8(\norm{\Delta^2v}^2+\norm{v}^2)$;
$\ \norm{v}_{H^1}\le\norm{v}^{1/2}\norm{v}_{H^2}^{1/2}$; $\ \norm{v}_{H^3}\le\norm{v}_{H^2}^{1/2}\norm{v}_{H^4}^{1/2}$; and
$\ \norm{v}_{H^2}\le\norm{v}_{H^1}^{2/3}\norm{v}_{H^4}^{1/3}$, $\ \norm{v}_{H^3}\le\norm{v}_{H^1}^{1/3}\norm{v}_{H^4}^{2/3}$.
\item \textup{(Sobolev embeddings and algebra property.)} $\norm{v}_{L^6}\le c\norm{v}_{H^1}$ and $\norm{v}_{L^\infty}\le c\norm{v}_{H^2}$. If $f,g\in H^2$ are scalar-, vector- or matrix-valued and $fg$ denotes any pointwise bilinear product, then $\norm{fg}_{H^2}\le c\norm{f}_{H^2}\norm{g}_{H^2}$.
\item \textup{(Agmon.)} $\norm{v}_{L^\infty}\le c\norm{v}_{H^1}^{1/2}\norm{v}_{H^2}^{1/2}$ for $v\in H^2$.
\item \textup{(Gagliardo--Nirenberg.)} $\norm{\nabla v}_{L^4}^2\le c\norm{v}_{L^\infty}\norm{v}_{H^2}$ for $v\in H^2$.
\item \textup{(Cubic term.)} For $v,w\in H^2$:
$\ \norm{\abs{v}^2v}\le\norm{v}_{L^\infty}^2\norm{v}$,
$\ \norm{\abs{v}^2v}_{H^1}\le c\norm{v}_{L^\infty}^2\norm{v}_{H^1}$,
$\ \norm{\abs{v}^2v}_{H^2}\le c\norm{v}_{L^\infty}^2\norm{v}_{H^2}$, and
\[
\norm{\abs{v}^2v-\abs{w}^2w}_{H^2}\le c\bigl(\norm{v}_{H^2}^2+\norm{w}_{H^2}^2\bigr)\norm{v-w}_{H^2}.
\]
\item \textup{(Multipliers.)} If $a\in C^s(\T^d;\R^{3\times3})$ and $v\in H^s$ with $s\in\{0,1,\dots,4\}$, then $\norm{av}_{H^s}\le c\norm{a}_{C^s}\norm{v}_{H^s}$.
\end{enumerate}
\end{lemma}

\begin{proof}
(I1) All statements follow from the definition of the norms by Fourier series: $1+\abs{\xi}^4\le(1+\abs{\xi}^2)^2\le2(1+\abs{\xi}^4)$ and $(1+\abs{\xi}^2)^4\le8(1+\abs{\xi}^8)$ give the equivalences, and H\"older's inequality applied to $\sum_\xi(1+\abs{\xi}^2)^{s}\abs{\hat v(\xi)}^2$, $s\in\{1,2,3\}$, gives the interpolation inequalities.

(I2) The embeddings $H^1\hookrightarrow L^6$ and $H^2\hookrightarrow L^\infty$ for $d\le3$ are standard \cite{AF03}. For the product, $\norm{fg}\le\norm{f}_{L^\infty}\norm{g}$ and $\Delta(fg)=(\Delta f)g+2\sum_i(\partial_if)(\partial_ig)+f\Delta g$, so
$\norm{\Delta(fg)}\le\norm{\Delta f}\norm{g}_{L^\infty}+2\norm{\nabla f}_{L^4}\norm{\nabla g}_{L^4}+\norm{f}_{L^\infty}\norm{\Delta g}\le c\norm{f}_{H^2}\norm{g}_{H^2}$, using $H^1\hookrightarrow L^4$; conclude with (I1).

(I3) We may assume $v\neq0$. Since $\norm{v}_{L^\infty}\le\sum_\xi\abs{\hat v(\xi)}$, the Cauchy--Schwarz inequality gives, for every $r\ge1$,
\begin{align*}
\norm{v}_{L^\infty}&\le c\norm{v}_{H^1}\Bigl(\sum_{\abs{\xi}\le r}(1+\abs{\xi}^2)^{-1}\Bigr)^{1/2}+c\norm{v}_{H^2}\Bigl(\sum_{\abs{\xi}>r}(1+\abs{\xi}^2)^{-2}\Bigr)^{1/2}\\
&\le c\,r^{1/2}\norm{v}_{H^1}+c\,r^{-1/2}\norm{v}_{H^2},
\end{align*}
because for $d\le3$ the two lattice sums are bounded by $cr$ and $cr^{-1}$, respectively. Choose $r=\norm{v}_{H^2}/\norm{v}_{H^1}\ge1$.

(I4) Let $v$ be smooth. Integrating by parts in $x_i$,
\[
\int_{\T^d}\abs{\partial_iv}^4\,\dd x=-\int_{\T^d}v\cdot\partial_i\bigl(\abs{\partial_iv}^2\partial_iv\bigr)\,\dd x\le3\norm{v}_{L^\infty}\int_{\T^d}\abs{\partial_iv}^2\abs{\partial_i^2v}\,\dd x\le3\norm{v}_{L^\infty}\norm{\partial_iv}_{L^4}^2\norm{\partial_i^2v},
\]
hence $\norm{\partial_iv}_{L^4}^2\le3\norm{v}_{L^\infty}\norm{v}_{H^2}$. Summation over $i$ gives (I4) for smooth $v$, and both sides are continuous on $H^2$ by (I2).

(I5) The first inequality is obvious. Since $\partial_i(\abs{v}^2v)=2(v\cdot\partial_iv)v+\abs{v}^2\partial_iv$, we have $\abs{\nabla(\abs{v}^2v)}\le3\abs{v}^2\abs{\nabla v}$, which gives the second. Differentiating once more,
\[
\partial_i^2(\abs{v}^2v)=2\abs{\partial_iv}^2v+2(v\cdot\partial_i^2v)v+4(v\cdot\partial_iv)\partial_iv+\abs{v}^2\partial_i^2v ,
\]
so $\abs{\Delta(\abs{v}^2v)}\le3\abs{v}^2\abs{\Delta v}+6\abs{v}\abs{\nabla v}^2$ and, by (I4),
\[
\norm{\Delta(\abs{v}^2v)}\le3\norm{v}_{L^\infty}^2\norm{\Delta v}+6\norm{v}_{L^\infty}\norm{\nabla v}_{L^4}^2\le c\norm{v}_{L^\infty}^2\norm{v}_{H^2};
\]
conclude with (I1). For the difference write, with $z=v-w$,
\[
\abs{v}^2v-\abs{w}^2w=(z\cdot v)v+(w\cdot z)v+(w\cdot w)z
\]
and apply the algebra property (I2) to each term.

(I6) This follows from the Leibniz rule, since for integer $s$ the norm of $H^s$ is equivalent to $\sum_{\abs{\alpha}\le s}\norm{\partial^\alpha v}$.
\end{proof}

The next lemma justifies the energy identities used below and solves the linear problem.

\begin{lemma}\label{lem:linear}
\begin{enumerate}[leftmargin=2em,label=\textup{(\roman*)}]
\item \textup{(Chain rules.)} Let $m\in\MRs_T$. Then the functions $t\mapsto\norm{m(t)}^2$, $\norm{\nabla m(t)}^2$, $\norm{\Delta m(t)}^2$ and $\norm{m(t)}_{L^4}^4$ are absolutely continuous on $[0,T]$, and for almost every $t$,
\begin{align*}
\tfrac{\dd}{\dd t}\norm{m}^2&=2\ip{\partial_tm}{m}, &\tfrac{\dd}{\dd t}\norm{\nabla m}^2&=-2\ip{\partial_tm}{\Delta m},\\
\tfrac{\dd}{\dd t}\norm{\Delta m}^2&=2\ip{\partial_tm}{\Delta^2m}, &\tfrac{\dd}{\dd t}\norm{m}_{L^4}^4&=4\ip{\partial_tm}{\abs{m}^2m}.
\end{align*}
\item \textup{(Linear problem.)} For every $m_0\in H^2$ and $f\in L^2(0,T;L^2)$ there is a unique $m\in\MRs_T$ such that
\begin{equation}\label{eq:linear}
\partial_tm+\lambda_e\Delta^2m=f\quad\text{for almost every }t\in(0,T),\qquad m(0)=m_0 ,
\end{equation}
and it satisfies
\begin{equation}\label{eq:linest}
\norm{m}_{X_T}^2+\norm{\partial_tm}_{L^2(0,T;L^2)}^2\le c\,e^{2T}\bigl(\norm{m_0}_{H^2}^2+\norm{f}_{L^2(0,T;L^2)}^2\bigr).
\end{equation}
\end{enumerate}
\end{lemma}

\begin{proof}
Let $\Pi_n$ be the $L^2$-orthogonal projection onto the trigonometric polynomials with frequencies $\abs{\xi}\le n$. It commutes with $\Delta$, is a contraction on every $H^s$, and $\Pi_nv\to v$ in $H^s$ for $v\in H^s$.

(i) Let $m_n=\Pi_nm$. By dominated convergence, $m_n\to m$ in $\MRs_T$, hence in $C([0,T];H^2)$. Each $m_n$ belongs to $H^1(0,T;V_n)$ with $V_n=\Pi_nL^2$ finite-dimensional, and the four functionals are continuously differentiable on $V_n$, so the classical chain rule gives the integrated identities for $m_n$; for example,
\[
\norm{m_n(t)}_{L^4}^4-\norm{m_n(s)}_{L^4}^4=4\int_s^t\ip{\partial_tm_n}{\abs{m_n}^2m_n}\,\dd r .
\]
As $n\to\infty$, the left-hand sides converge because $H^2\hookrightarrow L^4$, and the right-hand sides converge because $\partial_tm_n\to\partial_tm$ in $L^2(0,T;L^2)$, while $m_n\to m$, $\Delta m_n\to\Delta m$ and $\abs{m_n}^2m_n\to\abs{m}^2m$ in $C([0,T];L^2)$ and $\Delta^2m_n\to\Delta^2m$ in $L^2(0,T;L^2)$. The integrated identities for $m$ are equivalent to the claim.

(ii) \emph{Estimate.} Let $m\in\MRs_T$ satisfy \eqref{eq:linear} and put $Y=\norm{\Delta m}^2+\norm{m}^2$. By (i) and $\ip{\Delta^2m}{m}=\norm{\Delta m}^2$,
\[
\tfrac12Y'+\lambda_e\norm{\Delta^2m}^2+\lambda_e\norm{\Delta m}^2=\ip{f}{\Delta^2m+m}\le\tfrac{\lambda_e}{2}\norm{\Delta^2m}^2+\tfrac1{2\lambda_e}\norm{f}^2+\tfrac12\norm{f}^2+\tfrac12\norm{m}^2 ,
\]
so $Y'+\lambda_e\norm{\Delta^2m}^2\le c\norm{f}^2+Y$. Gronwall's lemma gives $\sup_tY+\lambda_e\int_0^T\norm{\Delta^2m}^2\,\dd t\le2(1+T)e^T(Y(0)+c\int_0^T\norm{f}^2\,\dd t)$. Then \eqref{eq:linest} follows from (I1), $\int_0^T\norm{m}^2\,\dd t\le T\sup_tY$, $\partial_tm=f-\lambda_e\Delta^2m$ and $(1+T)^2\le2e^{T}$. In particular the solution is unique.

\emph{Existence.} For the data $(\Pi_nm_0,\Pi_nf)$, \eqref{eq:linear} is a linear system of ordinary differential equations in $V_n$ with right-hand side in $L^2(0,T;V_n)$; let $m_n\in H^1(0,T;V_n)$ be its solution. Applying \eqref{eq:linest} to $m_n-m_k$, whose data $(\Pi_n-\Pi_k)m_0$ and $(\Pi_n-\Pi_k)f$ tend to zero, we see that $(m_n)$ is a Cauchy sequence in $\MRs_T$. Its limit solves \eqref{eq:linear}.
\end{proof}

\subsection{The operators and the nonlinearity}\label{sec:nonlin}

Recall from Lemma~\ref{lem:gauge}(a) that, for $Q\in C^2(\T^d;\SO)$,
\[
L_Q=\Delta+B_Q,\qquad B_Qv=2\sum_{i=1}^d\Gamma_i^Q\partial_iv+\Theta^Qv,\qquad\Gamma_i^Q=Q^{\top}\partial_iQ,\quad\Theta^Q=Q^{\top}\Delta Q .
\]

\begin{lemma}\label{lem:coeff}
Let $Q,Q'\in C^4(\T^d;\SO)$ with $\norm{Q}_{C^4}\le\rhoR$ and $\norm{Q'}_{C^4}\le\rhoR$, and put $\delta=\norm{Q-Q'}_{C^4}$. Then:
\begin{enumerate}[leftmargin=2em,label=\textup{(\alph*)}]
\item for $s\in\{0,1,2\}$ and $v\in H^{s+1}$,
\[
\norm{B_Qv}_{H^s}\le c\rhoR^2\norm{v}_{H^{s+1}},\qquad\norm{(B_Q-B_{Q'})v}_{H^s}\le c\rhoR\,\delta\,\norm{v}_{H^{s+1}};
\]
\item $L_Q^2=\Delta^2+\cR_Q$ on $H^4$, where $\cR_Q=\Delta B_Q+B_Q\Delta+B_Q^2$ extends to $H^3$ and, for $v\in H^3$,
\[
\norm{\cR_Qv}\le c\rhoR^4\norm{v}_{H^3},\qquad\norm{(\cR_Q-\cR_{Q'})v}\le c\rhoR^3\,\delta\,\norm{v}_{H^3};
\]
\item pointwise, for $v\in H^2$,
\[
\bigl|\,\abs{D^Qv}-\abs{\nabla v}\,\bigr|\le c\rhoR\abs{v},\qquad\abs{B_Qv}\le c\rhoR^2\bigl(\abs{D^Qv}+\abs{v}\bigr),
\]
and $\norm{D^Q(B_Qv)}\le c\rhoR^3\norm{v}_{H^2}$;
\item $\norm{v}_{H^2}\le c\norm{L_Qv}+c\rhoR^4\norm{v}$ for $v\in H^2$.
\end{enumerate}
\end{lemma}

\begin{proof}
Since $\rhoR\ge1$, the product rule gives
\[
\norm{\Gamma_i^Q}_{C^3}+\norm{\Theta^Q}_{C^2}\le c\rhoR^2,\qquad\norm{\Gamma_i^Q-\Gamma_i^{Q'}}_{C^3}+\norm{\Theta^Q-\Theta^{Q'}}_{C^2}\le c\rhoR\,\delta ,
\]
where for the differences we write $\Gamma_i^Q-\Gamma_i^{Q'}=(Q-Q')^{\top}\partial_iQ+Q'^{\top}\partial_i(Q-Q')$ and similarly for $\Theta$.

(a) follows from these bounds and (I6). (b) The identity $L_Q^2=\Delta^2+\Delta B_Q+B_Q\Delta+B_Q^2$ is obtained by squaring $L_Q=\Delta+B_Q$. By (a),
\[
\norm{\cR_Qv}\le\norm{B_Qv}_{H^2}+\norm{B_Q\Delta v}+\norm{B_Q(B_Qv)}\le c\rhoR^2\norm{v}_{H^3}+c\rhoR^2\norm{\Delta v}_{H^1}+c\rhoR^4\norm{v}_{H^2}\le c\rhoR^4\norm{v}_{H^3}.
\]
For the difference, write $B=B_Q$, $B'=B_{Q'}$ and
$\cR_Q-\cR_{Q'}=\Delta(B-B')+(B-B')\Delta+B(B-B')+(B-B')B'$, and apply (a) to each term.

(c) Since $\abs{Q^{\top}}=1$, $\abs{\Gamma_i^Qv}\le\rhoR\abs{v}$ and $\abs{\Theta^Qv}\le d\rhoR\abs{v}$. The first inequality follows from $D_i^Qv-\partial_iv=\Gamma_i^Qv$. Then $\abs{B_Qv}\le c\rhoR(\abs{\nabla v}+\abs{v})\le c\rhoR(\abs{D^Qv}+c\rhoR\abs{v})$. Finally $\norm{D^Q(B_Qv)}\le\norm{\nabla(B_Qv)}+c\rhoR\norm{B_Qv}\le c\rhoR\norm{B_Qv}_{H^1}\le c\rhoR^3\norm{v}_{H^2}$ by (a).

(d) By (a) and (I1), $\norm{\Delta v}\le\norm{L_Qv}+c\rhoR^2\norm{v}_{H^1}\le\norm{L_Qv}+c\rhoR^2\norm{v}^{1/2}\norm{v}_{H^2}^{1/2}$. Hence, by (I1) and Young's inequality, $\norm{v}_{H^2}\le2\norm{L_Qv}+2\norm{v}+\tfrac12\norm{v}_{H^2}+c\rhoR^4\norm{v}$.
\end{proof}

For $Q\in C^4(\T^d;\SO)$ and $v\in H^3$ define the \emph{nonlinearity}
\begin{equation}\label{eq:N}
\cN_Q(v)=-\lambda_e\cR_Qv+(\lambda_r-\lambda_e\kappa_1)L_Qv+\lambda_r\kappa_1v-\lambda_r\kappa_2\abs{v}^2v+\lambda_e\kappa_2L_Q(\abs{v}^2v)-\gamma\,v\times L_Qv .
\end{equation}
Expanding \eqref{eq:FQ} exactly as in \eqref{eq:Fexpanded}, and using $L_Q^2=\Delta^2+\cR_Q$, we obtain $F_Q(v)=-\lambda_e\Delta^2v+\cN_Q(v)$ for $v\in H^4$. Therefore $m\in\MRs_T$ is a solution of the transformed equation \eqref{eq:TE} if and only if
\begin{equation}\label{eq:semilinear}
\partial_tm+\lambda_e\Delta^2m=\cN_{R(t)}(m)\quad\text{for almost every }t\in(0,T),\qquad m(0)=m_0 .
\end{equation}
The rotation field enters only through $\cN$, which is of order three.

\begin{lemma}\label{lem:N}
Let $Q,Q',\rhoR,\delta$ be as in Lemma~\ref{lem:coeff} and $v,w\in H^3$. Then:
\begin{enumerate}[leftmargin=2.6em,label=\textup{(N\arabic*)}]
\item $\norm{\cN_Q(v)}\le c\rhoR^4\bigl[\norm{v}_{H^3}+(1+\norm{v}_{L^\infty}^2)\norm{v}_{H^2}\bigr]$;
\item $\norm{\cN_Q(v)-\cN_Q(w)}\le c\rhoR^4\bigl[\norm{v-w}_{H^3}+(1+\norm{v}_{H^2}^2+\norm{w}_{H^2}^2)\norm{v-w}_{H^2}\bigr]$;
\item $\norm{\cN_Q(v)-\cN_{Q'}(v)}\le c\rhoR^3\,\delta\,\bigl[\norm{v}_{H^3}+1+\norm{v}_{H^2}^3\bigr]$.
\end{enumerate}
In particular, $(Q,v)\mapsto\cN_Q(v)$ is continuous from $C^4(\T^d;\SO)\times H^3$ to $L^2$.
\end{lemma}

\begin{proof}
By Lemma~\ref{lem:coeff}(a) with $s=0$, $\norm{L_Qv}\le\norm{\Delta v}+c\rhoR^2\norm{v}_{H^1}\le c\rhoR^2\norm{v}_{H^2}$.

(N1) We estimate the six terms of \eqref{eq:N}: $\norm{\cR_Qv}\le c\rhoR^4\norm{v}_{H^3}$ by Lemma~\ref{lem:coeff}(b); $\norm{L_Qv}\le c\rhoR^2\norm{v}_{H^2}$; $\norm{\abs{v}^2v}\le\norm{v}_{L^\infty}^2\norm{v}$; $\norm{L_Q(\abs{v}^2v)}\le c\rhoR^2\norm{\abs{v}^2v}_{H^2}\le c\rhoR^2\norm{v}_{L^\infty}^2\norm{v}_{H^2}$ by (I5); and $\norm{v\times L_Qv}\le c\rhoR^2\norm{v}_{L^\infty}\norm{v}_{H^2}\le c\rhoR^2(1+\norm{v}_{L^\infty}^2)\norm{v}_{H^2}$.

(N2) Let $z=v-w$. The three linear terms are bounded by $c\rhoR^4\norm{z}_{H^3}$. By (I5), $\norm{\abs{v}^2v-\abs{w}^2w}+\norm{L_Q(\abs{v}^2v-\abs{w}^2w)}\le c\rhoR^2(\norm{v}_{H^2}^2+\norm{w}_{H^2}^2)\norm{z}_{H^2}$. Finally $v\times L_Qv-w\times L_Qw=z\times L_Qv+w\times L_Qz$, and by (I2) its norm is at most $c\rhoR^2(\norm{v}_{H^2}+\norm{w}_{H^2})\norm{z}_{H^2}$.

(N3) Since $L_Q-L_{Q'}=B_Q-B_{Q'}$,
\begin{align*}
\cN_Q(v)-\cN_{Q'}(v)&=-\lambda_e(\cR_Q-\cR_{Q'})v+(\lambda_r-\lambda_e\kappa_1)(B_Q-B_{Q'})v\\
&\quad+\lambda_e\kappa_2(B_Q-B_{Q'})(\abs{v}^2v)-\gamma\,v\times(B_Q-B_{Q'})v .
\end{align*}
By Lemma~\ref{lem:coeff}(a),(b), (I2) and (I5), the four terms are bounded by $c\rhoR^3\delta\norm{v}_{H^3}$, $c\rhoR\delta\norm{v}_{H^1}$, $c\rhoR\delta\norm{\abs{v}^2v}_{H^1}\le c\rhoR\delta\norm{v}_{H^2}^3$ and $c\rhoR\delta\norm{v}_{L^\infty}\norm{v}_{H^1}\le c\rhoR\delta\norm{v}_{H^2}^2$, respectively.

The continuity statement follows from (N2) and (N3).
\end{proof}

\subsection{Stability and uniqueness}\label{sec:stab}

\begin{proposition}[Stability]\label{prop:lip}
Let $R^1$ and $R^2$ be rotation fields with $\norm{R^i}_{C([0,T];C^4)}\le\rhoR$, and let $m^i\in\MRs_T$ be a solution of the transformed equation with rotation field $R^i$ and initial datum $m_0^i\in H^2$, $i=1,2$. Let $M\ge0$ be such that $\norm{m^i}_{X_T}\le M$ for $i=1,2$, and $\delta=\norm{R^1-R^2}_{C([0,T];C^4)}$. Then
\begin{equation}\label{eq:stab}
\norm{m^1-m^2}_{X_T}^2\le\exp\bigl(P(\rhoR)(1+M^4)(1+T)\bigr)\Bigl(\norm{m_0^1-m_0^2}_{H^2}^2+\delta^2\Bigr).
\end{equation}
In particular, for a given rotation field and a given initial datum the transformed equation has at most one solution in $\MRs_T$.
\end{proposition}

\begin{proof}
Let $z=m^1-m^2\in\MRs_T$. By \eqref{eq:semilinear}, for almost every $t$,
\[
\partial_tz+\lambda_e\Delta^2z=G_1+G_2,\qquad G_1=\cN_{R^1(t)}(m^1)-\cN_{R^1(t)}(m^2),\quad G_2=\cN_{R^1(t)}(m^2)-\cN_{R^2(t)}(m^2).
\]
Since $\sup_t\norm{m^i(t)}_{H^2}\le M$, (N2) and (N3) give
\[
\norm{G_1}\le c\rhoR^4\bigl[\norm{z}_{H^3}+(1+2M^2)\norm{z}_{H^2}\bigr],\qquad\norm{G_2}\le c\rhoR^3\,\delta\,\bigl[\norm{m^2}_{H^3}+1+M^3\bigr].
\]
Put $Y=\norm{\Delta z}^2+\norm{z}^2$, so that $\tfrac12\norm{z}_{H^2}^2\le Y\le\norm{z}_{H^2}^2$ by (I1). By Lemma~\ref{lem:linear}(i) and $\ip{\Delta^2z}{z}=\norm{\Delta z}^2$,
\[
\tfrac12Y'+\lambda_e\norm{\Delta^2z}^2+\lambda_e\norm{\Delta z}^2=\ip{G_1+G_2}{\Delta^2z+z}\le\bigl(\norm{G_1}+\norm{G_2}\bigr)\bigl(\norm{\Delta^2z}+\norm{z}\bigr).
\]
By (I1), $\norm{z}_{H^3}\le\norm{z}_{H^2}^{1/2}\norm{z}_{H^4}^{1/2}\le2\norm{z}_{H^2}^{1/2}(\norm{\Delta^2z}+\norm{z})^{1/2}$. Young's inequality therefore gives
\begin{align*}
c\rhoR^4\norm{z}_{H^3}\bigl(\norm{\Delta^2z}+\norm{z}\bigr)&\le\tfrac{\lambda_e}{16}\bigl(\norm{\Delta^2z}+\norm{z}\bigr)^2+P(\rhoR)\norm{z}_{H^2}^2,\\
c\rhoR^4(1+2M^2)\norm{z}_{H^2}\bigl(\norm{\Delta^2z}+\norm{z}\bigr)&\le\tfrac{\lambda_e}{16}\bigl(\norm{\Delta^2z}+\norm{z}\bigr)^2+P(\rhoR)(1+M^4)\norm{z}_{H^2}^2,\\
\norm{G_2}\bigl(\norm{\Delta^2z}+\norm{z}\bigr)&\le\tfrac{\lambda_e}{16}\bigl(\norm{\Delta^2z}+\norm{z}\bigr)^2+P(\rhoR)\,\delta^2\bigl(\norm{m^2}_{H^3}^2+1+M^6\bigr).
\end{align*}
Since $(\norm{\Delta^2z}+\norm{z})^2\le2\norm{\Delta^2z}^2+2\norm{z}^2$, we obtain
\[
Y'+\lambda_e\norm{\Delta^2z}^2\le P(\rhoR)(1+M^4)\,Y+P(\rhoR)\,\delta^2\bigl(\norm{m^2}_{H^3}^2+1+M^6\bigr).
\]
By (I1) and the Cauchy--Schwarz inequality, $\int_0^T\norm{m^2}_{H^3}^2\,\dd t\le\int_0^T\norm{m^2}_{H^2}\norm{m^2}_{H^4}\,\dd t\le T^{1/2}M^2$. Gronwall's lemma, with $a=P(\rhoR)(1+M^4)$, yields
\[
\sup_{t\le T}Y(t)+\lambda_e\int_0^T\norm{\Delta^2z}^2\,\dd t\le(2+aT)e^{aT}\Bigl(Y(0)+P(\rhoR)\,\delta^2\bigl(T^{1/2}M^2+T(1+M^6)\bigr)\Bigr).
\]
By (I1), $\norm{z}_{X_T}^2\le2\sup_tY+8\int_0^T(\norm{\Delta^2z}^2+\norm{z}^2)\,\dd t$. All factors that are polynomial in $\rhoR$, $M$ and $T$ are bounded by $\exp(P(\rhoR)(1+M^4)(1+T))$ for a suitable $P$, which gives \eqref{eq:stab}. If $R^1=R^2$ and $m_0^1=m_0^2$, the right-hand side of \eqref{eq:stab} vanishes, which is the uniqueness statement.
\end{proof}

\subsection{Local existence}\label{sec:local}

\begin{proposition}[Local existence]\label{prop:local}
For every $M_0\ge0$ there is a number $T_1=T_1(\rhoR,M_0)\in(0,1]$, non-increasing in $\rhoR$ and in $M_0$, with the following property: if $T\le T_1$, $\norm{R}_{C([0,T];C^4)}\le\rhoR$ and $\norm{m_0}_{H^2}\le M_0$, then the transformed equation with rotation field $R$ and initial datum $m_0$ has a solution $m\in\MRs_T$.
\end{proposition}

\begin{proof}
Let $T\le1$. For $v\in X_T$ the function $t\mapsto\cN_{R(t)}(v(t))$ is defined for almost every $t$ and is strongly measurable with values in $L^2$, by the continuity statement of Lemma~\ref{lem:N}. By (N1) and (I2), $\norm{\cN_{R(t)}(v)}\le c\rhoR^4[\norm{v}_{H^3}+(1+c\norm{v}_{H^2}^2)\norm{v}_{H^2}]$. By (I1) and the Cauchy--Schwarz inequality,
\begin{equation}\label{eq:H3time}
\int_0^T\norm{v}_{H^3}^2\,\dd t\le\sup_{t\le T}\norm{v(t)}_{H^2}\,T^{1/2}\Bigl(\int_0^T\norm{v}_{H^4}^2\,\dd t\Bigr)^{1/2}\le T^{1/2}\norm{v}_{X_T}^2 .
\end{equation}
Using this, $T\le1$, and (N2) in the same way, we find a constant $c_1$ such that for all $v,w\in X_T$,
\begin{align}
\norm{\cN_R(v)}_{L^2(0,T;L^2)}&\le c_1\rhoR^4\,T^{1/4}\bigl(1+\norm{v}_{X_T}^2\bigr)\norm{v}_{X_T},\label{eq:Nbound}\\
\norm{\cN_R(v)-\cN_R(w)}_{L^2(0,T;L^2)}&\le c_1\rhoR^4\,T^{1/4}\bigl(1+\norm{v}_{X_T}^2+\norm{w}_{X_T}^2\bigr)\norm{v-w}_{X_T}.\label{eq:Ndiff}
\end{align}
For $v\in X_T$ let $\mathcal T(v)\in\MRs_T\subset X_T$ be the solution of the linear problem \eqref{eq:linear} with $f=\cN_R(v)$ and initial datum $m_0$ (Lemma~\ref{lem:linear}(ii)). Let $c_*$ be the constant $c\,e^{2}$ of \eqref{eq:linest} for $T\le1$, and put
\[
r^2=2c_*(1+M_0^2),\qquad T_1=\min\Bigl\{1,\ \bigl(4c_*c_1^2\rhoR^8(1+2r^2)^2\bigr)^{-2}\Bigr\}.
\]
Let $T\le T_1$ and let $\mathbb B_r$ be the closed ball of radius $r$ in $X_T$. For $v,w\in\mathbb B_r$, by \eqref{eq:linest}, \eqref{eq:Nbound}, \eqref{eq:Ndiff} and the choice of $T_1$,
\begin{align*}
\norm{\mathcal T(v)}_{X_T}^2&\le c_*M_0^2+c_*c_1^2\rhoR^8\,T^{1/2}(1+r^2)^2r^2\le\tfrac12r^2+\tfrac14r^2\le r^2,\\
\norm{\mathcal T(v)-\mathcal T(w)}_{X_T}^2&\le c_*c_1^2\rhoR^8\,T^{1/2}(1+2r^2)^2\norm{v-w}_{X_T}^2\le\tfrac14\norm{v-w}_{X_T}^2 .
\end{align*}
Thus $\mathcal T$ maps $\mathbb B_r$ into itself and is a contraction. By Banach's fixed point theorem there is $m\in\mathbb B_r$ with $m=\mathcal T(m)$. Then $m\in\MRs_T$, $m(0)=m_0$ and $\partial_tm+\lambda_e\Delta^2m=\cN_R(m)$ almost everywhere, that is, $m$ solves \eqref{eq:semilinear}.
\end{proof}

\subsection{A priori estimates}\label{sec:apriori}

Recall the constants $a_0$, $C_0$ from \eqref{eq:K0}, the quantities $K_0(\cdot)$, $E_0(\cdot)$ from \eqref{eq:K0v} and the energy $\cE$ from \eqref{eq:energy}. In this subsection $m_0\in H^2$ is fixed and we abbreviate $K_0=K_0(m_0)$ and $E_0=E_0(m_0)$. Note that $E_0\ge1$, $\norm{m_0}^2\le E_0$ and $K_0\le cE_0$.

\begin{proposition}[A priori estimates]\label{prop:apriori}
Let $m\in\MRs_T$ be a solution of the transformed equation with rotation field $R$ and initial datum $m_0\in H^2$. Then:
\begin{enumerate}[leftmargin=2em,label=\textup{(\alph*)}]
\item \textup{($L^2$ bound, independent of $R$.)} For all $t\in[0,T]$,
\begin{gather*}
\norm{m(t)}^2\le K_0,\\
\norm{m(t)}^2+\int_0^t\Bigl(\lambda_e\norm{Lm}^2+2\lambda_e\kappa_2\norm{\abs{m}\abs{Dm}}^2+\lambda_r\kappa_2\norm{m}_{L^4}^4\Bigr)\dd s\le\norm{m_0}^2+C_0t .
\end{gather*}
\item \textup{($H^1$ bound, polynomial in $\rhoR$.)}
\[
\sup_{t\in[0,T]}\norm{\nabla m(t)}^2+\int_0^T\bigl(\norm{\cH}^2+\norm{D\cH}^2\bigr)\dd t\le P(\rhoR)\,(1+T)\,E_0 .
\]
\item \textup{($H^2$ bound, polynomial in $\rhoR$.)}
\[
\norm{m}_{X_T}^2+\norm{\partial_tm}_{L^2(0,T;L^2)}^2\le c\norm{m_0}_{H^2}^2+P(\rhoR)\,(1+T)^8\,E_0^7 .
\]
\end{enumerate}
\end{proposition}

\begin{proof}
For almost every $t$ we have $m(t)\in H^4$, hence $\cH(t)\in H^2$ by Lemma~\ref{lem:gauge}(d), and $\partial_tm=\lambda_r\cH-\lambda_eL\cH-\gamma\,m\times\cH$. All identities below hold for such $t$, and the differentiation of norms is justified by Lemma~\ref{lem:linear}(i).

\smallskip
\emph{Proof of} (a). Since $(m\times\cH)\cdot m=0$ pointwise and $L$ is symmetric on $H^2$ (Lemma~\ref{lem:gauge}(b)),
\[
\tfrac12\tfrac{\dd}{\dd t}\norm{m}^2=\ip{\partial_tm}{m}=\lambda_r\ip{\cH}{m}-\lambda_e\ip{\cH}{Lm}.
\]
By Lemma~\ref{lem:gauge}(b),(c),
\begin{align*}
\ip{\cH}{m}&=\ip{Lm}{m}+\kappa_1\norm{m}^2-\kappa_2\norm{m}_{L^4}^4=-\norm{Dm}^2+\kappa_1\norm{m}^2-\kappa_2\norm{m}_{L^4}^4,\\
\ip{\cH}{Lm}&=\norm{Lm}^2+\kappa_1\ip{m}{Lm}-\kappa_2\ip{\abs{m}^2m}{Lm}\\
&=\norm{Lm}^2-\kappa_1\norm{Dm}^2+\kappa_2\int_{\T^d}\Bigl(\abs{m}^2\abs{Dm}^2+2\sum_{i}(m\cdot D_im)^2\Bigr)\dd x,
\end{align*}
where we used $\ip{\abs{m}^2m}{Lm}=-\sum_i\ip{D_i(\abs{m}^2m)}{D_im}$ and $D_i(\abs{m}^2m)=2(m\cdot D_im)m+\abs{m}^2D_im$. Hence
\begin{equation}\label{eq:L2bal}
\begin{aligned}
\tfrac12\tfrac{\dd}{\dd t}\norm{m}^2&+\lambda_e\norm{Lm}^2+\lambda_e\kappa_2\norm{\abs{m}\abs{Dm}}^2+2\lambda_e\kappa_2\sum_i\norm{m\cdot D_im}^2+\lambda_r\kappa_2\norm{m}_{L^4}^4\\
&=(\lambda_e\kappa_1-\lambda_r)\norm{Dm}^2+\lambda_r\kappa_1\norm{m}^2 .
\end{aligned}
\end{equation}
Since $\norm{Dm}^2=-\ip{Lm}{m}\le\norm{Lm}\norm{m}$, Young's inequality and the definition of $a_0$ show that the right-hand side of \eqref{eq:L2bal} is at most $\tfrac{\lambda_e}{2}\norm{Lm}^2+a_0\norm{m}^2$. We use $\norm{m}^2\le\abs{\T^d}^{1/2}\norm{m}_{L^4}^2$ in two ways. First, dropping non-negative terms, $y=\norm{m}^2$ satisfies
\[
\tfrac12y'\le a_0y-\lambda_r\kappa_2\abs{\T^d}^{-1}y^2 ,
\]
so $y$ is non-increasing whenever $y>a_0\abs{\T^d}/(\lambda_r\kappa_2)$; this gives $\norm{m(t)}^2\le K_0$. Second, $a_0\norm{m}^2\le\tfrac{\lambda_r\kappa_2}{2}\norm{m}_{L^4}^4+\tfrac12C_0$ by Young's inequality, so
\[
\tfrac12\tfrac{\dd}{\dd t}\norm{m}^2+\tfrac{\lambda_e}{2}\norm{Lm}^2+\lambda_e\kappa_2\norm{\abs{m}\abs{Dm}}^2+\tfrac{\lambda_r\kappa_2}{2}\norm{m}_{L^4}^4\le\tfrac12C_0 ;
\]
multiplying by two and integrating gives the second inequality in (a).

\smallskip
\emph{Proof of} (b). By Lemma~\ref{lem:linear}(i), $\cE(m(t))$ is absolutely continuous and $\tfrac{\dd}{\dd t}\cE(m)=\ip{\partial_tm}{-\Delta m-\kappa_1m+\kappa_2\abs{m}^2m}$. Since $\cH=\Delta m+Bm+\kappa_1m-\kappa_2\abs{m}^2m$, the second factor equals $-\cH+Bm$, so
\[
\tfrac{\dd}{\dd t}\cE(m)=-\ip{\partial_tm}{\cH}+\ip{\partial_tm}{Bm}.
\]
By Lemma~\ref{lem:gauge}(b), $\ip{L\cH}{\cH}=-\norm{D\cH}^2$, and $(m\times\cH)\cdot\cH=0$. Hence
\begin{align*}
-\ip{\partial_tm}{\cH}&=-\lambda_r\norm{\cH}^2-\lambda_e\norm{D\cH}^2 ,\\
\ip{\partial_tm}{Bm}&=\lambda_r\ip{\cH}{Bm}+\lambda_e\sum_i\ip{D_i\cH}{D_i(Bm)}-\gamma\ip{m\times\cH}{Bm},
\end{align*}
where $Bm\in H^2$ was used for the integration by parts. By Young's inequality,
\[
\tfrac{\dd}{\dd t}\cE(m)+\tfrac{\lambda_r}{2}\norm{\cH}^2+\tfrac{\lambda_e}{2}\norm{D\cH}^2\le\lambda_r\norm{Bm}^2+\tfrac{\lambda_e}{2}\norm{D(Bm)}^2+\tfrac{\gamma^2}{\lambda_r}\norm{\abs{m}\abs{Bm}}^2 .
\]
By Lemma~\ref{lem:coeff}(a),(c), $\norm{Bm}\le c\rhoR^2\norm{m}_{H^1}$, $\norm{D(Bm)}\le c\rhoR^3\norm{m}_{H^2}$ and $\abs{m}\abs{Bm}\le c\rhoR^2(\abs{m}\abs{Dm}+\abs{m}^2)$. Therefore
\begin{equation}\label{eq:Ebal}
\tfrac{\dd}{\dd t}\cE(m)+\tfrac{\lambda_r}{2}\norm{\cH}^2+\tfrac{\lambda_e}{2}\norm{D\cH}^2\le P(\rhoR)\Bigl(\norm{m}_{H^2}^2+\norm{\abs{m}\abs{Dm}}^2+\norm{m}_{L^4}^4\Bigr).
\end{equation}
No Gronwall argument is needed, because the right-hand side is already controlled by part (a): by Lemma~\ref{lem:coeff}(d), $\norm{m}_{H^2}^2\le c\norm{Lm}^2+c\rhoR^8K_0$, so
\begin{equation}\label{eq:H2int}
\int_0^T\Bigl(\norm{m}_{H^2}^2+\norm{\abs{m}\abs{Dm}}^2+\norm{m}_{L^4}^4\Bigr)\dd t\le P(\rhoR)\bigl(\norm{m_0}^2+C_0T+K_0T\bigr)\le P(\rhoR)(1+T)E_0 .
\end{equation}
Moreover, by Young's inequality, $\tfrac{\kappa_1^+}{2}\norm{v}^2\le\tfrac{\kappa_2}{4}\norm{v}_{L^4}^4+c$, hence $\cE(v)\ge\tfrac12\norm{\nabla v}^2-c$, and $\cE(m_0)\le cE_0$. Integrating \eqref{eq:Ebal} gives (b).

\smallskip
\emph{Proof of} (c). Put $M_1=1+\sup_{t\le T}\norm{m(t)}_{H^1}$; by (a) and (b), $M_1^2\le P(\rhoR)(1+T)E_0$. Let $y=\norm{m}_{H^4}$ and $D=\norm{\Delta^2m}$. By (N1), the interpolation inequalities in (I1), and $\norm{m}_{L^\infty}^2\norm{m}_{H^2}\le c\norm{m}_{H^1}\norm{m}_{H^2}^2$ from (I3),
\begin{equation}\label{eq:Npoly}
\norm{\cN_{R(t)}(m)}\le c\rhoR^4\bigl(M_1^{1/3}y^{2/3}+M_1^{2/3}y^{1/3}+M_1^{7/3}y^{2/3}\bigr)\le c\rhoR^4M_1^{7/3}\bigl(1+y^{2/3}\bigr),
\end{equation}
since $M_1\ge1$ and $y^{1/3}\le1+y^{2/3}$. By (I1), $y\le3(D+M_1)$. By Lemma~\ref{lem:linear}(i), \eqref{eq:semilinear} and Young's inequality (with exponents $\frac65$ and $6$ for the term with $D^{5/3}$),
\[
\tfrac12\tfrac{\dd}{\dd t}\norm{\Delta m}^2+\lambda_eD^2=\ip{\cN_{R(t)}(m)}{\Delta^2m}\le c\rhoR^4M_1^{3}D+c\rhoR^4M_1^{7/3}D^{5/3}\le\tfrac{\lambda_e}{2}D^2+P(\rhoR)\bigl(1+M_1^{14}\bigr).
\]
The right-hand side contains no factor $\norm{\Delta m}^2$, so no Gronwall argument is needed: integrating,
\[
\sup_{t\le T}\norm{\Delta m(t)}^2+\lambda_e\int_0^T\norm{\Delta^2m}^2\,\dd t\le2\norm{\Delta m_0}^2+2TP(\rhoR)\bigl(1+M_1^{14}\bigr)\le2\norm{m_0}_{H^2}^2+P(\rhoR)(1+T)^8E_0^7 .
\]
By (I1) and (a), $\norm{m}_{X_T}^2\le2\sup_t(\norm{\Delta m}^2+\norm{m}^2)+8\int_0^T(\norm{\Delta^2m}^2+\norm{m}^2)\,\dd t$, which is bounded as claimed since $K_0\le cE_0$. Finally $\partial_tm=-\lambda_e\Delta^2m+\cN_{R(t)}(m)$, and by \eqref{eq:Npoly} and Young's inequality $\norm{\cN_{R(t)}(m)}^2\le y^2+P(\rhoR)(1+M_1^{14})$; integrating in time gives the bound for $\partial_tm$.
\end{proof}

\begin{remark}[Role of $\lambda_e$ and of $d\le3$]\label{rem:fourth}
\textup{(a)} All terms of $\cN_Q$, including the precession term $\gamma\,v\times L_Qv$, have order at most three and are absorbed by $\lambda_e\norm{\Delta^2m}^2$. In (c), interpolating between $H^1$ and $H^4$ rather than $H^2$ and $H^4$ avoids Gronwall's lemma, which makes the bound polynomial in $\rhoR$.
\textup{(b)} The constants grow like negative powers of $\lambda_e$, so the estimates are not uniform as $\lambda_e\to0$. The restriction $d\le3$ enters through (I2), (I3) and (I5).
\end{remark}

\subsection{Proof of Theorem~\ref{thm:A}}\label{sec:proofA}

\begin{proof}[Proof of Theorem~\ref{thm:A}]
\emph{Uniqueness} in (i) is Proposition~\ref{prop:lip}.

\emph{Existence} in (i). Put
\[
M_*=\Bigl[c\norm{m_0}_{H^2}^2+P(\rhoR)(1+T)^8E_0(m_0)^7\Bigr]^{1/2},
\]
with $c$, $P$ as in Proposition~\ref{prop:apriori}(c), enlarged so that $M_*\ge\norm{m_0}_{H^2}$. By that proposition, applied on $[0,T']$, every solution $m\in\MRs_{T'}$ with $T'\le T$ satisfies $\norm{m(t)}_{H^2}\le M_*$ for all $t\in[0,T']$. Let $T_1=T_1(\rhoR,M_*)$ be given by Proposition~\ref{prop:local} and $t_k=\min\{kT_1,T\}$. We show by induction on $k$ that there is a solution in $\MRs(0,t_k)$. For $k=1$ this is Proposition~\ref{prop:local}, since $\norm{m_0}_{H^2}\le M_*$. If $m$ is a solution on $[0,t_k]$ with $t_k<T$, then $\norm{m(t_k)}_{H^2}\le M_*$, and Proposition~\ref{prop:local}, applied on $[t_k,t_{k+1}]$ in the sense of the convention on subintervals, gives a solution $\widetilde m\in\MRs(t_k,t_{k+1})$ with $\widetilde m(t_k)=m(t_k)$. The function equal to $m$ on $[0,t_k]$ and to $\widetilde m$ on $[t_k,t_{k+1}]$ belongs to $\MRs(0,t_{k+1})$, because it is continuous at $t_k$ with values in $L^2$, and it satisfies \eqref{eq:TE} almost everywhere. After finitely many steps $t_k=T$.

(ii) is Proposition~\ref{prop:apriori}.

(iii) Let $\norm{m_0^i}_{H^2}\le M_0$. Since $E_0(v)\le c(1+\norm{v}_{H^2}^4)$ by (I2), Proposition~\ref{prop:apriori}(c) gives
\[
\norm{m^i}_{X_T}\le\Psi_0(\rhoR,T,M_0):=\bigl[c(1+M_0^2)+P(\rhoR)(1+T)^8(1+M_0^4)^7\bigr]^{1/2},\qquad i=1,2 .
\]
Proposition~\ref{prop:lip} with $M=\Psi_0(\rhoR,T,M_0)$ and $\delta=\norm{R^1-R^2}_{C([0,T];C^4)}$ gives
\[
\norm{m^1-m^2}_{X_T}\le\exp\bigl(P(\rhoR)(1+\Psi_0^4)(1+T)\bigr)\bigl(\norm{m_0^1-m_0^2}_{H^2}+\delta\bigr).
\]
For the second term in (iii) write $R^1m^1-R^2m^2=R^1(m^1-m^2)+(R^1-R^2)m^2$. By (I6) with $s=2$ and $s=4$,
\[
\norm{R^1m^1-R^2m^2}_{X_T}\le c\rhoR\norm{m^1-m^2}_{X_T}+c\,\delta\,\norm{m^2}_{X_T}\le c\rhoR\norm{m^1-m^2}_{X_T}+c\,\delta\,\Psi_0 .
\]
Hence (iii) holds with $\Psi=(1+c\rhoR)\exp(P(\rhoR)(1+\Psi_0^4)(1+T))+c\Psi_0$, which is continuous, non-decreasing in each argument, and depends only on $d$ and the parameters. Since $\Psi_0^4$ is a polynomial in $(\rhoR,T,M_0)$, $\Psi\le\exp(P_\Psi(\rhoR,T,M_0))$ for a polynomial $P_\Psi$ with non-negative coefficients.
\end{proof}

\section{The stochastic equation}\label{sec:spde}

We prove Theorem~\ref{thm:B} for the equation \eqref{eq:sllbar0} with drift field $h_0$, where $R$ is the rotation flow with drift field $h_0$; the case $h_0=\sum_{i<j}c_{ij}\,h_i\times h_j$ is used for Theorem~\ref{thm:D}. Path by path, Section~\ref{sec:pathwise} gives $m$ and Proposition~\ref{prop:equiv} identifies $Rm$ with a strong solution; it remains to show adaptedness and to convert the pathwise bounds.

Throughout this section, Assumption~\ref{ass} holds, $T>0$, and $h_0$ is as in \eqref{eq:h0}.

\subsection{The solution map of the transformed equation}\label{sec:solmap}

For $t>0$ let
\[
\mathfrak R_t=C([0,t];C^4(\T^d;\SO))
\]
with the metric of $C([0,t];C^4)$. For $Q\in\mathfrak R_t$ and $m_0\in H^2$ let
\[
\mathcal M_t(Q,m_0)\in\MRs(0,t)
\]
be the solution of the transformed equation on $[0,t]$ with rotation field $Q$ and initial datum $m_0$ (Theorem~\ref{thm:A}(i)).

\begin{lemma}[Solution map]\label{lem:solmap}
Let $0<t\le T$.
\begin{enumerate}[leftmargin=2em,label=\textup{(\roman*)}]
\item \textup{(Continuity.)} The map $\mathcal M_t\colon\mathfrak R_t\times H^2\to X(0,t)$ is continuous. More precisely, if $Q^1,Q^2\in\mathfrak R_t$ and $m_0^1,m_0^2\in H^2$ satisfy $\norm{Q^i}_{C([0,t];C^4)}\le\rhoR$ and $\norm{m_0^i}_{H^2}\le M_0$, then
\[
\norm{\mathcal M_t(Q^1,m_0^1)-\mathcal M_t(Q^2,m_0^2)}_{X(0,t)}\le\Psi(\rhoR,t,M_0)\Bigl(\norm{m_0^1-m_0^2}_{H^2}+\norm{Q^1-Q^2}_{C([0,t];C^4)}\Bigr),
\]
with $\Psi$ as in Theorem~\ref{thm:A}(iii).
\item \textup{(Causality.)} For $Q\in\mathfrak R_T$ and $m_0\in H^2$, the restriction of $\mathcal M_T(Q,m_0)$ to $[0,t]$ equals $\mathcal M_t(Q|_{[0,t]},m_0)$.
\end{enumerate}
\end{lemma}

\begin{proof}
(i) is Theorem~\ref{thm:A}(iii) on the interval $[0,t]$.

(ii) Let $m=\mathcal M_T(Q,m_0)$. Its restriction to $[0,t]$ belongs to $\MRs(0,t)$, takes the value $m_0$ at time $0$, and satisfies \eqref{eq:TE} for almost every $s\in(0,t)$ with the rotation field $Q|_{[0,t]}\in\mathfrak R_t$. By the uniqueness statement of Theorem~\ref{thm:A}(i) on $[0,t]$, it equals $\mathcal M_t(Q|_{[0,t]},m_0)$.
\end{proof}

Causality expresses that the solution of the transformed equation on $[0,t]$ depends only on the rotation field on $[0,t]$. It is what makes the transformed solution adapted.

\subsection{Adaptedness}\label{sec:adapted}

\subsubsection*{Normalisation of the rotation flow}
Let $\mathcal O$ be the null set off which $R(\omega)\in C([0,T];C^j(\T^d;\SO))$ for all $j$ (Lemma~\ref{lem:flow}(i)), and put $R=I$ on $\mathcal O$. Since $\mathcal O\in\mathcal F_0$, the modified process is adapted and indistinguishable from $R$, so Lemma~\ref{lem:flow} and Proposition~\ref{prop:equiv} apply. \emph{Henceforth every path of $R$ lies in $\mathfrak R_T$ and is continuous with values in $\mathbf H^6$.} As in \eqref{eq:rho},
\[
\rho=\norm{R}_{C([0,T];C^4)} .
\]

\begin{lemma}\label{lem:Rmeas}
\begin{enumerate}[leftmargin=2em,label=\textup{(\roman*)}]
\item For every $t\in(0,T]$, the map $\omega\mapsto R(\omega)|_{[0,t]}$ from $\Omega$ to $\mathfrak R_t$ is $\mathcal F_t$-measurable, where $\mathfrak R_t$ carries its Borel $\sigma$-algebra.
\item $\rho$ is a random variable, $\rho\ge1$, and $\E\rho^p<\infty$ for every $p\in[1,\infty)$.
\end{enumerate}
\end{lemma}

\begin{proof}
(i) By the normalisation and Lemma~\ref{lem:flow}(iv), $R$ is an $(\mathcal F_t)$-adapted $\mathbf H^6$-valued process all of whose paths are continuous. The Borel $\sigma$-algebra of the separable Banach space $E=C([0,t];\mathbf H^6)$ is generated by closed balls, and
\[
\bigl\{f\in E:\ \sup_{r\le t}\norm{f(r)-g(r)}_{\mathbf H^6}\le\varepsilon\bigr\}=\bigcap_{r\in([0,t]\cap\mathbb Q)\cup\{t\}}\bigl\{f\in E:\ \norm{f(r)-g(r)}_{\mathbf H^6}\le\varepsilon\bigr\}.
\]
Since $R(r)$ is $\mathcal F_t$-measurable for $r\le t$, $R|_{[0,t]}$ is an $\mathcal F_t$-measurable $E$-valued random variable. As $6>4+d/2$, \textup{(M2)} gives $E\hookrightarrow C([0,t];C^4)$, which proves (i).

(ii) $\rho$ is the norm of $R|_{[0,T]}$ in $C([0,T];C^4)$, a continuous function of it, so it is measurable by (i). Since $\abs{R(t,x)}=1$ for every $(t,x)$, $\rho\ge1$. The moments are finite by Lemma~\ref{lem:flow}(iii) with $j=4$.
\end{proof}

\begin{proposition}[The transformed solution]\label{prop:mu}
For every $\omega\in\Omega$ put
\begin{equation}\label{eq:mu}
m(\omega)=\mathcal M_T\bigl(R(\omega),u_0\bigr),\qquad u(\omega)=R(\omega)\,m(\omega),\quad\text{that is,}\quad u(t,x)=R(t,x)\,m(t,x).
\end{equation}
Then:
\begin{enumerate}[leftmargin=2em,label=\textup{(\roman*)}]
\item every path of $m$ belongs to $\MRs_T$ and is the solution of the transformed equation with rotation field $R(\omega)$ and initial datum $u_0$;
\item every path of $u$ belongs to $X_T$, and $\norm{u}_{X_T}\le c\rho\norm{m}_{X_T}$;
\item $m$ and $u$ are continuous, $(\mathcal F_t)$-adapted $H^2$-valued processes. In particular they are progressively measurable.
\end{enumerate}
\end{proposition}

\begin{proof}
(i) holds by definition.

(ii) By (I6), $\norm{R(t)v}_{H^s}\le c\norm{R(t)}_{C^s}\norm{v}_{H^s}\le c\rho\norm{v}_{H^s}$ for $s\in\{2,4\}$. The map $t\mapsto R(t)m(t)$ is continuous with values in $H^2$, since
\[
\norm{R(t)m(t)-R(r)m(r)}_{H^2}\le c\norm{R(t)-R(r)}_{C^2}\norm{m(t)}_{H^2}+c\rho\norm{m(t)-m(r)}_{H^2},
\]
and strongly measurable in $H^4$. Hence $u\in X_T$ and $\norm{u}_{X_T}^2\le c^2\rho^2\norm{m}_{X_T}^2$.

(iii) Continuity follows from (ii), and $m(0)=u(0)=u_0$ is deterministic. Fix $t\in(0,T]$ and define $\Phi_0,\Phi\colon\mathfrak R_t\to H^2$ by
\[
\Phi_0(Q)=\mathcal M_t(Q,u_0)(t),\qquad\Phi(Q)=Q(t)\,\mathcal M_t(Q,u_0)(t).
\]
They are continuous by Lemma~\ref{lem:solmap}(i) and (I6). By Lemma~\ref{lem:solmap}(ii),
\[
m(t)=\Phi_0\bigl(R|_{[0,t]}\bigr),\qquad u(t)=\Phi\bigl(R|_{[0,t]}\bigr),
\]
which are $\mathcal F_t$-measurable by Lemma~\ref{lem:Rmeas}(i).
\end{proof}

\subsection{Well-posedness and bounds}\label{sec:wp}

As in Section~\ref{sec:notation}, the polynomials $P(\cdot)$ below do not depend on the fields $h_0,\dots,h_N$, on $T$ or on $u_0$; the fields enter only through $\rho$.

\begin{theorem}[Well-posedness of \eqref{eq:sllbar0}]\label{thm:wp0}
Let Assumption~\ref{ass} hold, let $h_0$ be as in \eqref{eq:h0}, let $R$ be the rotation flow with drift field $h_0$, normalised as above, and let $\rho$, $m$ and $u$ be as in Lemma~\ref{lem:Rmeas} and Proposition~\ref{prop:mu}.
\begin{enumerate}[leftmargin=2em,label=\textup{(\roman*)}]
\item \textup{(Existence and uniqueness.)} $u$ is a strong solution of \eqref{eq:sllbar0} on $[0,T]$, and every strong solution of \eqref{eq:sllbar0} on $[0,T]$ is indistinguishable from $u$.
\item \textup{(Deterministic bounds.)} Almost surely, the two bounds of Theorem~\ref{thm:B}\textup{(ii)} hold for all $t\in[0,T]$.
\item \textup{(Pathwise bounds in terms of $\rho$.)} Almost surely,
\begin{align}
\sup_{t\in[0,T]}\norm{u(t)}_{H^1}^2&\le P(\rho)\,(1+T)\,E_0(u_0),\label{eq:uH1}\\
\norm{u}_{X_T}^2&\le P(\rho)\,(1+T)^8\bigl(\norm{u_0}_{H^2}^2+E_0(u_0)^7\bigr).\label{eq:uXT}
\end{align}
\item \textup{(Moments.)} The moment bound of Theorem~\ref{thm:B}\textup{(iii)} holds for every $p\in[1,\infty)$.
\end{enumerate}
\end{theorem}

\begin{proof}
By (i) it suffices to prove (ii)--(iv) for $u$ of \eqref{eq:mu}, and we do so for every $\omega$, applying Section~\ref{sec:pathwise} with $\rhoR=\rho$ and $m_0=u_0$. We write $K_0=K_0(u_0)$, $E_0=E_0(u_0)$, $D=D^{R(t)}$ and $L=L_{R(t)}$, and we use $E_0\ge1$, $\norm{u_0}^2\le E_0$ and $K_0\le cE_0$ (Section~\ref{sec:apriori}).

\smallskip
\emph{Proof of} (i). \emph{Existence} follows from Propositions~\ref{prop:mu} and~\ref{prop:equiv}(i).

\emph{Uniqueness.} If $\bar u$ is a strong solution, then by Proposition~\ref{prop:equiv}(ii) and Theorem~\ref{thm:A}(i), $R^{\top}\bar u=m$ in $\MRs_T$ for almost every $\omega$; by continuity in $H^2$, $\bar u=u$ for all $t$.

\smallskip
\emph{Proof of} (ii). Let $t\in[0,T]$. Since $m(t)\in H^2$ and $R(t)\in C^4(\T^d;\SO)$, Lemma~\ref{lem:gauge}(d) gives, pointwise in $x$,
\begin{equation}\label{eq:transfer}
\abs{u}=\abs{m},\qquad\abs{\nabla u}=\abs{Dm},\qquad\abs{\Delta u}=\abs{Lm}.
\end{equation}
Hence $\norm{u(t)}=\norm{m(t)}$, $\norm{u(t)}_{L^4}=\norm{m(t)}_{L^4}$, $\norm{\Delta u(t)}=\norm{Lm(t)}$ and $\norm{\abs{u}\abs{\nabla u}}=\norm{\abs{m}\abs{Dm}}$ for every $t$. With these identities, (ii) is Proposition~\ref{prop:apriori}(a).

\smallskip
\emph{Proof of} \eqref{eq:uH1}. By \eqref{eq:transfer} and Lemma~\ref{lem:coeff}(c), $\norm{\nabla u}=\norm{Dm}\le\norm{\nabla m}+c\rho\norm{m}$. By Proposition~\ref{prop:apriori}(a),(b),
\[
\norm{u(t)}_{H^1}^2=\norm{u}^2+\norm{\nabla u}^2\le(1+2c^2\rho^2)\norm{m}^2+2\norm{\nabla m}^2\le(1+2c^2\rho^2)K_0+P(\rho)(1+T)E_0
\]
for all $t$, and the right-hand side is at most $P(\rho)(1+T)E_0$ after enlarging $P$.

\smallskip
\emph{Proof of} \eqref{eq:uXT}. By Proposition~\ref{prop:mu}(ii) and Proposition~\ref{prop:apriori}(c), $\norm{u}_{X_T}^2\le c\rho^2\bigl(c\norm{u_0}_{H^2}^2+P(\rho)(1+T)^8E_0^7\bigr)$, which is bounded as claimed after enlarging $P$.

\smallskip
\emph{Proof of} (iv). The quantities in (iv) are measurable, by continuity of $u$ in $H^2$ and, for the integral, lower semicontinuity of $\norm{\cdot}_{H^4}$ on $H^2$ and Tonelli's theorem. Let $k$ be the degree of the polynomial in \eqref{eq:uXT}. Then $P(\rho)\le C\rho^k$ because $\rho\ge1$, and by \eqref{eq:uXT},
\[
\E\Bigl[\sup_{t\le T}\norm{u(t)}_{H^2}^{p}+\Bigl(\int_0^T\norm{u}_{H^4}^2\,\dd t\Bigr)^{p/2}\Bigr]\le2\,\E\norm{u}_{X_T}^p\le C(1+T)^{4p}\bigl(\norm{u_0}_{H^2}^2+E_0^7\bigr)^{p/2}\,\E\rho^{kp/2},
\]
which is finite by Lemma~\ref{lem:Rmeas}(ii).
\end{proof}

\begin{remark}[Pathwise bounds for an arbitrary rotation field]\label{rem:pathbounds}
The proof of (ii), (iii) is pathwise. Hence, for every rotation field $Q$, $v=Q\,\mathcal M_T(Q,u_0)$ satisfies the bounds of Theorem~\ref{thm:B}(ii), \eqref{eq:uH1} and \eqref{eq:uXT} with $\rho$ replaced by $\norm{Q}_{C([0,T];C^4)}$.
\end{remark}

\begin{proof}[Proof of Theorem~\ref{thm:B}]
Take $h_0=0$ in Theorem~\ref{thm:wp0}; then \eqref{eq:sllbar0} is \eqref{eq:sllbar} and $R$ is the rotation flow. Part (i) of Theorem~\ref{thm:B} follows from Theorem~\ref{thm:wp0}(i) and Proposition~\ref{prop:mu}(i), since the normalisation changes $R$ only on a null set. Parts (ii) and (iii) are Theorem~\ref{thm:wp0}(ii) and (iv).
\end{proof}

\subsection{Global solutions}\label{sec:spderem}

\begin{corollary}[Global solution]\label{cor:global}
Let Assumption~\ref{ass} hold and let $h_0$ be as in \eqref{eq:h0}. There is a continuous $(\mathcal F_t)$-adapted $H^2$-valued process $(u(t))_{t\ge0}$ such that, for every $T>0$, its restriction to $[0,T]$ is a strong solution of \eqref{eq:sllbar0} on $[0,T]$. It is unique up to indistinguishability, and the bounds of Theorem~\ref{thm:wp0}(ii) hold almost surely for all $t\ge0$.
\end{corollary}

\begin{proof}
Let $u^{(n)}$ be the strong solution on $[0,n]$. By uniqueness, $u^{(n+1)}=u^{(n)}$ on $[0,n]$ off a null set $\mathcal O_n$. Let $\mathcal O'$ be the union of the $\mathcal O_n$ and the null sets where the bounds fail; put $u=u^{(n)}$ on $[0,n]$ off $\mathcal O'$ and $u=u_0$ on $\mathcal O'\in\mathcal F_0$. Then $u$ is continuous and adapted, its restriction to $[0,T]$ is indistinguishable from $u^{(n)}|_{[0,T]}$ for $n\ge T$, hence a strong solution, and uniqueness follows from uniqueness on each $[0,n]$. The bounds hold for all $t\ge0$ because $K_0(u_0)$ and $C_0$ do not depend on $T$.
\end{proof}

\section{Wong--Zakai approximations}\label{sec:wz}

We prove Theorems~\ref{thm:C}, \ref{thm:D} and Corollaries~\ref{cor:Lp}--\ref{cor:support}. By Theorem~\ref{thm:A}(iii), it suffices to show that the rotation field of the approximating path converges to the rotation flow in $C([0,T];C^4)$; the main step is Section~\ref{sec:schemes}.

Assumption~\ref{ass} holds throughout. We use the grid $\tau=T/n$, $t_j=j\tau$, $\Delta_jW=W(t_{j+1})-W(t_j)$, let $j(t)$ be the index with $t\in[t_{j(t)},t_{j(t)+1})$, and put
\begin{equation}\label{eq:zeta}
\zeta(t)=W(t)-W(t_{j(t)}),\qquad
\mathrm{osc}_j=\sup_{r\in[t_j,t_{j+1}]}\abs{W(r)-W(t_j)}\qquad(j=0,\dots,n-1).
\end{equation}
We write $C^s=C^s(\T^d;\R^{3\times3})$, $\mathbf H^s=H^s(\T^d;\R^{3\times3})$, and for $w\in\R^N$
\begin{equation}\label{eq:frakE}
\mathfrak E(w)(x)=\exp\Bigl(\sum_{k=1}^Nw^kA_k(x)\Bigr)\in\SO .
\end{equation}

\subsection{The rotation field of a smooth path}\label{sec:smoothpaths}

\begin{lemma}[Rotation field of a smooth path]\label{lem:detequiv}
Let $w\in C([0,T];\R^N)$ be piecewise $C^1$, and let $0=\sigma_0<\sigma_1<\dots<\sigma_M=T$ be a partition such that $w$ is continuously differentiable on each $[\sigma_{i-1},\sigma_i]$.
\begin{enumerate}[leftmargin=2em,label=\textup{(\roman*)}]
\item There is a unique continuous function $R_w\colon[0,T]\to C^4$ that is continuously differentiable on each $[\sigma_{i-1},\sigma_i]$ and satisfies
\begin{equation}\label{eq:Rw}
\partial_tR_w(t)=\sum_{k=1}^N\dot w^k(t)\,A_kR_w(t)\quad\text{on each }[\sigma_{i-1},\sigma_i],\qquad R_w(0)=I .
\end{equation}
It lies in $C([0,T];C^j(\T^d;\SO))$ for every $j$; we call it the \emph{rotation field of $w$}.
\item If $\dot w$ is equal to a constant vector $v$ on an interval $[a,b]$, then $R_w(t)=\mathfrak E((t-a)v)\,R_w(a)$ for $t\in[a,b]$.
\item Let $u_0\in H^2$. A function $u\in\MRs_T$ solves \eqref{eq:driven} if and only if $m=R_w^{\top}u$ solves the transformed equation with rotation field $R_w$ and initial datum $u_0$. Hence \eqref{eq:driven} has exactly one solution, $u=R_w\,\mathcal M_T(R_w,u_0)$.
\end{enumerate}
\end{lemma}

\begin{proof}
(i) For $j\ge4$, \eqref{eq:Rw} is on each piece a linear ODE in $C^j$ with continuous bounded coefficient $X(t)=\sum_k\dot w^k(t)A_k$; solving piece by piece gives $R_w$, independent of $j$ by uniqueness in $C^4$. Pointwise in $x$, $\partial_t(R_w^{\top}R_w)=R_w^{\top}(X^{\top}+X)R_w=0$ because $X(t,x)$ is skew-symmetric. Hence $R_w^{\top}R_w=I$, and $\det R_w=1$ by continuity.

(ii) $t\mapsto\mathfrak E((t-a)v)R_w(a)$ satisfies \eqref{eq:Rw} on $[a,b]$; use uniqueness.

(iii) Since $R_w$ is piecewise $C^1$ in $C^4$, for $m\in\MRs_T$ we have $u=R_wm\in\MRs_T$ and $\partial_tu=(\partial_tR_w)m+R_w\partial_tm$ a.e.; similarly for $R_w^{\top}$. By \eqref{eq:Rw} and Lemma~\ref{lem:gauge}(d), for almost every $t$,
\[
\partial_tu-F(u)-\sum_k(u\times h_k)\,\dot w^k=R_w\bigl(\partial_tm-F_{R_w}(m)\bigr),
\]
since $(\partial_tR_w)m=XR_wm=\sum_k\dot w^kA_ku=\sum_k\dot w^k\,u\times h_k$. As $R_w(t)$ is invertible and $u(0)=m(0)$, the claim follows, with Theorem~\ref{thm:A}(i) for the last statement.
\end{proof}

For the piecewise-linear interpolation $W_n$ of \eqref{eq:Wn} we write $R_n=R_{W_n}$. Since $\dot W_n=\Delta_jW/\tau$ on $(t_j,t_{j+1})$, Lemma~\ref{lem:detequiv}(ii) gives
\begin{equation}\label{eq:Rn}
R_n(t)=\mathfrak E\Bigl(\frac{t-t_j}{\tau}\,\Delta_jW\Bigr)R_n(t_j)\quad\text{for }t\in[t_j,t_{j+1}],\qquad R_n(t_{j+1})=\mathfrak E(\Delta_jW)\,R_n(t_j).
\end{equation}
At the grid points this is the simplest exponential scheme for \eqref{eq:R}, without L\'evy areas (compare \cite{CG95}). By Lemma~\ref{lem:detequiv}(iii), $u_n=R_n\,\mathcal M_T(R_n,u_0)$.

\subsection{Three tools}\label{sec:tools}

\subsubsection*{Exponentials of matrix fields}
Let $s\ge0$ and $\chi=2^s$. By the Leibniz rule, $\norm{QQ'}_{C^s}\le\chi\norm{Q}_{C^s}\norm{Q'}_{C^s}$, and $\norm{I}_{C^s}=1$; the series $e^X$ converges absolutely in $C^s$, with $(e^X)(x)=e^{X(x)}$.

\begin{lemma}\label{lem:exp}
Let $X,Y,A\in C^s$ and $\lambda=\max\{\norm{X}_{C^s},\norm{Y}_{C^s}\}$. All norms below are norms in $C^s$.
\begin{enumerate}[leftmargin=2em,label=\textup{(\alph*)}]
\item $\norm{e^X}\le e^{\chi\norm{X}}$ and $\norm{e^X-e^Y}\le e^{\chi\lambda}\norm{X-Y}$. In particular $\norm{e^X-I}\le e^{\chi\norm{X}}\norm{X}$.
\item The map $\sigma\mapsto g(\sigma)=e^{X+\sigma A}$ from $\R$ to $C^s$ is infinitely differentiable, and
\[
\norm{g'(0)-Ae^X}\le2\chi\norm{A}\norm{X}e^{\chi\norm{X}},\qquad\norm{g''(0)-A^2e^X}\le2\chi^2\norm{A}^2\norm{X}e^{\chi\norm{X}}.
\]
\item $\norm{e^X-I-X-\tfrac12X^2}\le\chi^2\norm{X}^3e^{\chi\norm{X}}$ and $\norm{e^X-I-X}\le\chi\norm{X}^2e^{\chi\norm{X}}$.
\end{enumerate}
\end{lemma}

\begin{proof}
Since $\chi\ge1$, a product of $m$ factors $Q_1,\dots,Q_m$ satisfies
\[
\norm{Q_1\cdots Q_m}\le\chi^{m-1}\norm{Q_1}\cdots\norm{Q_m}.
\]

(a) $\norm{e^X}\le1+\sum_{m\ge1}\chi^{m-1}\norm{X}^m/m!\le e^{\chi\norm{X}}$. Since $X^m-Y^m=\sum_{i=0}^{m-1}X^i(X-Y)Y^{m-1-i}$, we have $\norm{X^m-Y^m}\le m\chi^{m-1}\lambda^{m-1}\norm{X-Y}$, and summation gives $\norm{e^X-e^Y}\le\sum_{m\ge1}(\chi\lambda)^{m-1}\norm{X-Y}/(m-1)!=e^{\chi\lambda}\norm{X-Y}$.

(b) Termwise differentiation of the series is justified because, for $\abs{\sigma}\le1$, the $i$-th derivative of $(X+\sigma A)^m$ is bounded in norm by $m^i\chi^{m-1}(\norm{X}+\norm{A})^m$, which is summable against $1/m!$. Differentiating $(X+\sigma A)^m$ once at $\sigma=0$ gives the sum of the $m$ words with one letter $A$ and $m-1$ letters $X$. Since $Ae^X=\sum_{m\ge1}m\,AX^{m-1}/m!$,
\[
g'(0)-Ae^X=\sum_{m\ge2}\frac1{m!}\sum_{i=1}^{m-1}\bigl(X^iAX^{m-1-i}-AX^iX^{m-1-i}\bigr).
\]
Each bracket has norm at most $2\chi^{m-1}\norm{A}\norm{X}^{m-1}$, and $(m-1)/m!\le1/(m-1)!$, so $\norm{g'(0)-Ae^X}\le2\norm{A}(e^{\chi\norm{X}}-1)\le2\chi\norm{A}\norm{X}e^{\chi\norm{X}}$. Differentiating twice at $\sigma=0$ gives twice the sum of the $m(m-1)/2$ words with two letters $A$ and $m-2$ letters $X$, and $A^2e^X=\sum_{m\ge2}m(m-1)A^2X^{m-2}/m!$. Hence
\[
g''(0)-A^2e^X=\sum_{m\ge3}\frac2{m!}\sum_{\text{words}}\bigl(\text{word}-A^2X^{m-2}\bigr),
\]
since for $m=2$ the only word is $A^2$. Each bracket has norm at most $2\chi^{m-1}\norm{A}^2\norm{X}^{m-2}$, so
$\norm{g''(0)-A^2e^X}\le2\chi\norm{A}^2\sum_{m\ge3}(\chi\norm{X})^{m-2}/(m-2)!\le2\chi^2\norm{A}^2\norm{X}e^{\chi\norm{X}}$.

(c) $\norm{\sum_{m\ge3}X^m/m!}\le\chi^{-1}\sum_{m\ge3}(\chi\norm{X})^m/m!\le\chi^2\norm{X}^3e^{\chi\norm{X}}$, and similarly for the second bound.
\end{proof}

We apply this with the constant
\[
\bar a_s=\max_{0\le k\le N}\norm{A_k}_{C^s},
\]
where $A_0=A(h_0)$ for a field $h_0$ fixed below. Since $\norm{\sum_kw^kA_k}_{C^s}\le\sqrt N\,\bar a_s\abs{w}$, Lemma~\ref{lem:exp} with $X=\sum_lw^lA_l$ and $A=A_k$ gives, for $w,w'\in\R^N$ and $k=1,\dots,N$,
\begin{equation}\label{eq:Ebounds}
\begin{gathered}
\norm{\mathfrak E(w)}_{C^s}\le e^{C_1\abs{w}},\qquad\norm{\mathfrak E(w)-\mathfrak E(w')}_{C^s}\le C_1e^{C_1(\abs{w}+\abs{w'})}\abs{w-w'},\\
\norm{\partial_{w^k}\mathfrak E(w)-A_k\mathfrak E(w)}_{C^s}+\norm{\partial_{w^k}^2\mathfrak E(w)-A_k^2\mathfrak E(w)}_{C^s}\le C_1\abs{w}e^{C_1\abs{w}},
\end{gathered}
\end{equation}
with $C_1=C_1(s,N,\bar a_s)$. Here $\partial_{w^k}\mathfrak E$ is the derivative of $w\mapsto\mathfrak E(w)\in C^s$.

\subsubsection*{Oscillation of Brownian motion}

\begin{lemma}\label{lem:osc}
\begin{enumerate}[leftmargin=2em,label=\textup{(\roman*)}]
\item Let $t_0\ge0$ and $\tau\in(0,T]$, and let $\mathrm{osc}=\sup_{r\in[0,\tau]}\abs{W(t_0+r)-W(t_0)}$. Then $\mathrm{osc}$ is independent of $\mathcal F_{t_0}$, and for every $q\ge0$ and $\lambda\ge0$ there is $C=C(q,\lambda,N,T)$ such that $\E[\mathrm{osc}^q\,e^{\lambda\,\mathrm{osc}}]\le C\,\tau^{q/2}$.
\item Let $\mathrm{osc}_j$ be as in \eqref{eq:zeta} and $\omega_n=\max_{j<n}\mathrm{osc}_j$. For every $q\ge1$ and $\lambda\ge0$ there is $C=C(q,\lambda,N,T)$, independent of $n$, such that $\E\omega_n^q\le C\bigl(\tau\log(1+n)\bigr)^{q/2}$ and $\E e^{\lambda\omega_n}\le C$.
\end{enumerate}
\end{lemma}

\begin{proof}
Independence holds because $(W(t_0+r)-W(t_0))_{r\ge0}$ is independent of $\mathcal F_{t_0}$. By Brownian scaling, $\mathrm{osc}$ has the law of $\tau^{1/2}\mathrm{osc}_1$, where $\mathrm{osc}_1=\sup_{r\le1}\abs{B(r)}$ for a standard $N$-dimensional Brownian motion $B$. Hence $\E[\mathrm{osc}^qe^{\lambda\mathrm{osc}}]\le\tau^{q/2}\E[\mathrm{osc}_1^qe^{\lambda T^{1/2}\mathrm{osc}_1}]$. By the reflection principle, for each component $P(\sup_{r\le1}\abs{B^k(r)}>a)\le4P(B^k(1)>a)\le2e^{-a^2/2}$; since $\mathrm{osc}_1\le\sum_k\sup_{r\le1}\abs{B^k(r)}$, we get $P(\mathrm{osc}_1>a)\le2Ne^{-a^2/(2N^2)}$. This Gaussian tail makes the last expectation finite.

(ii) Since $\omega_n\le2\sup_{t\le T}\abs{W(t)}$, (i) with $t_0=0$ and $\tau=T$ gives $\E e^{\lambda\omega_n}\le C$. By scaling and the tail bound in (i), $\P(\mathrm{osc}_j>a)\le2Ne^{-a^2/(2N^2\tau)}$, so $\P(\omega_n>a)\le2Nn\,e^{-a^2/(2N^2\tau)}$. Let $a_0=2N(\tau\log(1+n))^{1/2}$. For $a\ge a_0$, $e^{-a^2/(2N^2\tau)}\le e^{-a_0^2/(4N^2\tau)}e^{-a^2/(4N^2\tau)}=(1+n)^{-1}e^{-a^2/(4N^2\tau)}$. Hence
\[
\E\omega_n^q=\int_0^\infty qa^{q-1}\P(\omega_n>a)\,\dd a\le a_0^q+2N\int_0^\infty qa^{q-1}e^{-a^2/(4N^2\tau)}\,\dd a\le a_0^q+C\tau^{q/2}\le C\bigl(\tau\log(1+n)\bigr)^{q/2},
\]
since $\log(1+n)\ge\log2$.
\end{proof}

\subsubsection*{Perturbed linear equations}

\begin{lemma}\label{lem:perturbed}
Let $\mathfrak H$ be a separable Hilbert space, and let $\mathcal B,\mathcal A_1,\dots,\mathcal A_N$ be bounded linear operators on $\mathfrak H$ with norms at most $M$. Let $0<r_1<\dots<r_n\le T$ be deterministic times. Let $\mathcal D$ be an $(\mathcal F_t)$-adapted $\mathfrak H$-valued process on $[0,T]$ whose paths are right-continuous with left limits and continuous outside $\{r_1,\dots,r_n\}$, and suppose that, almost surely, for all $t\in[0,T]$,
\begin{equation}\label{eq:perturbed}
\mathcal D(t)=d_0+\int_0^t\bigl(\mathcal B\mathcal D+a\bigr)\,\dd r+\sum_{k=1}^N\int_0^t\bigl(\mathcal A_k\mathcal D+b_k\bigr)\,\dd W^k+\sum_{i:\,r_i\le t}J_i ,
\end{equation}
where $d_0\in\mathfrak H$, the processes $a,b_1,\dots,b_N$ are progressively measurable with $\int_0^T(\norm{a}_{\mathfrak H}+\sum_k\norm{b_k}_{\mathfrak H}^2)\,\dd r<\infty$ almost surely, and $J_i$ is an $\mathcal F_{r_i}$-measurable $\mathfrak H$-valued random variable. Then for every $p\ge2$ there is $C=C(p,T,N,M)$, independent of $n$ and of the times $r_i$, such that
\[
\E\sup_{t\le T}\norm{\mathcal D(t)}_{\mathfrak H}^p\le C\Bigl(\norm{d_0}_{\mathfrak H}^p+\E\Bigl(\int_0^T\norm{a}_{\mathfrak H}\,\dd r\Bigr)^p+\sum_{k=1}^N\E\Bigl(\int_0^T\norm{b_k}_{\mathfrak H}^2\,\dd r\Bigr)^{p/2}+\E\Bigl(\sum_{i=1}^n\norm{J_i}_{\mathfrak H}\Bigr)^p\Bigr).
\]
\end{lemma}

\begin{proof}
Let $\mathcal T<\infty$ be the bracket on the right and $\norm{\cdot}=\norm{\cdot}_{\mathfrak H}$. For $\ell>0$ let $\sigma_\ell=\inf\{t:\norm{\mathcal D(t)}\ge\ell\}\wedge T$, a stopping time since the paths are right-continuous and the filtration satisfies the usual conditions, and put $g(t)=\E\sup_{s\le t\wedge\sigma_\ell}\norm{\mathcal D(s)}^p$. Since $\norm{\mathcal D(s)}<\ell$ for $s<\sigma_\ell$ and the integrals in \eqref{eq:perturbed} are continuous in $t$, the only jumps of $\mathcal D$ are the $J_i$; hence $\sup_{s\le\sigma_\ell}\norm{\mathcal D(s)}\le\max\{\ell,\norm{d_0}\}+\sum_i\norm{J_i}$, and $g$ is finite. For $r\le t\wedge\sigma_\ell$ we have $\norm{\mathcal D(r)}\le\sup_{u\le r\wedge\sigma_\ell}\norm{\mathcal D(u)}$. Therefore, by \eqref{eq:perturbed}, Hölder's inequality and the Burkholder--Davis--Gundy inequality \textup{(S1)} applied to the integrands $(\mathcal A_k\mathcal D+b_k)\mathbf 1_{[0,\sigma_\ell]}$,
\[
g(t)\le C\mathcal T+C\Bigl(M^pt^{p-1}+M^pt^{p/2-1}\Bigr)\int_0^tg(r)\,\dd r ,
\]
with $C$ depending only on $p$ and $N$. Gronwall's lemma gives $g(T)\le C(p,T,N,M)\mathcal T$. The paths of $\mathcal D$ are bounded, so $\sigma_\ell=T$ for $\ell$ large, and the claim follows by monotone convergence as $\ell\to\infty$.
\end{proof}

\subsection{Exponential schemes for the rotation flow}\label{sec:schemes}

\subsubsection*{Setting}
Let $h_0\in C^\infty(\T^d;\R^3)$, $A_0=A(h_0)$, and let $R$ be the rotation flow with drift field $h_0$ of Lemma~\ref{lem:flow}, normalised as in Section~\ref{sec:adapted}. Fix an integer $s>d/2$; point evaluations are bounded on $\mathbf H^s$ and, by \textup{(M1)},
\begin{equation}\label{eq:mult}
\norm{QZ}_{\mathbf H^s}\le \bar c_s\norm{Q}_{C^s}\norm{Z}_{\mathbf H^s}\qquad(Q\in C^s,\ Z\in\mathbf H^s).
\end{equation}
By Lemma~\ref{lem:flow}(iv), $R$ satisfies, as an identity in $\mathbf H^s$,
\begin{equation}\label{eq:RHs}
R(t)=I+\int_0^t\mathcal BR\,\dd r+\sum_{k=1}^N\int_0^tA_kR\,\dd W^k,\qquad\mathcal B=A_0+\tfrac12\sum_{k=1}^NA_k^2 ,
\end{equation}
where $\mathcal B$ and $A_k$ act by left multiplication. For every $n\in\N$ let a deterministic matrix field $G_\tau\in C^\infty(\T^d;\R^{3\times3})$ be given such that, for a constant $K$ independent of $n$,
\begin{equation}\label{eq:G1}
\norm{G_\tau-e^{\tau A_0}}_{C^s}\le K\,\tau^{3/2}.
\end{equation}
The \emph{exponential scheme} is
\begin{equation}\label{eq:scheme}
Z_0=I,\qquad Z_{j+1}=G_\tau\,\mathfrak E(\Delta_jW)\,Z_j\qquad(j=0,\dots,n-1).
\end{equation}
By induction, $Z_j$ is an $\mathcal F_{t_j}$-measurable $\mathbf H^s$-valued random variable. Its \emph{adapted interpolation} is
\begin{equation}\label{eq:Shat}
\widehat S(t)=e^{(t-t_j)A_0}\,\mathfrak E\bigl(W(t)-W(t_j)\bigr)\,Z_j\quad\text{for }t\in[t_j,t_{j+1}),\ j=0,\dots,n-1,\qquad\widehat S(T)=Z_n .
\end{equation}
It is adapted, right-continuous, continuous off the grid, and $\widehat S(t_j)=Z_j$. We use $h_0=0$, $G_\tau=I$ (then $Z_j=R_n(t_j)$ by \eqref{eq:Rn}) and the scheme with loops of Section~\ref{sec:proofD}.

\begin{lemma}[It\^o differential of the interpolation]\label{lem:Shat}
For $r\in[0,T]$ and $w\in\R^N$ put
\begin{align*}
\beta_k(r,w)&=e^{rA_0}\bigl(\partial_{w^k}\mathfrak E(w)-A_k\mathfrak E(w)\bigr)+\bigl(e^{rA_0}A_k-A_ke^{rA_0}\bigr)\mathfrak E(w),\\
\gamma_k(r,w)&=\tfrac12e^{rA_0}\bigl(\partial_{w^k}^2\mathfrak E(w)-A_k^2\mathfrak E(w)\bigr)+\tfrac12\bigl(e^{rA_0}A_k^2-A_k^2e^{rA_0}\bigr)\mathfrak E(w).
\end{align*}
Then there is $C_2=C_2(s,N,\bar a_s,T)$ such that
\begin{equation}\label{eq:betagamma}
\norm{\beta_k(r,w)}_{C^s}+\norm{\gamma_k(r,w)}_{C^s}\le C_2\bigl(r+\abs{w}\bigr)e^{C_1\abs{w}} ,
\end{equation}
and, almost surely, for all $t\in[0,T]$,
\begin{equation}\label{eq:Shateq}
\widehat S(t)=I+\int_0^t\bigl(\mathcal B\widehat S+a\bigr)\,\dd r+\sum_{k=1}^N\int_0^t\bigl(A_k\widehat S+b_k\bigr)\,\dd W^k+\sum_{i:\,t_i\le t,\ i\ge1}J_i
\end{equation}
in $\mathbf H^s$, where, for $r\in[0,T)$ and $i=1,\dots,n$,
\begin{gather*}
a(r)=\sum_{k=1}^N\gamma_k\bigl(r-t_{j(r)},\zeta(r)\bigr)Z_{j(r)},\qquad b_k(r)=\beta_k\bigl(r-t_{j(r)},\zeta(r)\bigr)Z_{j(r)},\\
J_i=\bigl(G_\tau-e^{\tau A_0}\bigr)\mathfrak E(\Delta_{i-1}W)\,Z_{i-1}.
\end{gather*}
\end{lemma}

\begin{proof}
\emph{The bound.} By Lemma~\ref{lem:exp}(a), $\norm{e^{rA_0}}_{C^s}\le e^{\chi T\bar a_s}$ and $\norm{e^{rA_0}-I}_{C^s}\le e^{\chi T\bar a_s}\bar a_sr$ for $r\le T$, so $\norm{e^{rA_0}B-Be^{rA_0}}_{C^s}=\norm{(e^{rA_0}-I)B-B(e^{rA_0}-I)}_{C^s}\le2\chi e^{\chi T\bar a_s}\bar a_s\norm{B}_{C^s}\,r$ for $B\in C^s$. Together with \eqref{eq:Ebounds}, this gives \eqref{eq:betagamma}.

\emph{One step.} Put $\Phi(r,w)=e^{rA_0}\mathfrak E(w)$ and $\widehat S_j(t)=\Phi(t-t_j,W(t)-W(t_j))Z_j$ for $t\in[t_j,t_{j+1}]$; so $\widehat S_j=\widehat S$ on $[t_j,t_{j+1})$ and $\widehat S_j(t_{j+1})=e^{\tau A_0}\mathfrak E(\Delta_jW)Z_j$. We have $\partial_r\Phi=A_0\Phi$, and by the definitions of $\beta_k,\gamma_k$,
\begin{equation}\label{eq:Phider}
\partial_{w^k}\Phi=A_k\Phi+\beta_k,\qquad\tfrac12\partial_{w^k}^2\Phi=\tfrac12A_k^2\Phi+\gamma_k .
\end{equation}
Consider the $\mathbf H^s$-valued continuous adapted process on $[t_j,t_{j+1}]$
\begin{align*}
V(t)=Z_j&+\int_{t_j}^t\Bigl(\partial_r\Phi+\tfrac12\sum_k\partial_{w^k}^2\Phi\Bigr)\bigl(r-t_j,W(r)-W(t_j)\bigr)Z_j\,\dd r\\
&+\sum_k\int_{t_j}^t\partial_{w^k}\Phi\bigl(r-t_j,W(r)-W(t_j)\bigr)Z_j\,\dd W^k .
\end{align*}
The integrands are continuous and adapted in $\mathbf H^s$ by \eqref{eq:mult}. For fixed $x$, the classical It\^o formula \cite[Section~3.3]{KS91} applied to the smooth function $(r,w,z)\mapsto\Phi(r,w)(x)z$ and the semimartingale $(t-t_j,W(t)-W(t_j),Z_j(x))$, together with \textup{(S2)} for evaluation at $x$, gives $\widehat S_j(t)(x)=V(t)(x)$ for all $t$, almost surely. Both sides are continuous in $(t,x)$ by \textup{(M2)}; taking a countable dense set of $x$ gives $\widehat S_j=V$ almost surely. By \eqref{eq:Phider} and $\Phi(r-t_j,W(r)-W(t_j))Z_j=\widehat S(r)$ for $r\in[t_j,t_{j+1})$, this reads
\[
\widehat S_j(t)=Z_j+\int_{t_j}^t\bigl(\mathcal B\widehat S+a\bigr)\,\dd r+\sum_k\int_{t_j}^t\bigl(A_k\widehat S+b_k\bigr)\,\dd W^k,\qquad t\in[t_j,t_{j+1}].
\]

\emph{Summation.} By \eqref{eq:scheme}, $Z_{j+1}=\widehat S_j(t_{j+1})+J_{j+1}$. Adding the identities for consecutive steps gives \eqref{eq:Shateq}.
\end{proof}

\begin{proposition}[Convergence of exponential schemes]\label{prop:scheme}
In the setting above, for every $p\ge1$ there is a constant $C$, independent of $n$, such that for all $n\in\N$:
\begin{enumerate}[leftmargin=2em,label=\textup{(\roman*)}]
\item $\E\sup_{t\le T}\norm{\widehat S(t)}_{\mathbf H^s}^p\le C$; in particular $\E\max_{j\le n}\norm{Z_j}_{\mathbf H^s}^p\le C$;
\item $\E\sup_{t\le T}\norm{R(t)-\widehat S(t)}_{\mathbf H^s}^p\le C\,\tau^{p/2}$; in particular $\E\max_{j\le n}\norm{R(t_j)-Z_j}_{\mathbf H^s}^p\le C\,\tau^{p/2}$.
\end{enumerate}
Let moreover $\mathbf R$ be an $\mathbf H^s$-valued process on $[0,T]$ with continuous paths, $\mathbf R(T)=Z_n$ and $\mathbf R(t)=\mathfrak G_j(t)Z_j$ for $t\in[t_j,t_{j+1})$, where $\mathfrak G_j(t)$ are random matrix fields such that
\[
\Delta_j^{\mathrm{in}}:=\sup_{t\in[t_j,t_{j+1})}\norm{\mathfrak G_j(t)-e^{(t-t_j)A_0}\mathfrak E(W(t)-W(t_j))}_{C^s}\le K'\bigl(\tau^{1/2}+\mathrm{osc}_j\bigr)e^{K'\mathrm{osc}_j}
\]
for a constant $K'$ independent of $n$ and $j$, with $\mathrm{osc}_j$ as in \eqref{eq:zeta}. Then:
\begin{enumerate}[leftmargin=2em,label=\textup{(\roman*)},start=3]
\item there is $C$, independent of $n$, with $\E\sup_{t\le T}\norm{\mathbf R(t)-R(t)}_{\mathbf H^s}^p\le C\,\bigl(\tau\log(1+n)\bigr)^{p/2}$.
\end{enumerate}
\end{proposition}

\emph{Idea.} By Lemma~\ref{lem:Shat}, $\widehat S$ solves \eqref{eq:R0} up to perturbations $a$, $b_k$ of size $\tau^{1/2}$ (by independence of $W(r)-W(t_j)$ and $Z_j$) and jumps $J_i$ of size $\tau^{3/2}$. Lemma~\ref{lem:perturbed}, whose constant does not depend on $n$, then gives (i) for $\mathcal D=\widehat S$ and (ii) for $\mathcal D=R-\widehat S$. The logarithm in (iii) comes only from the maximum over $n$ steps (Lemma~\ref{lem:osc}(ii)).

\begin{proof}
Let $p\ge2$. Let $M=M(s,N,\bar a_s)$ bound the operator norms on $\mathbf H^s$ of left multiplication by $\mathcal B,A_1,\dots,A_N$. Constants $C$ depend on $p,s,N,\bar a_s,K,T$, not on $n$.

\emph{Step 1: the perturbation terms.} Let $\Sigma_n=\E\sup_{t\le T}\norm{\widehat S(t)}_{\mathbf H^s}^p$, so that $\E\norm{Z_j}_{\mathbf H^s}^p\le\Sigma_n$ for all $j$. Let $r\in[t_j,t_{j+1})$. The random variable $\zeta(r)=W(r)-W(t_j)$ is independent of $\mathcal F_{t_j}$, and $Z_j$ is $\mathcal F_{t_j}$-measurable. By \eqref{eq:mult}, \eqref{eq:betagamma}, the bound $\abs{\zeta(r)}\le\mathrm{osc}_j$ and Lemma~\ref{lem:osc}(i),
\[
\E\norm{a(r)}_{\mathbf H^s}^p+\sum_k\E\norm{b_k(r)}_{\mathbf H^s}^p\le C\,\E\Bigl[\bigl(\tau+\mathrm{osc}_j\bigr)^pe^{pC_1\mathrm{osc}_j}\Bigr]\,\E\norm{Z_j}_{\mathbf H^s}^p\le C\,\tau^{p/2}\,\Sigma_n ,
\]
where we used $\tau^p\le T^{p/2}\tau^{p/2}$. Hence, by Hölder's inequality,
\begin{align*}
&\E\Bigl(\int_0^T\norm{a}_{\mathbf H^s}\,\dd r\Bigr)^p+\sum_k\E\Bigl(\int_0^T\norm{b_k}_{\mathbf H^s}^2\,\dd r\Bigr)^{p/2}\\
&\qquad\le T^{p-1}\int_0^T\E\norm{a}_{\mathbf H^s}^p\,\dd r+T^{p/2-1}\sum_k\int_0^T\E\norm{b_k}_{\mathbf H^s}^p\,\dd r\le C\,\tau^{p/2}\,\Sigma_n .
\end{align*}
Similarly, by \eqref{eq:G1}, \eqref{eq:mult}, \eqref{eq:Ebounds}, independence of $\Delta_{i-1}W$ and $Z_{i-1}$, and Lemma~\ref{lem:osc}(i),
$\E\norm{J_i}_{\mathbf H^s}^p\le C\,\tau^{3p/2}\,\E e^{pC_1\abs{\Delta_{i-1}W}}\,\Sigma_n\le C\tau^{3p/2}\Sigma_n$, so that
\[
\E\Bigl(\sum_{i=1}^n\norm{J_i}_{\mathbf H^s}\Bigr)^p\le n^{p-1}\sum_{i=1}^n\E\norm{J_i}_{\mathbf H^s}^p\le C\,n^p\tau^{3p/2}\,\Sigma_n=C\,T^p\,\tau^{p/2}\,\Sigma_n .
\]

\emph{Step 2: proof of} (i). $\Sigma_n<\infty$ for each $n$, since $\norm{Z_{j+1}}_{\mathbf H^s}\le \bar c_s\norm{G_\tau}_{C^s}e^{C_1\abs{\Delta_jW}}\norm{Z_j}_{\mathbf H^s}$ and $\sup_t\norm{\widehat S(t)}_{\mathbf H^s}\le C\sum_{j\le n}e^{C_1\mathrm{osc}_j}\norm{Z_j}_{\mathbf H^s}$, and the increments have exponential moments. Apply Lemma~\ref{lem:perturbed} to $\mathcal D=\widehat S$, with $d_0=I$ and the terms of \eqref{eq:Shateq}. By Step~1,
\[
\Sigma_n\le C_3\bigl(\norm{I}_{\mathbf H^s}^p+\tau^{p/2}\Sigma_n\bigr)
\]
with $C_3$ independent of $n$, so $\Sigma_n\le2C_3\norm{I}_{\mathbf H^s}^p$ once $C_3\tau^{p/2}\le\frac12$, and $\sup_n\Sigma_n<\infty$.

\emph{Step 3: proof of} (ii). By \eqref{eq:RHs} and \eqref{eq:Shateq}, $\mathcal D=R-\widehat S$ satisfies \eqref{eq:perturbed} with $d_0=0$, $a$ replaced by $-a$, $b_k$ by $-b_k$, and $J_i$ by $-J_i$. Lemma~\ref{lem:perturbed}, Step~1 and (i) give $\E\sup_t\norm{R(t)-\widehat S(t)}_{\mathbf H^s}^p\le C\tau^{p/2}\sup_n\Sigma_n$.

\emph{Step 4: proof of} (iii). For $t\in[t_j,t_{j+1})$, $\mathbf R(t)-\widehat S(t)=(\mathfrak G_j(t)-e^{(t-t_j)A_0}\mathfrak E(W(t)-W(t_j)))Z_j$, so by \eqref{eq:mult}, $\norm{\mathbf R(t)-\widehat S(t)}_{\mathbf H^s}\le \bar c_s\Delta_j^{\mathrm{in}}\norm{Z_j}_{\mathbf H^s}\le \bar c_sK'(\tau^{1/2}+\omega_n)e^{K'\omega_n}\max_{i\le n}\norm{Z_i}_{\mathbf H^s}$; and $\mathbf R(T)=\widehat S(T)$. By H\"older's inequality, Lemma~\ref{lem:osc}(ii) and (i) with $3p$ in place of $p$,
\[
\E\sup_{t\le T}\norm{\mathbf R(t)-\widehat S(t)}_{\mathbf H^s}^p\le C\bigl(\E(\tau^{1/2}+\omega_n)^{3p}\bigr)^{\frac13}\bigl(\E e^{3pK'\omega_n}\bigr)^{\frac13}\bigl(\E\max_i\norm{Z_i}_{\mathbf H^s}^{3p}\bigr)^{\frac13}\le C\bigl(\tau\log(1+n)\bigr)^{p/2}.
\]
Together with (ii) this gives (iii).
\end{proof}

\begin{remark}\label{rem:scheme}
The uniform bound (i) is essential: operator-norm estimates of the products $G_\tau\mathfrak E(\Delta_jW)$ grow like $\exp(C\sum_j\abs{\Delta_jW})\approx\exp(C\sqrt n)$.
\end{remark}

\subsection{Piecewise-linear approximation: proofs of Theorem~\ref{thm:C} and Corollaries~\ref{cor:Lp}--\ref{cor:support}}\label{sec:proofC}

\begin{proposition}\label{prop:Rn}
Let $R$ be the rotation flow, normalised as in Section~\ref{sec:adapted}, and $R_n=R_{W_n}$. For every integer $\ell\ge0$ and every $p\ge1$ there is $C$ such that
\[
\E\norm{R_n-R}_{C([0,T];C^\ell)}^p\le C\Bigl(\frac{\log(1+n)}{n}\Bigr)^{p/2}\qquad\text{for all }n\in\N .
\]
\end{proposition}

\begin{proof}
Choose an integer $s>\ell+d/2$, so that $\mathbf H^s\hookrightarrow C^\ell$ by \textup{(M2)}. Apply Proposition~\ref{prop:scheme} with $h_0=0$ and $G_\tau=I$, for which \eqref{eq:G1} holds with $K=0$. By \eqref{eq:Rn}, $Z_j=R_n(t_j)$, and $R_n(t)=\mathfrak G_j(t)Z_j$ for $t\in[t_j,t_{j+1})$ with $\mathfrak G_j(t)=\mathfrak E((t-t_j)\Delta_jW/\tau)$. Since $\abs{(t-t_j)\Delta_jW/\tau}\le\mathrm{osc}_j$ and $\abs{W(t)-W(t_j)}\le\mathrm{osc}_j$, \eqref{eq:Ebounds} gives
\[
\Delta_j^{\mathrm{in}}=\sup_{t\in[t_j,t_{j+1})}\norm{\mathfrak E\bigl(\tfrac{t-t_j}{\tau}\Delta_jW\bigr)-\mathfrak E\bigl(W(t)-W(t_j)\bigr)}_{C^s}\le2C_1\,\mathrm{osc}_j\,e^{2C_1\mathrm{osc}_j}.
\]
Proposition~\ref{prop:scheme}(iii) with $\mathbf R=R_n$ and $K'=2C_1$ gives $\E\sup_t\norm{R_n(t)-R(t)}_{\mathbf H^s}^p\le C(\tau\log(1+n))^{p/2}$. The claim follows from $\mathbf H^s\hookrightarrow C^\ell$ and $\tau=T/n$.
\end{proof}

\begin{proof}[Proof of Theorem~\ref{thm:C}]
By Theorem~\ref{thm:B} we may take $u=R\,\mathcal M_T(R,u_0)$ with $R$ normalised; $u_n=R_n\,\mathcal M_T(R_n,u_0)$ is an $X_T$-valued random variable, since $R_n$ is a continuous function of finitely many increments of $W$ and $\mathcal M_T$ is continuous. Fix $\varepsilon\in(0,\tfrac12)$ and choose $p>2/\varepsilon$. By Proposition~\ref{prop:Rn} with $\ell=4$ and Chebyshev's inequality,
\[
\P\Bigl(\norm{R_n-R}_{C([0,T];C^4)}>n^{-(\frac12-\varepsilon)}\Bigr)\le C\bigl(\log(1+n)\bigr)^{p/2}\,n^{-p\varepsilon},
\]
which is summable since $p\varepsilon>2$. By Borel--Cantelli there is an a.s.\ finite $n_0$ with $\norm{R_n-R}_{C([0,T];C^4)}\le n^{-(\frac12-\varepsilon)}$ for all $n\ge n_0$. In particular
\[
\bar\rho=\sup_{n\in\N}\norm{R_n}_{C([0,T];C^4)}\vee\norm{R}_{C([0,T];C^4)}
\]
is almost surely finite. Theorem~\ref{thm:A}(iii), applied with $R^1=R_n$, $R^2=R$ and $m_0^1=m_0^2=u_0$, gives
\[
\norm{u_n-u}_{X_T}\le\Psi\bigl(\bar\rho,T,\norm{u_0}_{H^2}\bigr)\,\norm{R_n-R}_{C([0,T];C^4)}\le\Psi\bigl(\bar\rho,T,\norm{u_0}_{H^2}\bigr)\,n^{-(\frac12-\varepsilon)}\qquad(n\ge n_0).
\]
Hence $\Xi_\varepsilon=\sup_nn^{\frac12-\varepsilon}\norm{u_n-u}_{X_T}$, a random variable as a countable supremum, is almost surely finite: it is at most $\Psi(\bar\rho,T,\norm{u_0}_{H^2})$ plus finitely many finite terms with $n<n_0$.
\end{proof}

\begin{proof}[Proof of Corollary~\ref{cor:Lp}]
Use the normalised $R$ (this changes $\Omega_{n,r}$ by null sets), $u$, $u_n$ as above, $\rho=\norm{R}_{C([0,T];C^4)}$ and $\rho_n=\norm{R_n}_{C([0,T];C^4)}$.

\emph{Uniform moments.} Since $\rho_n\le\rho+\norm{R_n-R}_{C([0,T];C^4)}$, Lemma~\ref{lem:flow}(iii) and Proposition~\ref{prop:Rn} with $\ell=4$ give
\begin{equation}\label{eq:rhonmom}
\sup_{n\in\N}\E\rho_n^q\le2^{q-1}\Bigl(\E\rho^q+\sup_{n\in\N}\E\norm{R_n-R}_{C([0,T];C^4)}^q\Bigr)<\infty\qquad\text{for every }q\ge1 .
\end{equation}
By Remark~\ref{rem:pathbounds} with $Q=R_n(\omega)$ and \eqref{eq:uXT}, $\norm{u_n}_{X_T}^2\le P(\rho_n)(1+T)^8(\norm{u_0}_{H^2}^2+E_0^7)$, and similarly for $u$. Hence $\sup_n\E\norm{u_n}_{X_T}^q+\E\norm{u}_{X_T}^q<\infty$ for every $q\ge1$.

\emph{Proof of} (i). On $\Omega_{n,r}$, Theorem~\ref{thm:A}(iii) with $\rhoR=r$ gives $\norm{u_n-u}_{X_T}\le\Psi(r,T,\norm{u_0}_{H^2})\norm{R_n-R}_{C([0,T];C^4)}$, so Proposition~\ref{prop:Rn} gives the rate. By Chebyshev's inequality and \eqref{eq:rhonmom}, $\P(\Omega\setminus\Omega_{n,r})\le\P(\rho>r)+\P(\rho_n>r)\le C_qr^{-q}$.

\emph{Proof of} (ii). The $L^2$ bounds follow from Theorem~\ref{thm:B}(ii) and Remark~\ref{rem:pathbounds}. By the uniform moments, $(\norm{u_n-u}_{X_T}^p)_n$ is bounded in $L^2(\Omega)$, hence uniformly integrable, and it tends to $0$ almost surely by Theorem~\ref{thm:C}; Vitali's theorem gives (ii).

\emph{Proof of} (iii). For fixed $T$ and $u_0$, Theorem~\ref{thm:A}(iii) gives $\Psi(r,T,\norm{u_0}_{H^2})\le\exp(C_*r^{q_*})$ for $r\ge1$, with $C_*$, $q_*$ depending on $T$, $u_0$. Let $\beta>0$, $q=2q_*p\beta$ and $r_n=(\log n/(4C_*))^{1/q_*}$; it suffices to consider $n$ with $r_n\ge1$. By Theorem~\ref{thm:A}(iii) on $\Omega_{n,r_n}$, Proposition~\ref{prop:Rn}, the uniform moments and the Cauchy--Schwarz inequality,
\begin{align*}
\E\norm{u_n-u}_{X_T}^p&\le e^{pC_*r_n^{q_*}}\,C\Bigl(\frac{\log(1+n)}{n}\Bigr)^{p/2}+\bigl(\E\norm{u_n-u}_{X_T}^{2p}\bigr)^{1/2}\P(\Omega\setminus\Omega_{n,r_n})^{1/2}\\
&\le C\,n^{-p/4}\bigl(\log(1+n)\bigr)^{p/2}+C\,r_n^{-q/2},
\end{align*}
and $r_n^{-q/2}=(\log n/(4C_*))^{-p\beta}$. Taking $p$-th roots gives (iii).

\emph{Proof of} (iv). $\sup_n\P(n^{\frac12-\varepsilon}\norm{u_n-u}_{X_T}>M)\le\P(\Xi_\varepsilon>M)\to0$ as $M\to\infty$.
\end{proof}

\begin{remark}[On rates in $L^p(\Omega)$]\label{rem:Lprates}
An unconditional algebraic rate in $L^p(\Omega;X_T)$ remains open. The obstruction is that $\Psi$ is exponential in a polynomial of $\rhoR$, whereas $\rho$ need not have exponential moments: for $N=1$ and $h_1(x)=\sin(x_1)e_3$, $R(t,x)=\exp(W(t)\sin(x_1)A(e_3))$ (Remark~\ref{rem:commflow}), the $(1,1)$ entry of $\partial_{x_1}^4R(t,0)$ is $W(t)^4+4W(t)^2$, so $\rho\ge W(T)^4$ and $\E e^{\lambda\rho}=\infty$ for every $\lambda>0$. An algebraic rate would follow from a stability estimate for \eqref{eq:TE} that is polynomial in $\rhoR$.
\end{remark}

\begin{proof}[Proof of Corollary~\ref{cor:commuting}]
By Lemma~\ref{lem:algebra}(ii) the matrices $A_k(x)$ commute, so $\partial_{w^k}\mathfrak E(w)=A_k\mathfrak E(w)$.

\emph{Rotation fields.} For piecewise $C^1$ $w$, $\mathfrak E\circ w$ satisfies \eqref{eq:Rw}, so $R_w=\mathfrak E\circ w$ by Lemma~\ref{lem:detequiv}(i); the rotation flow is $\mathfrak E\circ W$ (Remark~\ref{rem:commflow}).

\emph{The map $\cS$.} For $w\in\mathcal W_T$, $\mathfrak E\circ w\in\mathfrak R_T$; define
\[
\cS(w)=(\mathfrak E\circ w)\,\mathcal M_T(\mathfrak E\circ w,u_0)\in X_T .
\]
By \eqref{eq:Ebounds} with $s=4$, $\norm{\mathfrak E\circ w-\mathfrak E\circ w'}_{C([0,T];C^4)}\le C_1e^{2C_1r}\norm{w-w'}_\infty$ and $\norm{\mathfrak E\circ w}_{C([0,T];C^4)}\le e^{C_1r}$ whenever $\norm{w}_\infty,\norm{w'}_\infty\le r$. Hence, by Theorem~\ref{thm:A}(iii),
\[
\norm{\cS(w)-\cS(w')}_{X_T}\le L(r)\,\norm{w-w'}_\infty,\qquad L(r)=\Psi\bigl(e^{C_1r},T,\norm{u_0}_{H^2}\bigr)\,C_1e^{2C_1r},
\]
so $\cS$ is Lipschitz on bounded subsets of $\mathcal W_T$. Statement (i) is Lemma~\ref{lem:detequiv}(iii), and (ii) is Theorem~\ref{thm:B}(i) with $R=\mathfrak E\circ W$.

\emph{Approximations.} With $r=\sup_n\norm{W_n}_\infty\vee\norm{W}_\infty<\infty$ a.s., $\norm{u_n-u}_{X_T}\le L(r)\norm{W_n-W}_\infty$; take $\Xi=L(r)$. For the piecewise-linear interpolation, $\norm{W_n-W}_\infty\le\omega_W(\tau)$, the modulus of continuity of $W$, and L\'evy's modulus gives $\omega_W(T/n)\le\Xi''(\log n/n)^{1/2}$ for $n\ge2$ with $\Xi''<\infty$ a.s.; take $\Xi'=L(r)\Xi''$.
\end{proof}

\begin{proof}[Proof of Corollary~\ref{cor:support}]
The spaces $\mathcal W_T$ and $X_T$ are separable Banach spaces; $X_T$ is isometric to a closed subspace of $C([0,T];H^2)\times L^2(0,T;H^4)$. After modification on a null set, $W$ is a $\mathcal W_T$-valued random variable. The map $\cS$ of Corollary~\ref{cor:commuting} is continuous, so $\cS(W)$ is an $X_T$-valued random variable, and $u=\cS(W)$ almost surely by Corollary~\ref{cor:commuting}(ii). Hence $\mu_u=\mu_W\circ\cS^{-1}$, where $\mu_W$ is the law of $W$ on $\mathcal W_T$.

\emph{Support of an image measure.} If $\Phi\colon\mathcal X\to\mathcal Y$ is continuous between separable metric spaces and $\mu$ is a Borel probability measure on $\mathcal X$, then $\operatorname{supp}(\mu\circ\Phi^{-1})=\overline{\Phi(\operatorname{supp}\mu)}$: the right-hand side is closed and has full measure, and for $x\in\operatorname{supp}\mu$ the preimage of any open neighbourhood of $\Phi(x)$ is an open neighbourhood of $x$, hence has positive measure.

\emph{Support of $\mu_W$.} We have $\operatorname{supp}\mu_W=\mathcal W_T$. Indeed, let $h\in\mathcal W_T$ and $\delta>0$, and choose a piecewise-linear $g\in\mathcal W_T$ with $\norm{h-g}_\infty<\delta/2$. By the Cameron--Martin theorem \cite[Section~3.5]{KS91}, the law of $W-g$ is equivalent to that of $W$, and $\P(\norm{W}_\infty<\delta/2)>0$ \cite{SV72}. Hence $\P(\norm{W-h}_\infty<\delta)\ge\P(\norm{W-g}_\infty<\delta/2)>0$.

\emph{Conclusion.} By the two facts above, $\operatorname{supp}\mu_u=\overline{\cS(\mathcal W_T)}$. Let $\mathcal P$ be the set of piecewise-linear, or of piecewise $C^1$, paths in $\mathcal W_T$. Piecewise-linear paths are dense in $\mathcal W_T$ (interpolate on a fine grid and use uniform continuity), and $\cS$ is continuous, so $\overline{\cS(\mathcal W_T)}=\overline{\cS(\mathcal P)}$. Finally, $\cS(w)=u^w$ for every piecewise $C^1$ path $w$, by Corollary~\ref{cor:commuting}(i).
\end{proof}

\begin{remark}[Relation to abstract results]\label{rem:monotone}
The papers \cite{MaZhu19,KKM23} prove Wong--Zakai theorems for locally monotone, coercive It\^o equations in a Gelfand triple $V\subset\mathbb H\subset V^*$, for adapted, delayed interpolations of $W$ with an It\^o correction in the drift; the approximations converge in $C([0,T];\mathbb H)$ in mean square \cite{MaZhu19} or in probability \cite{KKM23}, without a rate. In the natural triple $H^2\subset L^2\subset H^{-2}$ for \eqref{eq:sllbar}, $d=3$, their growth condition $\norm{\mathsf A(v)}_{H^{-2}}^2\le(f_0+K_1\norm{v}_{H^2}^2)(1+\norm{v}^{\beta_0})$ fails. Let $\phi$ be a non-zero smooth bump supported in a coordinate patch, $e$ a unit vector and $v_\delta(x)=\delta^{-3/2}\phi(x/\delta)\,e$. Then $\norm{v_\delta}\asymp1$ and $\norm{v_\delta}_{H^2}^2\asymp\delta^{-4}$. For $g_\delta=\abs{v_\delta}^2v_\delta$, $\norm{g_\delta}^2\asymp\delta^{-6}$ while its mean is $O(\delta^{-3/2})$, and $\frac14\le\abs{\xi}^4(1+\abs{\xi}^2)^{-2}\le1$ for $\xi\ne0$, so $\norm{\Delta g_\delta}_{H^{-2}}\asymp\delta^{-3}$. The other terms of $F(v_\delta)$ and the It\^o correction are $O(\delta^{-2})$ in $H^{-2}$: $\norm{\Delta^2v_\delta}_{H^{-2}}\le\norm{v_\delta}_{H^2}$, $\norm{g_\delta}_{H^{-2}}\le c\norm{g_\delta}_{L^1}=O(\delta^{-3/2})$, and $v_\delta\times\Delta v_\delta=0$. Hence $\norm{F(v_\delta)}_{H^{-2}}^2\gtrsim\delta^{-6}$, whereas the growth bound is $O(\delta^{-4})$. This does not exclude other frameworks; in any case those results concern a different approximation and a weaker topology.
\end{remark}

\subsection{Approximations with area: proof of Theorem~\ref{thm:D}}\label{sec:proofD}

Let $c=(c_{ij})$, $\nu$, $(i_l,j_l)$, $(k_l,k_l')$, $\eta_l$ and $\widetilde W_n$ be as in Definition~\ref{def:loops}, and write $\widetilde R_n=R_{\widetilde W_n}$. Let
\begin{equation}\label{eq:h0c}
h_0=\sum_{i<j}c_{ij}\,h_i\times h_j,\qquad A_0=A(h_0)=\sum_{i<j}c_{ij}\,A(h_i\times h_j)=\sum_{i<j}c_{ij}\,[A_j,A_i],
\end{equation}
by Lemma~\ref{lem:algebra}(ii), and let $R^c$ be the normalised rotation flow with drift field $h_0$:
\begin{equation}\label{eq:Rc}
\dd R^c=\sum_{k=1}^NA_kR^c\circ\dd W^k+A_0R^c\,\dd t,\qquad R^c(0)=I .
\end{equation}

\subsubsection*{The rotation field of the path with loops}
For $l=1,\dots,\nu$ write $\eta=\eta_l$ and
\[
\Lambda^{(l)}=e^{-\eta A_{k_l'}}e^{-\eta A_{k_l}}e^{\eta A_{k_l'}}e^{\eta A_{k_l}},\qquad\Lambda_\tau=\Lambda^{(\nu)}\cdots\Lambda^{(1)} .
\]
On each piece of $[t_j,t_{j+1}]$, $\dot{\widetilde W}_n$ is constant: $(4\nu+1)\Delta_jW/\tau$ on the first piece, and $(4\nu+1)\eta_l/\tau$ times $e_{k_l}$, $e_{k_l'}$, $-e_{k_l}$, $-e_{k_l'}$ on the pieces of the $l$-th square. By Lemma~\ref{lem:detequiv}(ii), for $t$ in the $i$-th piece of the $l$-th square ($i=1,\dots,4$) and $\theta$ as in Definition~\ref{def:loops},
\begin{equation}\label{eq:Rlooppieces}
\widetilde R_n(t)=\mathfrak G_j(t)\,\widetilde R_n(t_j),\qquad\mathfrak G_j(t)=\Pi_{l,i}(\theta)\,\Lambda^{(l-1)}\cdots\Lambda^{(1)}\,\mathfrak E(\Delta_jW),
\end{equation}
where
\[
\Pi_{l,1}(\theta)=e^{\theta\eta A_{k_l}},\quad\Pi_{l,2}(\theta)=e^{\theta\eta A_{k_l'}}e^{\eta A_{k_l}},\quad\Pi_{l,3}(\theta)=e^{-\theta\eta A_{k_l}}e^{\eta A_{k_l'}}e^{\eta A_{k_l}},\quad\Pi_{l,4}(\theta)=e^{(1-\theta)\eta A_{k_l'}}\Lambda^{(l)},
\]
and $\mathfrak G_j(t)=\mathfrak E(\theta\Delta_jW)$ on the first piece. In particular
\begin{equation}\label{eq:Rloop}
\widetilde R_n(t_{j+1})=\Lambda_\tau\,\mathfrak E(\Delta_jW)\,\widetilde R_n(t_j),
\end{equation}
so $\widetilde R_n(t_j)=Z_j$, where $(Z_j)$ is the scheme \eqref{eq:scheme} with $G_\tau=\Lambda_\tau$.

\begin{lemma}\label{lem:loop}
For every integer $s\ge0$ there is $K=K(s,c,N,T,\bar a_s)$ such that $\norm{\Lambda_\tau-e^{\tau A_0}}_{C^s}\le K\tau^{3/2}$ for all $\tau\in(0,T]$.
\end{lemma}

\begin{proof}
All norms are norms in $C^s$, and $C$ denotes constants depending only on $s,c,N,T,\bar a_s$. Fix $l$, put $\eta=\eta_l\le(\max_{i,j}\abs{c_{ij}}\,T)^{1/2}$ and $(X_1,X_2,X_3,X_4)=(-A_{k_l'},-A_{k_l},A_{k_l'},A_{k_l})$, so that $\Lambda^{(l)}=\prod_{i=1}^4e^{\eta X_i}$, ordered from left to right. By Lemma~\ref{lem:exp}(c), $e^{\eta X_i}=I+B_i$ with
\[
B_i=\eta X_i+\tfrac12\eta^2X_i^2+\delta_i,\qquad\norm{\delta_i}\le C\eta^3,\qquad\norm{B_i}\le C\eta .
\]
Expanding the product, the triple and quadruple products of the $B_i$ have norm at most $C\eta^3$, $\sum_iB_i=\eta\sum_iX_i+\tfrac12\eta^2\sum_iX_i^2+O(\eta^3)$ and $\sum_{i<i'}B_iB_{i'}=\eta^2\sum_{i<i'}X_iX_{i'}+O(\eta^3)$, where $O(\eta^3)$ denotes terms of norm at most $C\eta^3$. Now $\sum_iX_i=0$, $\tfrac12\sum_iX_i^2=A_{k_l}^2+A_{k_l'}^2$, and
\[
\sum_{i<i'}X_iX_{i'}=A_{k_l'}A_{k_l}-A_{k_l'}^2-A_{k_l'}A_{k_l}-A_{k_l}A_{k_l'}-A_{k_l}^2+A_{k_l'}A_{k_l}=[A_{k_l'},A_{k_l}]-A_{k_l}^2-A_{k_l'}^2 .
\]
Hence $\norm{\Lambda^{(l)}-I-\eta^2[A_{k_l'},A_{k_l}]}\le C\eta^3$. If $c_{i_lj_l}>0$, then $\eta^2[A_{k_l'},A_{k_l}]=c_{i_lj_l}\tau[A_{j_l},A_{i_l}]$; if $c_{i_lj_l}<0$, then $\eta^2[A_{k_l'},A_{k_l}]=\abs{c_{i_lj_l}}\tau[A_{i_l},A_{j_l}]=c_{i_lj_l}\tau[A_{j_l},A_{i_l}]$. Thus $\Lambda^{(l)}=I+\tau Y_l+E_l$ with $Y_l=c_{i_lj_l}[A_{j_l},A_{i_l}]$, $\norm{Y_l}\le C$ and $\norm{E_l}\le C\tau^{3/2}$. Multiplying the $\nu$ factors, $\norm{\Lambda_\tau-I-\tau\sum_lY_l}\le C\tau^{3/2}$, and $\sum_lY_l=A_0$ by \eqref{eq:h0c}. By Lemma~\ref{lem:exp}(c), $\norm{e^{\tau A_0}-I-\tau A_0}\le C\tau^2$, which gives the claim.
\end{proof}

\begin{proposition}\label{prop:Rloop}
For every integer $\ell\ge0$ and every $p\ge1$ there is $C$ such that
\[
\E\norm{\widetilde R_n-R^c}_{C([0,T];C^\ell)}^p\le C\Bigl(\frac{\log(1+n)}{n}\Bigr)^{p/2}\qquad\text{for all }n\in\N .
\]
\end{proposition}

\begin{proof}
Choose an integer $s>\ell+d/2$ and apply Proposition~\ref{prop:scheme} with $h_0$ as in \eqref{eq:h0c}, $R=R^c$ and $G_\tau=\Lambda_\tau$; condition \eqref{eq:G1} is Lemma~\ref{lem:loop}. By \eqref{eq:Rlooppieces}, $\widetilde R_n(t)=\mathfrak G_j(t)Z_j$ for $t\in[t_j,t_{j+1})$, and $\widetilde R_n(T)=Z_n$. Fix $t\in[t_j,t_{j+1})$ and write $\mathfrak G_j(t)=\mathcal Q\,\mathfrak E(w)$, where $w\in\{\theta\Delta_jW,\Delta_jW\}$ satisfies $\abs{w}\le\mathrm{osc}_j$, and $\mathcal Q$ is a product of at most $4\nu$ factors $e^{\alpha A_k}$ with $\abs{\alpha}\le\max_l\eta_l\le C\tau^{1/2}$. By Lemma~\ref{lem:exp}(a) and telescoping, $\norm{\mathcal Q-I}_{C^s}\le C\tau^{1/2}$, and $\norm{e^{rA_0}-I}_{C^s}\le Cr$ for $r\le T$. With $\zeta=W(t)-W(t_j)$ and $r=t-t_j\le\tau$,
\[
\mathfrak G_j(t)-e^{rA_0}\mathfrak E(\zeta)=(\mathcal Q-I)\,\mathfrak E(w)+\bigl(\mathfrak E(w)-\mathfrak E(\zeta)\bigr)+\bigl(I-e^{rA_0}\bigr)\mathfrak E(\zeta).
\]
By \eqref{eq:Ebounds} and $\abs{w-\zeta}\le2\,\mathrm{osc}_j$, its norm in $C^s$ is at most $C(\tau^{1/2}+\mathrm{osc}_j)e^{2C_1\mathrm{osc}_j}$. Proposition~\ref{prop:scheme}(iii) with $\mathbf R=\widetilde R_n$ and the embedding $\mathbf H^s\hookrightarrow C^\ell$ give the claim.
\end{proof}

\begin{proof}[Proof of Theorem~\ref{thm:D}]
By Theorem~\ref{thm:wp0} with $h_0$ as in \eqref{eq:h0c}, $u^c=R^c\mathcal M_T(R^c,u_0)$, and by Lemma~\ref{lem:detequiv}(iii), $\widetilde u_n=\widetilde R_n\,\mathcal M_T(\widetilde R_n,u_0)$. Now argue as for Theorem~\ref{thm:C} and Corollary~\ref{cor:Lp}, with $R_n$, $R$, $u$ and Proposition~\ref{prop:Rn} replaced by $\widetilde R_n$, $R^c$, $u^c$ and Proposition~\ref{prop:Rloop}; the bounds of Theorem~\ref{thm:wp0} hold for $u^c$, and Remark~\ref{rem:pathbounds} applies to $\widetilde u_n$.
\end{proof}

\section{Open problems}\label{sec:open}

\begin{enumerate}[leftmargin=2em,label=(\arabic*)]
\item \emph{Algebraic rates and numerical analysis.} An unconditional algebraic rate in $L^p(\Omega;X_T)$ is open (Remark~\ref{rem:Lprates}). For commuting fields $R_n(t_j)=R(t_j)$, but the solutions have different time histories, and whether order one holds at the grid points is open. Proposition~\ref{prop:scheme} treats the noise sub-steps of a rotation-splitting scheme; the spatial and temporal discretisation of the nonlinear equation needs a separate analysis.
\item \emph{More general settings.} For Neumann conditions, $\partial_{\mathbf n}(Rm)=(\partial_{\mathbf n} R)m+R\,\partial_{\mathbf n} m$; for smooth fields with $\partial_{\mathbf n} h_k=0$ on the boundary, $\partial_{\mathbf n} R=0$ there, which preserves the first condition, while the second requires covariant conditions such as $D^R_{\mathbf n} m=D^R_{\mathbf n}\cH_R(m)=0$ and an analysis of the corresponding operator domain. An additive noise part, as in \cite{GST26,MS26}, makes the flow affine and destroys $\abs{u}=\abs{m}$. Our estimates are not uniform as $\lambda_e\to0$, the limit leading to the LLB equation \cite{BGL20,GST26}. Finite regularity of the $h_k$ and random initial data with moments are further natural extensions.
\item \emph{Support theorem and large deviations for non-commuting fields.} By Theorem~\ref{thm:A}(iii), both reduce to properties of the flow \eqref{eq:R} in $C([0,T];C^4)$. A natural route is to solve \eqref{eq:R} as a linear rough differential equation in $\mathbf H^s$, $s>4+d/2$, and to use the support theorem and Schilder-type large deviations for enhanced Brownian motion; the support would be the closure in $X_T$ of the solutions driven by Cameron--Martin paths. Compare \cite{MSS94}, \cite[Chapter~5]{Kunita90} and, for LLG, \cite{BGJ17,GH23}.
\end{enumerate}

\section*{Conflict of Interest}
The author declares that he has no conflict of interest.

\section*{Funding}
The author gratefully acknowledges the support of the DST--INSPIRE Faculty Research Grant (Registration No.\ IFA21-MA158).

\section*{Data Availability}
Data sharing is not applicable to this article, as no datasets were generated or analysed during the current study.


\bibliographystyle{amsplain}
\bibliography{refs}

\end{document}